\documentclass[11pt,reqno,twoside]{amsart}
	\usepackage{mathrsfs}
	\usepackage{amsfonts,amssymb,amsmath,amsthm}
	\usepackage{cite}
	\usepackage[colorlinks=true,citecolor=red]{hyperref}
	\usepackage{titletoc}
	\usepackage{geometry}
	\usepackage{bm}
	\usepackage{indentfirst}
	\usepackage{graphicx}
	\usepackage{float}
	\usepackage{booktabs}
	\usepackage{longtable}
	\usepackage{subfigure}
	\usepackage{stmaryrd}
	\usepackage{enumerate}
	\usepackage{tikz}
	\usepackage[normalem]{ulem}
	\usepackage{color,soul}
	\usepackage{setspace}
	\usepackage[pagewise]{lineno}
	\allowdisplaybreaks[2]
	\usepackage{appendix}
	\usepackage{cases}
	\usepackage{todonotes}
	\usepackage{enumitem}

	\numberwithin{equation}{section}
	\newtheorem{theorem}{Theorem}[section]
	\newtheorem{lemma}[theorem]{Lemma}
	\newtheorem{corollary}[theorem]{Corollary}
	\newtheorem{proposition}[theorem]{Proposition}
	\newtheorem{maintheorem}{Theorem}
	
	\newtheorem*{motivation}{Motivation}

	\newtheorem{remark}[theorem]{Remark}

	\newcommand{\T}{\mathbb{T}}
	\newcommand{\N}{\mathbb{N}}
	\newcommand{\R}{\mathbb{R}}
	\newcommand{\Z}{\mathbb{Z}}
	\newcommand{\E}{\mathbb{E}}
	
	\newcommand{\Pb}{\mathbb{P}}

	\newcommand{\dvg}{\operatorname{div}}
	
	\newcommand{\supp}{\operatorname{supp}}
	
	\newcommand{\law}{\operatorname{Law}}

	\hypersetup{linkcolor=blue}

	\makeatletter
	\@namedef{subjclassname@2020}{\textup{2020} Mathematics Subject Classification}
	\makeatother

	\newcommand{\C}{\mathbb{C}}
	\DeclareMathOperator{\Tr}{Tr}
	\DeclareMathOperator{\Ran}{Ran}

\begin{document}

	\title[Non-uniqueness of invariant measures for the 2D Navier--Stokes]{{\Large N\MakeLowercase{on-uniqueness of invariant measures for the stochastic}\\
	\vspace{1mm}
	2D N\MakeLowercase{avier--}S\MakeLowercase{tokes equations}}}

	\author[Y. Liu, Z. Liu, Y. Shi]{{\small Y\MakeLowercase{ong} L\MakeLowercase{iu}, Z\MakeLowercase{iyu} L\MakeLowercase{iu}, Y\MakeLowercase{ankai} S\MakeLowercase{hi}}}

	\address[Yong Liu]{LMAM and School of Mathematical Sciences, Peking University, 100871, Beijing, China.}
	\email{liuyong@math.pku.edu.cn}

	\address[Ziyu Liu]{School of Mathematics and Physics, University of Science and Technology Beijing, 100083, Beijing, China.}
	\email{ziyu@ustb.edu.cn}

	\address[Yankai Shi]{School of Mathematical Sciences, Peking University, 100871, Beijing, China.}
	\email{shiyankai@stu.pku.edu.cn}

	\date{}

	\begin{abstract}

	We study the 2D Navier–Stokes equation driven by degenerate noise supported on a single Fourier shell of radius $R$. We prove unique ergodicity for $R=1$ at every positive viscosity, whereas for $R>1$ there exist at least two ergodic invariant measures at sufficiently small viscosity. This provides a partial answer to a question raised by Hairer and Mattingly ({\it Ann. of Math.(2)}, 2006). Our proof combines a structural characterization of invariant measures based on a quadratic Euler invariant with an analysis of the linear instability of periodic Euler shears. As an application, we also show that for $R>1$, the maximal transverse Lyapunov exponent along the stationary shell dynamics is positive and of order $\nu^{-1/2}$ as $\nu\to0$.

	\end{abstract}



	\maketitle
	\setcounter{tocdepth}{1}
	\begingroup

	\tableofcontents
	\endgroup

	\section{Introduction}

	\subsection{Background and motivation}\label{Sec 1.1}

	A fundamental question in the mathematical theory of turbulence is to what extent the long-time statistics of a randomly forced fluid depend on its initial state. In this connection, ergodicity and mixing for SPDEs have been extensively studied in recent decades. For the 2D Navier--Stokes equation, these properties are well understood by now well understood when all determining modes are directly forced, while much less is known when the noise reaches them only indirectly.

	\vspace{0.3em}

	In recent years, two main directions have emerged in addressing this problem. The first concerns random forcing that is highly degenerate in Fourier space. Under suitable geometric conditions, Hairer and Mattingly~\cite{HM-06,HM-08,HM-11b} established ergodicity and exponential mixing for the 2D Navier--Stokes equation driven by white noise, even when only four modes are directly forced. Kuksin, Nersesyan and Shirikyan~\cite{KNS-20} obtained analogous results for bounded noise acting on a few Fourier modes. The second direction, initiated by Shirikyan~\cite{Shi-15,Shi-21}, considers random forcing localized in physical space. Along this line, recent work by the second author and his collaborators established exponential mixing for SPDEs driven by spatially localized white noise~\cite{LXZ-26a,LXZ-26b}.

    A closely related line of research concerns the interplay between linear instability and ergodicity~\cite{BBPS-25}. For sufficiently large Galerkin truncations of the 2D Navier--Stokes equation at small viscosity, Bedrossian and Punshon-Smith~\cite{BPS-24} established the positivity of the top Lyapunov exponent under hypoelliptic forcing, while Hairer and Stacy~\cite{HS-26} proved the non-uniqueness of invariant measures when precisely the modes $|k|=5$ are forced.

	\vspace{0.6em}

	For the full 2D Navier--Stokes equation, however, the situation is much less clear. As pointed out in~\cite[Remark~3.6]{HS-26}, the viscosity threshold may depend on the truncation level. The question of non-uniqueness in this setting goes back to Hairer and Mattingly~\cite[Section~5]{HM-06}, who suggested that in the absence of their geometric conditions, the linear instability of the low modes at small viscosity may give rise to several distinct invariant measures.

	\vspace{0.3em}

	\begin{motivation}
	Turbulence and statistical properties of the stochastic Navier--Stokes equation when the forced modes fail to satisfy the geometric conditions of {\rm \cite{HM-06}}.
	\end{motivation}

	\vspace{0.3em}

	As a first step toward understanding such phenomena, we investigate in this work the case where {\it the first of these geometric conditions fails}. In this case, all the forced wave vectors have the same length, i.e. the noise acts on a single Fourier shell. More specifically, we show that, for sufficiently small viscosity, the stochastic 2D Navier--Stokes equation admits a unique invariant measure if and only if the noise acts on the lowest Fourier shell. The non-uniqueness result holds even when only a single real Fourier mode is forced.

	To tackle this problem, the novelty of our approach lies in bringing together the linear stability theory of the 2D Euler equation, ergodic theory and stochastic analysis. In particular, the linear instability of Euler shear flows plays a crucial role in establishing the non-uniqueness of invariant measures. As an application, we also obtain a quantitative lower bound for the maximal transverse Lyapunov exponent.

	\subsection{Main results}\label{Sec 1.2}
	We consider the stochastic Navier--Stokes equation on $\T^2=(\R/(2\pi\Z))^2$ in vorticity form, which reads
	\begin{equation}\label{eq NS}
	\begin{cases}
	\partial_tw-\nu\Delta w+(\mathcal{K}w\cdot\nabla)w=\eta(t,x),\quad x\in\T^2,\;t>0,\\
	w(0,\cdot)=w_0(\cdot).
	\end{cases}
	\end{equation}
	Here $\nu>0$ is the viscosity and $\mathcal{K}=\nabla^\perp(-\Delta)^{-1}$ denotes the Biot--Savart operator with $\nabla^\perp=(-\partial_2,\partial_1)$. We work on the phase space
	\begin{equation*}
	H=L^2_0(\T^2)=\left\{w\in L^2(\T^2;\R):\int_{\T^2}w(x)\mathrm{d}x=0\right\},
	\end{equation*}
	with inner product $\langle f,g\rangle=\int_{\T^2}f(x)g(x)\mathrm{d}x$ and norm $\|\cdot\|$.

	\vspace{0.3em}

	To describe the noise $\eta$, we set
	\begin{equation*}
	\Z^2_+=\{(k_1,k_2)\in\Z^2:k_2>0\}\cup\{(k_1,0):k_1\in\Z,\;k_1>0\}
	\end{equation*}
	and define
	\begin{equation*}
	e_k(x)=\begin{cases}
	\sin(k\cdot x),\quad k\in\Z^2_+,\\
	\cos(k\cdot x),\quad k\in-\Z^2_+.
	\end{cases}
	\end{equation*}
	For a fixed $R\in\{|k|:k\in\Z^2\setminus\{0\}\}$, we set
	\begin{equation*}
	E_R=\operatorname{span}\{e_k:|k|=R\}=\{z\in H:-\Delta z=R^2z\}.
	\end{equation*}
	We assume that the noise acts on the Fourier shell of radius $R$ and is given by
	\begin{equation}\label{eq eta}
	\eta(t,x)=\sum_{|k|=R}b_ke_k(x)\dot\beta_k(t),
	\end{equation}
	where $b_k\in\R$ are constants independent of $\nu$ and $\{\beta_k\}_{|k|=R}$ are independent standard Brownian motions on a filtered probability space $(\Omega,\mathcal F,\{\mathcal F_t\}_{t\geq0},\Pb)$.

	\vspace{0.6em}
	Since $\mathcal Kz=R^{-2}\nabla^\perp z$ for any $z\in E_R$, the nonlinear term in~\eqref{eq NS} vanishes on $E_R$. Consequently, $E_R$ is invariant under~\eqref{eq NS} with noise~\eqref{eq eta} and the dynamics on $E_R$ is governed by the Ornstein--Uhlenbeck equation
	\begin{equation}\label{eq z}
	\begin{cases}
	\partial_tz+\nu R^2z=\eta(t,x),\quad t>0,\\
	z(0)=z_0\in E_R.
	\end{cases}
	\end{equation}
	The unique invariant measure $\mu_0$ of~\eqref{eq z} is a centered Gaussian measure with
	\begin{equation*}
	\supp\mu_0=\operatorname{span}\{e_k:|k|=R,\;b_k\ne0\}.
	\end{equation*}
	In particular, $\mu_0$ is an ergodic invariant measure of~\eqref{eq NS} on $H$.

	\vspace{0.3em}
	Our first result determines whether $\mu_0$ remains the unique invariant measure on the whole phase space $H$.
	\begin{maintheorem}\label{thm 1}
	For equation \eqref{eq NS} with noise \eqref{eq eta}, assume that at least one of the coefficients $\{b_k\}_{|k|=R}$ is nonzero. Then the following hold.
	\begin{enumerate}[label=(\roman*),font=\upshape]
	\item\label{it:unique} If $R=1$, then $\mu_0$ is the unique invariant measure on $H$ for any $\nu>0$.
	\item\label{it:multi} If $R>1$, then there exists $\nu_0>0$ such that for any $\nu\in(0,\nu_0)$, equation~\eqref{eq NS} admits at least two ergodic invariant measures $\mu_0$ and $\mu_-$ on $H$ with $\mu_-(E_R)=0$.
	\end{enumerate}
	\end{maintheorem}

	To put Theorem~\ref{thm 1} in perspective, let us quote the following question raised by Hairer and Mattingly~\cite[Section~5, p.~1026]{HM-06}:

	\vspace{0.3em}

	\emph{``What happens if $\mathcal H\neq\widetilde{\mathcal H}$ and one starts the system with an initial condition $w_0\in\mathcal H\setminus\widetilde{\mathcal H}$?''}

	\vspace{0.3em}

	\noindent Here $\mathcal H$ denotes the whole phase space and $\widetilde{\mathcal H}$ the smallest closed invariant subspace containing the forced modes. Having established unique ergodicity on $\widetilde{\mathcal H}$, they~\cite[Theorem~2.3 and Remark~2.4]{HM-06} further suggested that, at small viscosity, the linear instability of the low modes may lead to the coexistence of several distinct invariant measures on $\mathcal H$.

	\vspace{0.6em}

	In the present paper, we consider the case where the first geometric condition in~\cite[Theorem~2.1]{HM-06} fails, namely, {\it all the forced wave vectors have the same length}. In this setting, Theorem~\ref{thm 1} shows that the coexistence of distinct invariant measures at small viscosity occurs if and only if $R>1$, regardless of which modes on the shell are forced. Additionally, for fixed noise~\eqref{eq eta}, the invariant measure is unique for sufficiently large viscosity (see~\cite{Mattingly-99}). Together with Theorem~\ref{thm 1}\ref{it:multi}, this gives {\it a phase transition in ergodicity for $R>1$}. It would be interesting to determine whether a single critical viscosity separates the two regimes.

	\vspace{0.6em}

	The non-uniqueness result can be further strengthened when a single real Fourier mode is forced. In this case, by exploiting the spatial symmetries of the equation, we have the following.

	\begin{corollary}\label{cor single}
	For equation \eqref{eq NS} with noise \eqref{eq eta}, assume that $R>1$ and exactly one of the coefficients $\{b_k\}_{|k|=R}$ is nonzero. Then there exists $\nu_0>0$ such that for any $\nu\in(0,\nu_0)$, equation~\eqref{eq NS} admits uncountably many distinct ergodic invariant measures $\mu$ on $H$ satisfying $\mu(E_R)=0$.
	\end{corollary}

	\vspace{0.3em}

	We next turn to the linear instability underlying the non-uniqueness result in Theorem~\ref{thm 1}\ref{it:multi}. More specifically, we investigate the growth of perturbations transverse to $E_R$ along the stationary solution with law $\mu_0$.

	Let $\mathsf P$ be the orthogonal projection from $H$ onto $E_R^\perp$. As the nonlinear term vanishes on $E_R$, its linearization at any $z\in E_R$ also vanishes on $E_R$. Thus, when we linearize~\eqref{eq NS} along a solution $z$ of~\eqref{eq z}, the transverse component $\xi$ of the perturbation satisfies the closed equation
	\begin{equation}\label{eq J}
	\begin{cases}
	\partial_t\xi-\nu\Delta\xi+\mathsf P\left((\mathcal{K}z\cdot\nabla)\xi+(\mathcal{K}\xi\cdot\nabla)z\right)=0,\quad t>0,\\
	\xi(0)=\xi_0\in E_R^\perp.
	\end{cases}
	\end{equation}
	Let $\mathcal J_t(z_0)\colon\xi_0\mapsto\xi(t)$ be the solution operator of~\eqref{eq J} and $\|\mathcal J_t(z_0)\|$ its operator norm on $E_R^\perp$.

	\begin{maintheorem}\label{thm 2}
	For equations~\eqref{eq z}, \eqref{eq J}, assume that $R>1$ and at least one of the coefficients $\{b_k\}_{|k|=R}$ is nonzero. Then for any $\nu>0$, there exists a constant $\lambda_\nu\in\R$ such that
	\begin{equation*}
	\lim_{t\to\infty}\frac1t\log\|\mathcal J_t(z_0)\|=\lambda_\nu
	\end{equation*}
	for $\mu_0$-almost every $z_0\in E_R$, $\Pb$-almost surely. Moreover, there exist constants $C_1,C_2,\nu_0>0$ such that for any $\nu\in(0,\nu_0)$,
	\begin{equation*}
	\frac{C_1}{\sqrt\nu}\leq\lambda_\nu\leq\frac{C_2}{\sqrt\nu}.
	\end{equation*}
	\end{maintheorem}

	Let us mention that, to the best of our knowledge, Theorem~\ref{thm 2} provides a first result on the positivity of a transverse Lyapunov exponent for the full stochastic 2D Navier--Stokes equation. Here the Lyapunov exponent characterizes the growth of perturbations of the initial vorticity along the stationary solution with law $\mu_0$.

	The distinction from the Lagrangian Lyapunov exponent studied in~\cite{BBPS-22d} is particularly clear when the noise acts on a single real Fourier mode. In this case, the stationary velocity field is a shear flow in a fixed direction, so that the associated Lagrangian flow has zero Lyapunov exponents, whereas the transverse Lyapunov exponent is strictly positive at small viscosity.

	\begin{remark}
	By {\rm Theorem~\ref{thm 2}}, the maximal transverse Lyapunov exponent and the root mean square vorticity $(\int_{E_R}\|z\|^2\mathrm{d}\mu_0(z))^{1/2}$ are both of order $\nu^{-1/2}$ as $\nu\to0$. For the Galerkin truncations considered in~{\rm\cite[Remark~3.2]{HS-26}}, $\sqrt\nu\lambda_\nu$ converges to a strictly positive limit as $\nu\to0$.Whether such a limit exists for the full equation remains to be investigated.
	\end{remark}

	Let us finally mention two other cases in which the geometric conditions of~\cite{HM-06} fail. When the forced wave vectors are collinear and have different lengths, the dynamics on the span of the forced modes is still of Ornstein--Uhlenbeck type. It would be interesting to investigate whether our approach can be extended to this setting. A further difficulty arises when the forced wave vectors have different lengths and generate a proper sublattice of rank two in $\Z^2$. In this case, the dynamics on the corresponding invariant subspace is itself nonlinear (see also~\cite[Remark~3.3]{HS-26}).

	\subsection{Obstructions and ingredients}\label{Sec 1.3}

	To establish the main results, we combine the spectral analysis of steady shear flows and the theory of Lyapunov exponents for random dynamical systems. A quadratic invariant of the 2D Euler equation plays a key role in the infinite-dimensional setting, allowing us to distinguish ergodic measures, identify unstable directions and control the full norm in terms of \emph{finitely many Fourier modes}.

	\subsubsection{Obstacles to proving non-uniqueness}\leavevmode\par\nobreak
	\vspace{0.3em}

	\noindent{\bf Concentration on the forced shell.} A common ingredient in establishing ergodicity for the 2D Navier--Stokes equation is the transmission of randomness to the low modes, either either through direct forcing~\cite{EMS-01,KS-02,Mattingly-02} or through nonlinear interactions~\cite{HM-06,HM-08}. In our setting, for $R>1$, none of the modes below the forced shell is directly forced. Moreover, since the nonlinear term vanishes on $E_R$, interactions among the forced modes alone cannot generate any lower modes.

	This degeneracy alone, however, does not imply non-uniqueness, as the system remains uniquely ergodic for sufficiently large viscosity. A further difficulty is that the origin belongs to the support of every invariant measure (see the proof of~\cite[Corollary~4.2]{HM-06}). In particular, the invariant measure $\mu_-$ sought in Theorem~\ref{thm 1}\ref{it:multi} must satisfy
	\begin{equation*}
	\mu_-(E_R)=0,\quad0\in\supp\mu_-\cap\supp\mu_0.
	\end{equation*}

	A natural approach is to start the solution outside $E_R$ and apply the Krylov--Bogoliubov argument. However, even if $w(t)\notin E_R$ for all $t\geq0$, it is still possible that
	\begin{equation*}
	\frac1T\int_0^T\law(w(t))\mathrm{d}t\rightharpoonup\mu_0,\quad T\to\infty.
	\end{equation*}
	To rule out such a concentration for suitably chosen initial data, we are led to investigate the long-time growth of perturbations transverse to $E_R$ along the stationary solution with law $\mu_0$.

	\vspace{0.6em}

	\noindent{\bf Lack of compactness.} The study of Lyapunov exponents typically requires controlling the long-time behavior of the normalized perturbation $\xi/\|\xi\|$. In finite dimensions, compactness of the unit sphere allows one to obtain local estimates uniform in the initial direction (see e.g.~\cite[Lemma~4.7]{HS-26}). In infinite dimensions, even establishing the tightness of the mean occupation measures of the normalized process can be delicate.

    For dissipative PDEs, compactness can often be recovered by utilizing the smoothing effect. In our setting, however, when $\|\xi\|$ is small, we can infer little about the direction of $\xi$ from regularity estimates on $\xi$ alone. To establish tightness, it is natural to seek a bound on the time average of $\|\nabla\xi\|^2/\|\xi\|^2$. Computing $\partial_t\log\|\xi\|$ along solutions of~\eqref{eq J} yields this quantity with coefficient $-\nu$. Thus the viscous term is unbounded from below even for fixed $\nu>0$.

	\vspace{0.6em}

	\noindent{\bf Degeneracy of the linearized dynamics.} A more fundamental obstacle is that certain perturbations may never develop an unstable component. In finite dimensions, the role of irreducibility in this context is illustrated, e.g., by the H\"ormander condition for the projective process in~\cite{BBPS-22a} and the algebraic condition in~\cite[Assumption~2.5]{HS-26}.

	To see how this difficulty arises in our setting, suppose that only $e_{(2,0)}$ is forced for equation \eqref{eq NS} and take $w_0=e_{(1,0)}$. Since both modes depend only on $x_1$, the nonlinear term vanishes and
	\begin{equation*}
	w(t)=z(t)+e^{-\nu t}e_{(1,0)},\quad t\geq0,
	\end{equation*}
	where $z$ solves~\eqref{eq z} with $z_0=0$. Thus, despite the positivity of the maximal transverse Lyapunov exponent at small viscosity, a perturbation in the lowest Fourier shell may decay exponentially, leading to the weak convergence of $\law(w(t))$ to $\mu_0$.  The challenge in proving Theorem~\ref{thm 1}\ref{it:multi} is therefore to identify an invariant subspace on which every stationary distribution of the admissible transverse directions ensures a strictly positive mean growth rate.

	\subsubsection{Ingredients of the proof}\leavevmode\par\nobreak
	\vspace{0.3em}

	\noindent{\bf Structure of invariant measures.} The energy and enstrophy balances are classical tools in the study of 2D fluid dynamics. In particular, the quadratic Euler invariant
	\begin{equation*}
	F(w)=\|w\|^2-R^2\|\mathcal Kw\|^2
	\end{equation*}
	was used in~\cite{TS-02} to study the global attractor of the 2D Navier--Stokes equation with time-independent forcing supported on a single Fourier shell. More recently, for $R=1$, this quantity was employed in~\cite[Remark~3.4]{HS-26} to establish unique ergodicity.

	For $R>1$, the functional $F$ is no longer nonnegative. An important observation in our study is that its sign allows us to distinguish $\mu_0$ from all other ergodic measures, even though their supports share a common point. More specifically, exploiting the fact that the noise makes no contribution to the evolution of $F$, we show in Theorem~\ref{thm structure} that
	\begin{equation*}
	\mu_0(F=0)=1,\quad\mu_-(F<0)=1
	\end{equation*}
	for any ergodic invariant measure $\mu_-\ne\mu_0$.

	From the viewpoint of ergodic decomposition, this porvides an explicit characterization of the contribution of $\mu_0$ to any invariant measure $\mu$. Indeed, the weight of $\mu_0$ in the ergodic decomposition of $\mu$ is precisely $\mu(F=0)$. For further discussions on ergodic decomposition in the framework of Markov--Feller semigroups, see also~\cite[Section~3.3]{GLLL-26}.

    Moreover, we mention that {\it $F$ is also used to overcome the lack of compactness} discussed above. In particular, on $\{F\leq0\}$, the norm of a transverse perturbation is controlled by its Fourier modes below the forced shell. This allows us to normalize the perturbation by the norm of these finitely many modes, which ensures a weakly compact set of admissible directions.

	\vspace{0.6em}

	\noindent{\bf Linear instability of Euler shears.}
    One of our main ideas is to exploit the underlying Euler dynamics in the study of ergodicity for the stochastic Navier--Stokes equation. Since the nonlinearity vanishes on $E_R$, every element of $\supp\mu_0$ is a steady solution of the Euler equation. For $R>1$, these include linearly unstable shear flows.

    The choice of the shear, however, requires some care. For example, the shear with wave vector $(2,0)$ is linearly unstable, yet it has no effect on the perturbation $e_{(1,0)}$. More generally, a perturbation may be confined to a family of Fourier modes on which a given shear is stable. Drawing on the classical spectral analysis of Euler flows~\cite{LLS-04,LX-19,DM-24}, we determine which of the shears in $\supp\mu_0$ are unstable within each of the relevant Fourier subspaces.

    To see how this instability carries over to the stochastic equation, we follow~\cite{BPS-24,HS-26} and introduce the rescaled process $Z(t)=\sqrt\nu z(\sqrt\nu t)$. Its stationary distribution is independent of $\nu$ and the process evolves on a slow time scale. Consequently, with probability bounded away from zero, $Z$ remains close to a prescribed shear in $\supp\mu_0$ for a time of order $\nu^{-1/2}$. By a duality argument, we overcome the problem arising from the unbounded viscous operator and obtain an exponential growth estimate along such paths.

	\vspace{0.6em}

    \noindent{\bf Excitation and growth of transverse perturbations.}
    The initial perturbation, however, may have no component in the unstable subspace of the chosen shear flow. To address this issue, we proceed in three steps.

    \vspace{0.3em}

    \noindent{\it Step 1.}
    Inspired by~\cite[Section~5]{HS-26}, we use a short-time expansion to investigate how the noise can generate an unstable component. A key observation is that, despite the degeneracy of the linearized dynamics, it suffices to detect the finitely many Fourier modes below the forced shell. More precisely, denoting by $\mathsf P_l$ the orthogonal projection onto these modes, we have
    \begin{equation*}
    \|\xi\|\leq R^2\|\mathsf P_l\xi\|,\quad
    \xi\in E_R^\perp,\; F(\xi)\leq0.
    \end{equation*}
    In particular, a transverse perturbation $\xi$ satisfying $F(\xi)\leq0$ with vanishing low modes must itself vanish. A weak compactness argument then allows us to choose the order of the expansion uniformly over all admissible initial directions.

    \vspace{0.3em}

    \noindent{\it Step 2.}
    A further difficulty is that the component undergoing exponential growth depends on the subsequent path of $Z$. We fix a short initial interval $[0,\tau]$ and condition on $Z(0)$ and $(Z(t))_{t\geq\tau}$. The fluctuations of the resulting Ornstein--Uhlenbeck bridge on $[0,\tau]$, together with the expansion in Step~1, yield a polynomial lower bound in $\nu$ on the unstable component. The subsequent exponential
    growth absorbs this polynomial loss, giving, in the original time variable,
    \begin{equation*}
    \Pb\left\{\|\xi(1)\|\geq e^{c/\sqrt\nu}\|\xi_0\|\right\}\geq p_0,
    \end{equation*}
    where $c,p_0>0$ are independent of $\nu$ and the initial data in Proposition~\ref{prop Growth}.

    To pass from growth with positive probability to positive mean growth, we also need to control the negative part of the logarithmic increment. Such a bound follows from the dissipation identity for $F$. Combining this with the preceding probability estimate yields
    \begin{equation*}
    \E\log\frac{\|\xi(1)\|}{\|\xi_0\|}
    \geq\frac{cp_0}{\sqrt\nu}-C(1+|\log\nu|)>0
    \end{equation*}
    for sufficiently small $\nu>0$. This leads to a strictly positive mean growth rate for every invariant measure of the normalized system on the chosen subspace.

    \vspace{0.3em}

    \noindent{\it Step 3.}
    We now return to the nonlinear equation~\eqref{eq NS}. For a suitably chosen initial condition outside $E_R$, set $r(t)=\|\mathsf P_lw(t)\|$. Standard energy estimates gives
    \begin{equation*}
    \limsup_{T\to\infty}\frac1T\E\log\frac{r(T)}{r(0)}
    \leq\limsup_{T\to\infty}\frac1{2T}
    \log\frac{\E\|w(T)\|^2}{r(0)^2}\leq0.
    \end{equation*}
    Suppose now that the time-averaged laws of $w(t)$ were to concentrate on $E_R$. By keeping track of the normalized transverse direction, we would obtain a stationary distribution of the normalized linearized system with nonpositive mean growth rate. This contradicts the strict positivity established in Step~2.

	\subsection{Review of the literature}\label{Sec 1.4}

	Early works on ergodicity and mixing for the 2D Navier--Stokes equation when all determining modes are directly forced include e.g.~\cite{FM-95,EMS-01,KS-02,BKL-02,Mattingly-02,MY-02}. For a more comprehensive discussion, we refer to the monograph~\cite{KS-12} and the references therein.

	In~\cite{HM-06,HM-08}, Hairer and Mattingly introduced the asymptotic strong Feller property and applied Malliavin calculus to establish ergodicity and exponential mixing for the 2D Navier--Stokes equation driven by highly degenerate white noise. A remarkable feature of their results is that the geometric conditions on the forced modes are independent of the viscosity. For further results on the setting of highly degenerate noise, see e.g.~\cite{HM-11b,FGRT-15,KNS-20,LXZ-25,DP-26,BPZ-23,PZZ-24,KNS-20b}.

	In the case of bounded noise, Shirikyan~\cite{Shi-15,Shi-21} used a controllability approach to establish exponential mixing for the 2D Navier--Stokes equation with localized or boundary forcing. Along this line, exponential mixing for nonlinear wave and Schr\"odinger equations driven by spatially localized noise was recently established in~\cite{LWXZZ-24,CXZZ-25}. See also~\cite{Ner-22} for related result on the Navier--Stokes on unbounded domains.

	\vspace{0.6em}

	We also mention that a common approach to the study of ergodicity relies on semigroup regularity. Typical examples include the strong Feller property~\cite{DPZ-96}, the asymptotic strong Feller property~\cite{HM-06,HM-08}, the $e$-property~\cite{Szarek-06,LS-06} and eventual continuity~\cite{GL-15,GLLL-26,GLLL-25,LL-24,LW-26}. Under any of these conditions, distinct ergodic measures have disjoint supports. Since the origin belongs to the support of every invariant measure in our setting (see the proof of~\cite[Corollary~4.2]{HM-06}), Theorem~\ref{thm 1}\ref{it:multi} rules out all these properties on $H$ for sufficiently small viscosity.

	\vspace{0.6em}

	Lyapunov exponents also play an important role in stochastic fluid dynamics. In~\cite{BBPS-22d}, Bedrossian, Blumenthal and Punshon-Smith established Lagrangian chaos for the stochastic 2D Navier--Stokes equation. For further developments in the case of highly degenerate noise, see e.g.~\cite{NZZ-24,CR-25}. Related results on exponential mixing have also been obtained for the Pierrehumbert model~\cite{BCG-23}, randomized ABC flows~\cite{CN-26} and the randomized Chirikov standard map~\cite{LS-26}.

	Of particular interest to us is the growth of perturbations of the velocity field itself. In~\cite{BPS-24}, the regularity method of~\cite{BBPS-22a} was used to prove the positivity of the top Lyapunov exponent for sufficiently large Galerkin truncations at small viscosity. Finally, we refer to~\cite{CH-21,BBPS-25,HS-26} for the role of transverse instability in the non-uniqueness of invariant measures. For the linearized 2D Navier--Stokes equation with a stochastically forced velocity field, quantitative lower bounds on the top Lyapunov exponent were obtained in~\cite{HPSRY-24}.

	\subsection*{Organization and notation}
	This paper is organized as follows. Section~\ref{Sec 2} describes the structure of invariant measures for~\eqref{eq NS} with noise~\eqref{eq eta}. In Section~\ref{Sec 3}, we study the linear instability of periodic Euler shears. The estimates obtained there are used in Section~\ref{Sec 4} to establish the positivity of the mean transverse growth rate at small viscosity. In Section~\ref{Sec 5}, we combine these results to prove Theorem~\ref{thm 1}, Corollary~\ref{cor single} and Theorem~\ref{thm 2}. The Appendix contains auxiliary estimates for the linearized equations.

	\subsubsection*{A guide to notation}
	For the convenience of the reader, we collect below the main notation used in each section.

	\begin{itemize}[leftmargin=1em,itemsep=0pt,parsep=0pt]
	\item[\tiny$\bullet$] Throughout this paper, $H=L^2_0(\T^2)$ is endowed with the usual $L^2$-inner product $\langle\cdot,\cdot\rangle$ and norm $\|\cdot\|$. The real Fourier modes $e_k$ introduced in Section~\ref{Sec 1.2} form an orthogonal basis of $H$. Those with $|k|=R$ span $E_R$. We call the modes with $0<|k|<R$ low modes and those with $|k|>R$ high modes. The symbols $\mathsf P$ and $\mathsf P_l$ stand for the orthogonal projections onto $E_R^\perp$ and the span of the low modes, respectively.

	\vspace{0.3em}

	We denote by $w(t)$ the solution of~\eqref{eq NS} and by $\mathcal Kw(t)$ the corresponding velocity field. On $E_R$, the dynamics reduces to the Ornstein--Uhlenbeck equation~\eqref{eq z} with solution $z(t)$ and invariant measure $\mu_0$. We denote by $\mathcal J_{t,s}$ the solution operator of~\eqref{eq J} from time $s$ to $t$, suppressing its dependence on the path $z$. In particular, $\mathcal J_{t,0}=\mathcal J_t(z_0)$ when $z$ solves~\eqref{eq z} with initial value $z_0$.

	\vspace{0.6em}

	\item[\tiny$\bullet$] In Section~\ref{Sec 2}, we write the noise~\eqref{eq eta} as $\eta=Q\dot W$, where $W$ is a $d$-dimensional Brownian motion and $Q$ is given by~\eqref{eq zeta}. In particular, $\Ran Q=\supp\mu_0$. We write $\mu_-$ for any ergodic invariant measure distinct from $\mu_0$. The balance relation~\eqref{eq shell} involves the quadratic form $F(w)=\langle\mathcal Lw,w\rangle$, where $\mathcal L=I-R^2(-\Delta)^{-1}$, and the nonnegative functional $G$.

	\vspace{0.6em}

	\item[\tiny$\bullet$] In Section~\ref{Sec 3}, we write $B(f,g)=-(\mathcal Kf\cdot\nabla)g$ and denote by $\mathcal C_z$ the operator in the transverse linearized Euler equation~\eqref{eq Euler}. For a steady shear $f_p$, we abbreviate $\mathcal C_{f_p}$ to $\mathcal C_p$. On an invariant Fourier subspace $V$, we denote by $E_u$ and $E_s$ the unstable and stable subspaces of $\mathcal C_p$, with corresponding spectral projections $\Pi_u$ and $\Pi_s$. We use $v_k$ to denote the complex Fourier coefficient of $v$ with respect to $(2\pi)^{-1}e^{ik\cdot x}$.

	\vspace{0.6em}

	\item[\tiny$\bullet$] In Section~\ref{Sec 4}, $\mathcal Z_R$ denotes the set of forced wave vectors up to sign. We take $\mathcal H=H$ if $\#\mathcal Z_R\geq2$ and define $\mathcal H$ by~\eqref{eq ChosenSpace} otherwise. The set $\Sigma$ consists of all $v\in E_R^\perp$ satisfying $F(v)\leq0$ and $\|\mathsf P_lv\|=1$. For $\xi_0\in\Sigma$, $v=\xi/\|\mathsf P_l\xi\|$ solves~\eqref{eq normalized} and $h_\nu(z,v)$ is the logarithmic growth rate of $\|\mathsf P_l\xi\|$. We write $\overline\mu$ for an invariant measure of $(z,v)$ on $(E_R\cap\mathcal H)\times(\Sigma\cap\mathcal H)$. We also set $\varepsilon=\nu^{3/2}$ and denote by $\widehat\mu_0$ the invariant measure of the rescaled process $Z(t)=\sqrt\nu z(\sqrt\nu t)$. We write $\mathcal D_z=\varepsilon\Delta+\mathcal C_z$ and use $\mathcal J^\varepsilon_{t,s}$ for the solution operator of the second equation in~\eqref{eq GeneralNormal}. For a path $z$ close to $f_p$, the operator $\mathcal O_T(z)$ in Proposition~\ref{prop Deterministic} plays the role of $\Pi_u$ in the growth estimate~\eqref{eq FutureExpansion}.

	\vspace{0.6em}

	\item[\tiny$\bullet$] In Section~\ref{Sec 5}, we write $w=z+rv$ on the state space $\mathcal M$ of the pair $(w,v)$, where $z=(I-\mathsf P)w$ and $r=\|\mathsf P_lw\|$. For $r>0$, $v=\mathsf Pw/r$ and $h(w,v)$ denotes the logarithmic growth rate of $r$. When $r=0$, we retain $v$ as a solution of~\eqref{eq normalized} and have $h(w,v)=h_\nu(z,v)$. We write $\widetilde\mu$ for a weak limit of the time averages of the laws of $(w,v)$.
	\end{itemize}

	\vspace{0.3em}

	We write $\N=\{0,1,\ldots\}$ and $\N^+=\N\setminus\{0\}$. For $s\in\R$, $H^s$ denotes the mean-zero Sobolev space on $\T^2$ with norm $\|v\|_{H^s}=\|(-\Delta)^{s/2}v\|$. We also use $\langle\cdot,\cdot\rangle$ for the duality pairing between $H^{-s}$ and $H^s$. For Banach spaces $X$ and $Y$, $\mathscr L(X,Y)$ stands for the space of bounded linear operators from $X$ to $Y$, with $\mathscr L(X)=\mathscr L(X,X)$. For $x\in X$ and $r>0$, we denote by $B_X(x,r)$ the closed ball in $X$ of radius $r$ centered at $x$. We use $\Pb_\mu$ and $\E_\mu$ to denote the probability and expectation when the initial condition has law $\mu$. The letters $C$ and $c$, with or without subscripts, denote generic positive constants that may vary from line to line.

	\subsection*{Statement on AI use}

	The question raised by Hairer and Mattingly~\cite[Section~5]{HM-06} has long been of interest to our research group. In September 2026, one of the authors posed to ChatGPT the problem of ergodicity for the 2D Navier--Stokes equation driven by a single Brownian motion. After the authors suggested an approach combining ergodic decomposition with a dynamical systems perspective, the model proposed a preliminary result together with a proof. The main results of this paper emerged from a series of subsequent interactions with the model. We then worked through the mathematical arguments in detail, identified the underlying mechanisms and reorganized the proofs accordingly. Based on this understanding, we developed the structure of the paper and prepared the manuscript. ChatGPT was also used to check the proofs and assist in drafting and polishing the exposition.

	\section{Structure of invariant measures}\label{Sec 2}

	In this section, we establish a structural result for invariant measures of equation \eqref{eq NS},\eqref{eq eta}. Our analysis relies on the following quadratic invariant of the Euler equation:
	\begin{equation*}
	F\colon H\rightarrow\R,\quad F(w)=\|w\|^2-R^2\|\mathcal{K}w\|^2.
	\end{equation*}
	In particular, for $z\in E_R$, the relation $\mathcal{K}z=R^{-2}\nabla^\perp z$ ensures that $F(z)=0$. Recall that $\mu_0$ denotes the invariant Gaussian measure of equation \eqref{eq z}.

	\begin{theorem}\label{thm structure}
	For equation~\eqref{eq NS} with noise~\eqref{eq eta}, assume that at least one of the coefficients $\{b_k\}_{|k|=R}$ is nonzero. Then every invariant probability measure $\mu$ on $H$ satisfies
	\begin{equation}\label{eq stru1}
	\mu(F\leq0)=1,\quad\mu(\{F=0\}\setminus E_R)=0.
	\end{equation}
	If $\mu(E_R)=1$, then $\mu=\mu_0$. If $\mu(E_R)<1$, then $\mu$ admits the unique decomposition
	\begin{equation}\label{eq stru2}
	\mu=\mu(E_R)\mu_0+(1-\mu(E_R))\mu_1,
	\end{equation}
	where $\mu_1$ is an invariant probability measure satisfying $\mu_1(F<0)=1$. In particular, $\mu_0$ is ergodic on $H$ and every other ergodic invariant measure $\mu_-$ satisfies $\mu_-(F<0)=1$.
	\end{theorem}

	\begin{proof}
	We write $\mathcal{L}=I-R^2(-\Delta)^{-1}$, so that $F(w)=\langle\mathcal{L}w,w\rangle$. Set
	\begin{equation*}
	G\colon H\rightarrow[0,+\infty]\quad G(w)=\begin{cases}
	\|\nabla^\perp w-R^2\mathcal{K}w\|^2,&w\in H^1,\\
	+\infty,&w\in H\setminus H^1.
	\end{cases}
	\end{equation*}
	Noting that
	\begin{equation*}
	\langle\mathcal{L}w,(\mathcal{K}w\cdot\nabla)w\rangle=0,\quad\mathcal{L}e_k=0,\quad|k|=R,
	\end{equation*}
	Using It\^o's formula to $F(w(t))$, we obtain
	\begin{align*}
	\mathrm{d}F(w)=-2\nu(\|\nabla w\|^2-R^2\|w\|^2)\mathrm{d}t=-2\nu(R^2F(w)+G(w))\mathrm{d}t,
	\end{align*}
	which gives that
	\begin{equation}\label{eq shell}
	F(w(t))=e^{-2\nu R^2t}F(w_0)-2\nu\int_0^te^{-2\nu R^2(t-s)}G(w(s))\mathrm{d}s.
	\end{equation}
	In particular, both $\{F\leq0\}$ and $\{F<0\}$ are forward invariant.

	\vspace{0.6em}

	Let $\mu$ be an invariant probability. We take $w_0$ with law $\mu$, independently of the Brownian motions, and apply~\eqref{eq shell} conditionally on $w_0$. For any $a>0$, using invariance of $\mu$ and relation \eqref{eq shell}, we have
	\begin{equation*}
	\mu(F>a)=\Pb_\mu(F(w(t))>a)\leq\mu(F>ae^{2\nu R^2t})\rightarrow0\quad\text{as }t\rightarrow\infty,
	\end{equation*}
	which thus implies $\mu(F\leq0)=1$ by making use of the arbitrariness of $a>0$.

	We then prove the second identity of \eqref{eq stru1}. By the first conclusion, we have $F(w_0)\leq0$ almost surely. For any fixed $t>0$, it follows from \eqref{eq shell} that on the event $\{F(w(t))=0\}$, we have $G(w(s))=0$ for almost every $s\in[0,t]$. Note that
	\begin{equation*}
	G(w)=\frac{1}{2\pi^2}\sum_{k\ne0}\frac{(|k|^2-R^2)^2}{|k|^2}|\langle w,e_k\rangle|^2,\quad w\in H^1.
	\end{equation*}
	Thus, for almost every $s\in[0,t]$, we have $\langle w(s),e_k\rangle=0$ for all $k$ with $|k|\ne R$, which implies that $w(s)\in E_R$. By the continuity of $w(s)$ in $H$ and the closedness of $E_R$ in $H$, we have $w(s)\in E_R$ for all $s\in[0,t]$. In particular, $w(t)\in E_R$. Combining this with the fact that $F$ vanishes on $E_R$ and using the invariance of $\mu$, we obtain
	\begin{equation*}
	\mu(F=0)=\Pb_\mu(F(w(t))=0)=\Pb_\mu(w(t)\in E_R)=\mu(E_R).
	\end{equation*}

	\vspace{0.6em}

	For $z\in E_R$, the relation $\mathcal{K}z=R^{-2}\nabla^\perp z$ implies that $(\mathcal{K}z\cdot\nabla)z=0$. Thus $E_R$ is forward invariant. Let $k_1,\ldots,k_d$ be all the indices $k$ with $|k|=R$ and $b_k\ne0$. Setting $W=(\beta_{k_1},\ldots,\beta_{k_d})$, we write~\eqref{eq eta} as
	\begin{equation}\label{eq zeta}
	\eta=Q\dot W,\quad Q\colon\R^d\to E_R,\quad Qx=\sum_{i=1}^db_{k_i}x_ie_{k_i}.
	\end{equation}
	Since the $e_{k_i}$ are mutually orthogonal, $Q$ is injective. We denote by $Q^{-1}$ its inverse on $\Ran Q$. It follows from~\eqref{eq z} that the unique invariant probability measure supported on $E_R$ is
	\begin{equation*}
	\mu_0=\mathcal N\left(0,\frac{QQ^*}{2\nu R^2}\right),\quad\supp\mu_0=\Ran Q.
	\end{equation*}

	Let $P_t$ be the transition semigroup associated with \eqref{eq NS}. By \eqref{eq stru1}, we have $\mu(E_R\cup\{F<0\})=1$. Since both $E_R$ and $\{F<0\}$ are forward invariant, for $D=E_R$ or $D=\{F<0\}$, we have $\mathbf{1}_D(w(t))=\mathbf{1}_D(w_0)$ almost surely under $\Pb_\mu$. Thus, for any bounded Borel function $f$,
	\begin{align*}
	\int_DP_tf(w)\mathrm{d}\mu(w)=\E_\mu[\mathbf{1}_D(w_0)f(w(t))]=\E_\mu[\mathbf{1}_D(w(t))f(w(t))]=\int_Df(w)\mathrm{d}\mu(w).
	\end{align*}
	In particular, $\mu|_{E_R}$ and $\mu|_{\{F<0\}}$ are invariant finite measures. By the uniqueness of the invariant probability measure on $E_R$, we have $\mu|_{E_R}=\mu(E_R)\mu_0$. When $\mu(E_R)<1$, setting
	\begin{equation*}
	\mu_1=\frac{\mu|_{\{F<0\}}}{1-\mu(E_R)},
	\end{equation*}
	we obtain the decomposition \eqref{eq stru2}, whose uniqueness is clear.

	\vspace{0.6em}

	Finally, since $\mu_0$ is the unique invariant probability measure supported on $E_R$, it is ergodic on $H$. For any other ergodic measure $\mu_-$ on $H$, it follows from \eqref{eq stru2} that $\mu_-(E_R)=0$. Combining this with \eqref{eq stru1}, we obtain $\mu_-(F<0)=1$. The proof is complete.
	\end{proof}

	\section{Linear instability of Euler shears}\label{Sec 3}

	In this section, we study the linearized Euler equation around a steady shear on $\T^2$. We determine the number of unstable directions transverse to $E_R$ and estimate the growth along these directions. These estimates will be used in the next section to establish the positivity of the mean transverse growth rate for small viscosity.

	\vspace{0.6em}

	For $p\in\Z^2$ with $|p|=R>1$ and $a_p\in\C\setminus\{0\}$, let us consider a steady shear of the form
	\begin{equation*}
	f_p(x):=a_pe^{ip\cdot x}+\overline{a_p}e^{-ip\cdot x},\quad x\in\T^2.
	\end{equation*}
	Taking $\nu=0$ and $z(t)\equiv f_p$ in~\eqref{eq J}, we obtain the transverse linearized Euler equation
	\begin{equation}\label{eq leuler}
	\partial_t\xi=\mathcal{C}_p\xi,\quad\mathcal{C}_p\xi=-\mathsf P\big((\mathcal Kf_p\cdot\nabla)\xi+(\mathcal K\xi\cdot\nabla)f_p\big).
	\end{equation}

	The operator $\mathcal{C}_p$ shifts Fourier frequencies by $\pm p$ and vanishes on modes parallel to $p$. This leads us to consider the following invariant subspaces.

	Let $\Lambda\subset\{k\in\Z^2:|k|\notin\{0,R\}\}$ be symmetric and assume that for any $k\in\Lambda$ not parallel to $p$, all $k+np$ with $n\in\Z$ and $|k+np|\ne R$ belong to $\Lambda$. Writing $k\times p=k_1p_2-k_2p_1$, we set
	\begin{equation*}
	V=\overline{\operatorname{span}\{e_k:k\in\Lambda\}}^{\,H},\quad d_p(V)=\#\{k\in\Lambda:0<|k|<R,\ k\times p\ne0\}.
	\end{equation*}
	Then $\mathcal{C}_p(V\cap C^\infty)\subset V$. By Lemma~\ref{lemma Euler}, its closure, still denoted by $\mathcal{C}_p$, generates a strongly continuous group on $V$. On $V+iV$, let $E_u$ and $E_s$ be the sums of the generalized eigenspaces of $\mathcal{C}_p$ for eigenvalues with positive and negative real parts, respectively, and $\Pi_u,\Pi_s$ the corresponding spectral projections.

	\begin{theorem}\label{thm Euler}
	Let $p\in\Z^2$ with $|p|=R>1$ and let $a_p\in\C\setminus\{0\}$. For equation~\eqref{eq leuler} on the invariant Fourier subspace $V$ defined above, the following hold.
	\begin{enumerate}[label=(\arabic*),font=\upshape]
	\item\label{it:spec} The spectrum of $\mathcal{C}_p$ on $V+iV$ outside the imaginary axis consists of finitely many eigenvalues of finite algebraic multiplicity. Moreover,
	\begin{equation*}
	\dim E_u=\dim E_s=d_p(V).
	\end{equation*}

	\item\label{it:bounds} There exists a constant $M>0$ such that
	\begin{equation*}
	\|e^{t\mathcal{C}_p}v\|\leq M\|v\|,\quad v\in\ker\Pi_u,\;t\geq0.
	\end{equation*}
	If $d_p(V)>0$, set $\alpha=\min\operatorname{Re}\sigma(\mathcal{C}_p|_{E_u})$. Then for any $\gamma\in(0,\alpha)$, there exists a constant $c_\gamma>0$ such that
	\begin{equation*}
	\|e^{t\mathcal{C}_p}v\|\geq c_\gamma e^{\gamma t}\|\Pi_uv\|,\quad v\in V,\;t\geq0.
	\end{equation*}
	\end{enumerate}
	\end{theorem}

	Taking $V=E_R^\perp$ in Theorem~\ref{thm Euler}, we see that every shear $f_p$ with $|p|>1$ is linearly unstable. Indeed, at least one of $(1,0)$ and $(0,1)$ is not parallel to $p$, so that $d_p(V)>0$. In the next section, a perturbation may be confined to a proper invariant Fourier subspace $V$. We therefore need to know how many unstable directions lie in $V$.

	Let us mention that, for the full linearized Euler equation, Latushkin, Li and Stanislavova~\cite{LLS-04} obtained an upper bound on the number of eigenvalues off the imaginary axis by decomposing the equation into Fourier chains. This bound was later shown to be sharp by Dullin and Marangell~\cite{DM-24} when $\gcd(p_1,p_2)=1$.

    In what follows, we use the same Fourier decomposition. By an argument similar to that in~\cite[Section~4.2]{LX-19}, we show that on each nonparallel chain, the dimension of the unstable subspace is precisely the negative index of $F$ restricted to this chain.

	\vspace{0.6em}

	The role of the low modes can be seen from the quadratic form $F$ introduced in Section~\ref{Sec 2}. To this end, write $B(f,g)=-(\mathcal Kf\cdot\nabla)g$ in the sense of distributions. For any $z\in E_R$, we have $\mathcal Kz=R^{-2}\nabla^\perp z$ and hence $B(z,z)=0$. Linearizing $\partial_tw=B(w,w)$ around $z$, we obtain
	\begin{equation}\label{eq Bz}
	\partial_th=B(z,h)+B(h,z)=-(\mathcal Kz\cdot\nabla)\mathcal{L}h,
	\end{equation}
	where $\mathcal{L}=I-R^2(-\Delta)^{-1}$ and we used $B(h,z)=R^2(\mathcal Kz\cdot\nabla)(-\Delta)^{-1}h$. Since $\mathcal{L}$ vanishes on $E_R$, the transverse component $\xi=\mathsf Ph$ satisfies
	\begin{equation}\label{eq Euler}
	\partial_t\xi=\mathcal{C}_z\xi,\quad\mathcal{C}_z\xi=-\mathsf P(\mathcal Kz\cdot\nabla)\mathcal{L}\xi.
	\end{equation}
	For $z=f_p$, we have $\mathcal{C}_{f_p}=\mathcal{C}_p$. By Lemma~\ref{lemma Euler}, the group $e^{t\mathcal{C}_p}$ preserves $F$. Since $\mathcal{L}e_k=(1-R^2/|k|^2)e_k$, the negative weights in $F$ correspond precisely to the low modes.

	To prove Theorem~\ref{thm Euler}, we first count the unstable directions on each Fourier chain. We then sum over the finitely many nonparallel chains containing low modes and use the conservation of $F$ to bound $e^{t\mathcal{C}_p}$ on $\ker\Pi_u$.

	\subsection{Spectral decomposition on a Fourier chain}\label{Sec 3.1}

	Each $e_k$ involves both frequencies $k$ and $-k$. To study one Fourier chain at a time, we work in the complexification of $H$ and write
	\begin{equation*}
	v_k=\frac1{2\pi}\int_{\T^2}v(x)e^{-ik\cdot x}\mathrm{d}x,\quad\|v\|^2=\sum_{k\ne0}|v_k|^2,\quad F(v)=\langle\mathcal{L}v,v\rangle.
	\end{equation*}
	Fix $j\in\Z^2$ with $j\times p\ne0$ and set
	\begin{equation*}
	V_{j,p}=\{v\in E_R^\perp+iE_R^\perp:v_k=0\text{ for }k\notin j+\Z p\}.
	\end{equation*}
	By the assumption on $\Lambda$, we have $V_{j,p}\subset V+iV$ whenever $j\in\Lambda$. Along the chain $j+\Z p$, write
	\begin{equation*}
	s_n=1-\frac{R^2}{|j+np|^2},\quad\mathcal I=\{n\in\Z:s_n\ne0\},\quad d_{j,p}=\#\{n\in\Z:s_n<0\}.
	\end{equation*}
	Here $s_n<0$ precisely when $|j+np|<R$, and the indices excluded from $\mathcal I$ correspond to $|j+np|=R$. Since $0\notin j+\R p$, the intersection $(j+\R p)\cap B_{\R^2}(0,R)$ has length strictly less than $2R$. Thus at most two indices satisfy $s_n\leq0$, and they are consecutive if there are two.

	Using $(j+np)\times p=j\times p$, we deduce from~\eqref{eq Euler} that for any trigonometric polynomial $v\in E_R^\perp+iE_R^\perp$ and $n\in\mathcal I$,
	\begin{equation}\label{eq ShearAction}
	(\mathcal{C}_pv)_{j+np}=\frac{j\times p}{R^2}\big(\overline{a_p}s_{n+1}v_{j+(n+1)p}-a_ps_{n-1}v_{j+(n-1)p}\big).
	\end{equation}
	Thus the evolution on each chain is independent of the others. To remove the phase of $a_p$ and the sign of $j\times p$ in~\eqref{eq ShearAction}, we define $U\colon\ell^2(\mathcal I;\C)\to V_{j,p}$ by
	\begin{equation*}
	(Ux)_{j+np}=\left(\operatorname{sgn}(j\times p)\frac{a_p}{|a_p|}\right)^nx_n,\quad n\in\mathcal I.
	\end{equation*}
	The map $U$ is unitary since the factor in parentheses has modulus one. For simplicity, we still write $\mathcal L$ for $U^{-1}(\mathcal L|_{V_{j,p}})U$. Setting $x_n=0$ for $n\notin\mathcal I$, we have
	\begin{equation*}
	(\mathcal{L}x)_n=s_nx_n,\quad(Dx)_n=\gamma_j(x_{n+1}-x_{n-1}),\quad\gamma_j=\frac{|j\times p|\,|a_p|}{R^2}.
	\end{equation*}
	Substituting $v=Ux$ into~\eqref{eq ShearAction} for finitely supported $x$, we obtain
	\begin{equation*}
	(U^{-1}\mathcal{C}_pUx)_n=\gamma_j(s_{n+1}x_{n+1}-s_{n-1}x_{n-1})=(D\mathcal{L}x)_n.
	\end{equation*}
	Since $D\mathcal{L}$ is bounded and $\mathcal{C}_p$ is closed, this identity extends to all $x\in\ell^2(\mathcal I;\C)$. Thus
	\begin{equation}\label{eq ChainReduction}
	\mathcal T:=U^{-1}(\mathcal{C}_p|_{V_{j,p}})U=D\mathcal{L},\quad D^*=-D,\quad F(Ux)=\langle\mathcal{L}x,x\rangle=\sum_{n\in\mathcal I}s_n|x_n|^2.
	\end{equation}

	It follows from~\eqref{eq ChainReduction} that the negative index of $F$ on $V_{j,p}$ is $d_{j,p}$. We now show that this is also the dimension of the unstable subspace of $\mathcal T$. We use the same notation for the spectral subspaces of $\mathcal T$ as for $\mathcal{C}_p$ and write $E_c(\mathcal T)=\ker\Pi_u(\mathcal T)\cap\ker\Pi_s(\mathcal T)$.

	\begin{lemma}\label{lemma Chain}
	Let $p,j\in\Z^2$ with $|p|=R>1$ and $j\times p\ne0$, and let $a_p\in\C\setminus\{0\}$. For the operator $\mathcal T=D\mathcal{L}$ on $\ell^2(\mathcal I;\C)$ defined by~\eqref{eq ChainReduction}, the following hold.
	\begin{enumerate}[label=(\arabic*),font=\upshape]
	\item\label{it:count} The spectrum of $\mathcal T$ outside the imaginary axis consists of finitely many eigenvalues of finite algebraic multiplicity. Moreover,
	\begin{equation*}
	\dim E_u(\mathcal T)=\dim E_s(\mathcal T)=d_{j,p}.
	\end{equation*}

	\item\label{it:center} There exists a constant $c>0$ such that
	\begin{equation*}
	\langle\mathcal{L}x,x\rangle\geq c\|x\|^2,\quad x\in E_c(\mathcal T).
	\end{equation*}

	\item\label{it:decay} There exist constants $\delta,C>0$ such that
	\begin{equation*}
	\sum_{n\in\mathcal I}e^{2\delta|n|}|x_n|^2\leq C\|x\|^2,\quad x\in E_u(\mathcal T)\oplus E_s(\mathcal T).
	\end{equation*}
	\end{enumerate}
	\end{lemma}

	\begin{proof}
	To prove~\textup{\ref{it:count}}, we first bound $\dim E_u(\mathcal T)$ and $\dim E_s(\mathcal T)$ by $d_{j,p}$. Since $|s_n|\geq1/(R^2+1)$ for $n\in\mathcal I$, $\mathcal{L}$ is boundedly invertible with negative index $d_{j,p}$. Recalling that $\mathcal T=D\mathcal{L}$ and $D^*=-D$, we have
	\begin{equation*}
	\mathcal T^*\mathcal{L}+\mathcal{L}\mathcal T=\mathcal{L}(D^*+D)\mathcal{L}=0,\quad\partial_t(e^{t\mathcal T^*}\mathcal{L}e^{t\mathcal T})=e^{t\mathcal T^*}(\mathcal T^*\mathcal{L}+\mathcal{L}\mathcal T)e^{t\mathcal T}=0.
	\end{equation*}
	In particular, for any $x,y\in\ell^2(\mathcal I;\C)$ and $t\in\R$,
	\begin{equation}\label{eq ChainConservation}
	\langle\mathcal{L}e^{t\mathcal T}x,e^{t\mathcal T}y\rangle=\langle\mathcal{L}x,y\rangle.
	\end{equation}

	Note that $\mathcal{L}-I$ is compact since $s_n\to1$ as $|n|\to\infty$. For $\operatorname{Re}\lambda\ne0$, write
	\begin{equation*}
	\lambda I-\mathcal T=(\lambda I-D)\big[I-(\lambda I-D)^{-1}D(\mathcal{L}-I)\big].
	\end{equation*}
	Here the operator $(\lambda I-D)^{-1}D(\mathcal{L}-I)$ is compact and analytic in each open half-plane. Since $\lambda I-\mathcal T$ is invertible for $|\lambda|>\|\mathcal T\|$, it follows from the analytic Fredholm theorem that the spectrum of $\mathcal T$ off $i\R$ consists of isolated eigenvalues of finite algebraic multiplicity.

	Let $E$ be any finite sum of generalized eigenspaces $E_\lambda(\mathcal T)$ with $\operatorname{Re}\lambda>0$. For any $x,y\in E$, it follows from~\eqref{eq ChainConservation} that
	\begin{equation*}
	\langle\mathcal{L}x,y\rangle=\langle\mathcal{L}e^{-t\mathcal T}x,e^{-t\mathcal T}y\rangle\rightarrow0\quad\text{as }t\to\infty.
	\end{equation*}
	Taking $y=x$ and separating the positive and negative weights, one has
	\begin{equation*}
	\frac1{R^2+1}\sum_{s_n>0}|x_n|^2\leq\sum_{s_n>0}s_n|x_n|^2=\sum_{s_n<0}|s_n|\,|x_n|^2.
	\end{equation*}
	Thus the map $x\mapsto(x_n)_{s_n<0}$ is injective on $E$, so $\dim E\leq d_{j,p}$. As $E$ is arbitrary, we infer that $\dim E_u(\mathcal T)\leq d_{j,p}$. Replacing $t$ by $-t$, one obtains the same bound for $E_s(\mathcal T)$ and the identity $\langle\mathcal{L}x,y\rangle=0$ for all $x,y\in E_s(\mathcal T)$. In particular, $\mathcal T$ has only finitely many eigenvalues off $i\R$.

	For simplicity, we omit $\mathcal T$ from the notation for its spectral subspaces and projections. Since $\mathcal T^*=-\mathcal{L}\mathcal T\mathcal{L}^{-1}$, the spectrum of $\mathcal T$ is symmetric about $i\R$ and the Riesz projections satisfy $\Pi_\lambda^*\mathcal{L}=\mathcal{L}\Pi_{-\overline\lambda}$. Summing these identities over the eigenvalues in each half-plane, we obtain
	\begin{equation}\label{eq Projection identity}
	\Pi_u^*\mathcal{L}=\mathcal{L}\Pi_s,\quad\Pi_s^*\mathcal{L}=\mathcal{L}\Pi_u.
	\end{equation}
	It follows that $m:=\dim E_u=\dim E_s\leq d_{j,p}$. If $x\in E_u$ is $\mathcal{L}$-orthogonal to $E_s$, then $\langle\mathcal{L}x,y\rangle=\langle\mathcal{L}x,\Pi_sy\rangle=0$ for all $y$, so $x=0$. We may thus choose bases $\{u_i^+\}_{i=1}^m$ of $E_u$ and $\{u_i^-\}_{i=1}^m$ of $E_s$ such that $\langle\mathcal{L}u_i^+,u_j^-\rangle=\delta_{ij}$. In these bases the Gram matrix of the form on $E_u\oplus E_s$ satisfies
	\begin{equation*}
	\begin{pmatrix}
	0&I_m\\
	I_m&0
	\end{pmatrix}\binom{a}{\pm a}=\pm\binom{a}{\pm a},\quad a\in\C^m.
	\end{equation*}
	Thus the form has signature $(m,m)$ on $E_u\oplus E_s$.

	\vspace{0.6em}
	To prove the reverse inequality, we first show that $\mathcal T$ has no eigenvalues on $i\R$. Suppose that $\mathcal Tx=i\lambda x$ with $\lambda\in\R$. Then
	\begin{equation*}
	\gamma_j(s_{n+1}x_{n+1}-s_{n-1}x_{n-1})=i\lambda x_n,\quad n\in\mathcal I.
	\end{equation*}
	For $\lambda=0$, set $y_n=s_nx_n$. By the geometry of the chain, for each $n\in\mathcal I$ one can choose $\iota\in\{-1,1\}$ such that $n+\iota q\in\mathcal I$ for all $q\in\N$. Since $y\in\ell^2$, we have
	\begin{equation*}
	y_n=y_{n+2\iota}=y_{n+4\iota}=\cdots=0,
	\end{equation*}
	which implies that $x=0$.

	For $\lambda\ne0$, we extend the recurrence to $\Z$ to use Fourier series. Let us set
	\begin{equation*}
	\widetilde x_n=\frac{\gamma_j}{i\lambda}(s_{n+1}x_{n+1}-s_{n-1}x_{n-1}),\quad n\in\Z.
	\end{equation*}
	Then $\widetilde x_n=x_n$ for $n\in\mathcal I$ and $s_n=0$ otherwise. Since $\Z\setminus\mathcal I$ is finite, one has $\widetilde x\in\ell^2(\Z;\C)$ and
	\begin{equation*}
	i\lambda\widetilde x_n=\gamma_j(s_{n+1}\widetilde x_{n+1}-s_{n-1}\widetilde x_{n-1}),\quad n\in\Z.
	\end{equation*}
	For $a=(j\cdot p)/R^2$ and $\rho=(j\times p)/R^2$, let us define
	\begin{equation*}
	X(\theta)=\sum_{n\in\Z}\widetilde x_ne^{i(n+a)\theta},\quad\phi(\theta)=\sum_{n\in\Z}(1-s_n)\widetilde x_ne^{i(n+a)\theta}.
	\end{equation*}
	Multiplying the recurrence by $e^{i(n+a)\theta}$ and summing over $n\in\Z$ in $L^2(0,2\pi)$, we calculate that
	\begin{equation}\label{eq: recurrence of X phi}
	i\lambda X=\gamma_j(e^{-i\theta}-e^{i\theta})\sum_{n\in\Z}s_n\widetilde x_ne^{i(n+a)\theta}=-2i\gamma_j\sin\theta\,(X-\phi).
	\end{equation}
	On the other hand, since $1-s_n=((n+a)^2+\rho^2)^{-1}$, one has $\phi\in H^2(0,2\pi)$ and
	\begin{equation}\label{eq: relation of X phi}
	X=-\phi''+\rho^2\phi.
	\end{equation}
	Set $u(\theta)=\sin\theta$ and $\chi=-\lambda/(2\gamma_j)$. By~\eqref{eq: recurrence of X phi}, we have $(u-\chi)X=u\phi$. Combining this with~\eqref{eq: relation of X phi} and using $u''=-u$, we obtain on $\{u\ne\chi\}$
	\begin{align}\label{eq boundary term}
	\left|\phi'-\frac{u'}{u-\chi}\phi\right|^2+\rho^2|\phi|^2&=|\phi'|^2+\left(\rho^2-\frac{u}{u-\chi}\right)|\phi|^2-\left(\frac{u'}{u-\chi}|\phi|^2\right)'\notag\\
	&=\left(\operatorname{Re}(\phi'\overline\phi)-\frac{u'}{u-\chi}|\phi|^2\right)'.
	\end{align}

	Before integrating~\eqref{eq boundary term}, we estimate the boundary terms at the zeros of $u-\chi$. Since $\chi\ne0$ and $\phi/(u-\chi)=(X-\phi)/\chi$ almost everywhere, for any $\theta_0$ with $u(\theta_0)=\chi$,
	\begin{equation*}
	\int_0^{2\pi}\frac{|\phi(\theta)|^2}{|\theta-\theta_0|^2}\mathrm{d}\theta\leq\int_0^{2\pi}\left|\frac{\phi}{u-\chi}\right|^2\mathrm{d}\theta=\frac1{\chi^2}\int_0^{2\pi}|X-\phi|^2\mathrm{d}\theta<\infty.
	\end{equation*}
	This implies that $\phi(\theta_0)=0$ and $|\phi(\theta)|\leq\|\phi'\|_{L^\infty}|\theta-\theta_0|$. Since $u-\chi$ has only simple or double zeros, it follows from Taylor's formula that $|u'/(u-\chi)|\leq C|\theta-\theta_0|^{-1}$ near $\theta_0$. Consequently,
	\begin{equation*}
	\left|\operatorname{Re}(\phi'\overline\phi)-\frac{u'}{u-\chi}|\phi|^2\right|\leq\|\phi'\|_{L^\infty}|\phi|+\left|\frac{u'}{u-\chi}\right||\phi|^2\leq C|\theta-\theta_0|.
	\end{equation*}
	For each component $(\alpha,\beta)$ of $\{\theta\in(0,2\pi):u(\theta)\ne\chi\}$, integrate~\eqref{eq boundary term} over $(\alpha+\varepsilon,\beta-\varepsilon)$ and let $\varepsilon\to0$. Summing over the components and using the above estimate, we obtain
	\begin{equation*}
	\int_0^{2\pi}\left(\left|\phi'-\frac{u'}{u-\chi}\phi\right|^2+\rho^2|\phi|^2\right)\mathrm{d}\theta=\left[\operatorname{Re}(\phi'\overline\phi)-\frac{u'}{u-\chi}|\phi|^2\right]_0^{2\pi}=0.
	\end{equation*}
	The endpoint terms cancel since $\phi$ and $\phi'$ acquire the same factor $e^{2\pi ia}$ under translation by $2\pi$. As $\rho\ne0$, we conclude that $\phi=0$. It follows from~\eqref{eq: relation of X phi} that $X=0$ and hence $x=0$.

	\vspace{0.6em}
	Since $(i\mathcal T)^*\mathcal{L}=\mathcal{L}(i\mathcal T)$ and $\mathcal{L}$ has negative index $d_{j,p}$, we can apply Pontryagin's invariant subspace theorem~\cite[Theorem~3]{CP-10} to find a $\mathcal T$-invariant nonpositive subspace $N_*$ of dimension $d_{j,p}$. As $\mathcal T$ has no eigenvalues on $i\R$, it follows from the Jordan decomposition of $\mathcal T|_{N_*}$ that
	\begin{equation*}
	N_*=\bigoplus_{\lambda\in\sigma(\mathcal T|_{N_*})}\big(N_*\cap E_\lambda(\mathcal T)\big)\subset E_u\oplus E_s.
	\end{equation*}
	In view of the signature $(m,m)$ on $E_u\oplus E_s$, we have
	\begin{equation*}
	d_{j,p}=\dim N_*\leq m=\dim E_u=\dim E_s\leq d_{j,p}.
	\end{equation*}

	\vspace{0.6em}
	We next prove~\textup{\ref{it:center}}. By~\eqref{eq Projection identity}, $(\Pi_u+\Pi_s)^*\mathcal{L}=\mathcal{L}(\Pi_u+\Pi_s)$. This implies that $E_c$ is $\mathcal{L}$-orthogonal to $E_u\oplus E_s$. If $\langle\mathcal{L}x,x\rangle\leq0$ for some nonzero $x\in E_c$, then $N_*\oplus\C x$ would be nonpositive of dimension $d_{j,p}+1$, a contradiction. Thus $\langle\mathcal{L}x,x\rangle>0$ for all nonzero $x\in E_c$.

	Consequently, the self-adjoint operator on $E_c$ associated with $\langle\mathcal{L}x,y\rangle$, $x,y\in E_c$, is positive and injective. Since $\mathcal{L}-I$ is compact, this operator is a compact perturbation of the identity on $E_c$, hence boundedly invertible by the Fredholm alternative. Thus there exists $c>0$ such that
	\begin{equation*}
	\langle\mathcal{L}x,x\rangle\geq c\|x\|^2,\quad x\in E_c.
	\end{equation*}

	\vspace{0.6em}
	It remains to prove~\textup{\ref{it:decay}}. Fix $\lambda\in\sigma(\mathcal T)\setminus i\R$ and let $\Gamma_\lambda$ be a positively oriented circle enclosing only $\lambda$ in $\sigma(\mathcal T)$. For $\delta>0$ and $N\in\N^+$, set
	\begin{equation*}
	(A_Nx)_n=\omega_nx_n,\quad\omega_n=e^{\delta\min\{|n|,N\}}.
	\end{equation*}
	Since $A_N$ commutes with $\mathcal{L}$ and $|\omega_n/\omega_{n\pm1}-1|\leq e^\delta-1$, it follows from $\mathcal T=D\mathcal{L}$ that
	\begin{equation*}
	\|A_N\mathcal TA_N^{-1}-\mathcal T\|\leq\|A_NDA_N^{-1}-D\|\|\mathcal{L}\|\leq2\gamma_j\|\mathcal{L}\|(e^\delta-1).
	\end{equation*}
	Since $(\zeta I-\mathcal T)^{-1}$ is uniformly bounded on $\Gamma_\lambda$, we may choose $\delta>0$ small enough that, for all $N\in\N^+$ and $\zeta\in\Gamma_\lambda$,
	\begin{equation*}
	\|A_N(\zeta I-\mathcal T)^{-1}A_N^{-1}\|=\|(\zeta I-A_N\mathcal TA_N^{-1})^{-1}\|\leq2\|(\zeta I-\mathcal T)^{-1}\|.
	\end{equation*}
	By the Riesz formula,
	\begin{equation*}
	\Pi_\lambda=\frac1{2\pi i}\int_{\Gamma_\lambda}(\zeta I-\mathcal T)^{-1}\mathrm{d}\zeta,\quad\sup_{N\in\N^+}\|A_N\Pi_\lambda A_N^{-1}\|<\infty.
	\end{equation*}
	Note that $\Pi_\lambda$ maps finitely supported sequences onto a dense subspace of the finite-dimensional space $E_\lambda(\mathcal T)$. Thus, for any $x\in E_\lambda(\mathcal T)$, we may write $x=\Pi_\lambda f$ with $f$ finitely supported. Then
	\begin{equation*}
	\|A_Nx\|^2=\|A_N\Pi_\lambda A_N^{-1}A_Nf\|^2\leq C\|A_Nf\|^2\leq C\sum_{n\in\supp f}e^{2\delta|n|}|f_n|^2<\infty.
	\end{equation*}
	Letting $N\to\infty$ and applying the monotone convergence theorem, we conclude that
	\begin{equation*}
	\sum_{n\in\mathcal I}e^{2\delta|n|}|x_n|^2=\lim_{N\to\infty}\|A_Nx\|^2<\infty.
	\end{equation*}
	By~\textup{\ref{it:count}}, we may choose a common $\delta>0$ for all such $\lambda$. Thus~\textup{\ref{it:decay}} follows from the equivalence of norms on the finite-dimensional space $E_u\oplus E_s$. This completes the proof.
	\end{proof}

	\subsection{Proof of Theorem~\ref{thm Euler}}\label{Sec 3.2}

	We now pass from a single Fourier chain to the invariant subspace $V$. Only finitely many chains contain low modes. On the remaining chains, we use the conservation of $F$ to bound the solution group uniformly.

	\begin{proof}[Proof of Theorem~\ref{thm Euler}]
	We first prove~\textup{\ref{it:spec}}. Let $\mathsf P_\parallel$ denote the orthogonal projection in $V$ onto low modes parallel to $p$, and write $V_\parallel$ for both $\mathsf P_\parallel V$ and its complexification. Choose one low frequency $j$ from each nonparallel chain meeting $\{k\in\Lambda:0<|k|<R\}$ and denote the set of representatives by $\mathcal R_p$. Since distinct chains are disjoint, we have the orthogonal decomposition
	\begin{equation}\label{eq FourierSplitting}
	V+iV=V_\parallel\oplus\bigoplus_{j\in\mathcal R_p}V_{j,p}\oplus V_*,
	\end{equation}
	where $V_*$ is the orthogonal complement of the other summands. By~\eqref{eq ShearAction} and the fact that $\mathcal{C}_p$ vanishes on modes parallel to $p$, the corresponding Fourier projections commute with $\mathcal{C}_p$ on smooth functions. By closure, they commute with the generator and hence with $e^{t\mathcal{C}_p}$.

	Note that the first two summands in~\eqref{eq FourierSplitting} contain all low modes in $V$. Hence every frequency in $V_*$ satisfies $|k|>R$. Since $|k|^2$ and $R^2$ are integers, it follows that $|k|^2\geq R^2+1$ and hence
	\begin{equation}\label{eq HighModes}
	\frac{\|w\|^2}{R^2+1}\leq F(w)=\sum_{|k|>R}\left(1-\frac{R^2}{|k|^2}\right)|w_k|^2\leq\|w\|^2,\quad w\in V_*.
	\end{equation}
	By Lemma~\ref{lemma Euler}, $F(e^{t\mathcal{C}_p}w)=F(w)$ for all $t\in\R$. This implies that $e^{t\mathcal{C}_p}$ is unitary on $V_*$ in the equivalent norm $F^{1/2}$, so that $\sigma(\mathcal{C}_p|_{V_*})\subset i\R$. On $V_\parallel$ the group is the identity.

	\vspace{0.6em}
	We now count the unstable and stable directions. By~\eqref{eq ChainReduction}, $\mathcal{C}_p|_{V_{j,p}}$ is unitarily equivalent to $\mathcal T$ for each $j\in\mathcal R_p$. Since $\mathcal R_p$ is finite, it follows from Lemma~\ref{lemma Chain}~\textup{\ref{it:count}} that the spectrum of $\mathcal{C}_p$ off $i\R$ consists of finitely many eigenvalues of finite algebraic multiplicity. Summing over $j\in\mathcal{R}_p$, we compute the dimensions
	\begin{equation*}
	\dim_\C E_u=\dim_\C E_s=\sum_{j\in\mathcal R_p}d_{j,p}=\sum_{j\in\mathcal R_p}\#\{n\in\Z:0<|j+np|<R\}=d_p(V).
	\end{equation*}
	Since $\mathcal{C}_p$ is real, $E_u$ and $E_s$ are invariant under complex conjugation. Denoting by $\mathsf P_l$ the orthogonal projection onto the low modes, we thus obtain
	\begin{equation*}
	\dim_\R(E_r\cap V)=\dim_\C E_r=d_p(V)=\dim_\R\mathsf P_lV-\dim_\R\mathsf P_\parallel V,\quad r=u,s.
	\end{equation*}

	\vspace{0.6em}
	To prove~\textup{\ref{it:bounds}}, we first estimate the evolution on $\ker\Pi_u$. By~\eqref{eq FourierSplitting} and the Riesz formula,
	\begin{equation}\label{eq UnstableProjection}
	\Pi_r|_{V_\parallel\oplus V_*}=0,\quad\Pi_r|_{V_{j,p}}=\Pi_r(\mathcal{C}_p|_{V_{j,p}}),\quad j\in\mathcal R_p,\;r=u,s.
	\end{equation}
	Set $\Pi_c=I-\Pi_u-\Pi_s-\mathsf P_\parallel$ and $E_c=\Ran\Pi_c$. Then
	\begin{equation}\label{eq EulerKernels}
	\ker\Pi_u=E_s\oplus V_\parallel\oplus E_c,\quad\ker\Pi_s=E_u\oplus V_\parallel\oplus E_c.
	\end{equation}
	Recall from Lemma~\ref{lemma Euler} that $\mathcal{C}_p^*=-\mathcal{L}\mathcal{C}_p\mathcal{L}^{-1}$. Thus the spectrum of $\mathcal{C}_p$ is symmetric about $i\R$. Arguing as in~\eqref{eq Projection identity} and using the fact that $\mathsf P_\parallel$ commutes with $\mathcal{L}$, we have
	\begin{equation}\label{eq EulerProjections}
	\Pi_u^*\mathcal{L}=\mathcal{L}\Pi_s,\quad\Pi_s^*\mathcal{L}=\mathcal{L}\Pi_u,\quad\Pi_c^*\mathcal{L}=\mathcal{L}\Pi_c.
	\end{equation}
	For $x\in E_u$ and $y\in V+iV$, it follows from~\eqref{eq EulerProjections} that $\langle\mathcal{L}x,y\rangle=\langle\mathcal{L}x,\Pi_sy\rangle$. Since $\mathcal{L}$ is invertible on $V+iV$ and $\dim E_u=\dim E_s$, the pairing between $E_u$ and $E_s$ is nondegenerate.

	We claim that $F$ is coercive on $E_c$. Indeed, by~\eqref{eq UnstableProjection},
	\begin{equation*}
	E_c=V_*\oplus\bigoplus_{j\in\mathcal R_p}(E_c\cap V_{j,p}).
	\end{equation*}
	By~\eqref{eq ChainReduction} and Lemma~\ref{lemma Chain}~\textup{\ref{it:center}}, $F$ is coercive on each $E_c\cap V_{j,p}$. Since the Fourier supports are disjoint and $\mathcal R_p$ is finite, we infer from~\eqref{eq HighModes} and these bounds that $F(w)\geq c\|w\|^2$ on $E_c$ for some $c>0$. By the invariance of $E_c$ and Lemma~\ref{lemma Euler},
	\begin{equation}\label{eq CenterBound}
	c\|e^{t\mathcal{C}_p}w\|^2\leq F(e^{t\mathcal{C}_p}w)=F(w)\leq\|\mathcal{L}\|\|w\|^2,\quad w\in E_c,\;t\in\R.
	\end{equation}
	On the finite-dimensional space $E_s$, all eigenvalues of $\mathcal{C}_p$ have negative real parts. Hence $\|e^{t\mathcal{C}_p}|_{E_s}\|\leq Ce^{-ct}$ for some $c>0$ and all $t\geq0$. Combining this estimate with~\eqref{eq EulerKernels} and~\eqref{eq CenterBound}, we conclude that for any $v\in\ker\Pi_u$ and $t\geq0$,
	\begin{align*}
	\|e^{t\mathcal{C}_p}v\|\leq\|e^{t\mathcal{C}_p}\Pi_sv\|+\|\mathsf P_\parallel v\|+\|e^{t\mathcal{C}_p}\Pi_cv\|\leq Ce^{-ct}\|\Pi_sv\|+\|\mathsf P_\parallel v\|+C\|\Pi_cv\|\leq M\|v\|.
	\end{align*}

	\vspace{0.6em}
	Finally, let $d_p(V)>0$ and $\gamma\in(0,\alpha)$. By the Jordan form of $\mathcal{C}_p|_{E_u}$, there is $C_\gamma>0$ such that
	\begin{equation}\label{eq SpectralGap}
	\big\|e^{-t\mathcal{C}_p}|_{E_u}\big\|\leq C_\gamma e^{-\gamma t},\quad t\geq0.
	\end{equation}
	As $\Pi_u$ commutes with $e^{t\mathcal{C}_p}$, applying~\eqref{eq SpectralGap} to $e^{t\mathcal{C}_p}\Pi_uv\in E_u$, we have for any $v\in V$ and $t\geq0$,
	\begin{align*}
	\|\Pi_uv\|=\|e^{-t\mathcal{C}_p}e^{t\mathcal{C}_p}\Pi_uv\|\leq C_\gamma e^{-\gamma t}\|e^{t\mathcal{C}_p}\Pi_uv\|=C_\gamma e^{-\gamma t}\|\Pi_ue^{t\mathcal{C}_p}v\|\leq C_\gamma\|\Pi_u\|e^{-\gamma t}\|e^{t\mathcal{C}_p}v\|.
	\end{align*}
	This proves~\textup{\ref{it:bounds}} with $c_\gamma=(C_\gamma\|\Pi_u\|)^{-1}$ and completes the proof.
	\end{proof}

	To study perturbations of $f_p$ in the next section, we shall also need the following regularity estimate for the spectral projections and their adjoints.

	\begin{corollary}\label{cor EulerRows}
	Under the assumptions of Theorem~\ref{thm Euler}, there exist constants $\sigma,C>0$ such that
	\begin{equation}\label{eq EulerRows}
	\sum_{k\ne0}e^{2\sigma|k|}\big(|(\Pi_rv)_k|^2+|(\Pi_r^*v)_k|^2\big)\leq C\|v\|^2,\quad v\in V,\;r=u,s.
	\end{equation}
	\end{corollary}

	\begin{proof}
	Since $\mathcal R_p$ is finite, choose a common $\delta>0$ in Lemma~\ref{lemma Chain}~\textup{\ref{it:decay}} for all $j\in\mathcal R_p$. Taking $\sigma=\delta/R$ and using $|j|<R$, one has for any $x\in E_u(\mathcal T)\oplus E_s(\mathcal T)$,
	\begin{equation*}
	\sum_{k\ne0}e^{2\sigma|k|}|(Ux)_k|^2=\sum_{n\in\mathcal I}e^{2\sigma|j+np|}|x_n|^2\leq e^{2\delta}\sum_{n\in\mathcal I}e^{2\delta|n|}|x_n|^2\leq C\|x\|^2.
	\end{equation*}
	Summing over the chains and using the disjointness of their Fourier supports, we deduce from~\eqref{eq ChainReduction} and~\eqref{eq UnstableProjection} that
	\begin{equation*}
	\sum_{k\ne0}e^{2\sigma|k|}|(\Pi_rv)_k|^2\leq C\|\Pi_rv\|^2\leq C\|v\|^2,\quad v\in V,\;r=u,s.
	\end{equation*}
	Moreover, by~\eqref{eq EulerProjections},
	\begin{equation*}
	\Pi_u^*=\mathcal{L}\Pi_s\mathcal{L}^{-1},\quad\Pi_s^*=\mathcal{L}\Pi_u\mathcal{L}^{-1}.
	\end{equation*}
	Since $\mathcal{L}$ and $\mathcal{L}^{-1}$ are bounded Fourier multipliers on $V$, the estimate extends to $\Pi_u^*$ and $\Pi_s^*$. This proves~\eqref{eq EulerRows}. For $\mathsf P_\parallel$, it follows from finite Fourier support. This completes the proof.
	\end{proof}

	\section{Positive stationary normal growth}\label{Sec 4}

	In this section, we investigate whether the instability of steady Euler shears persists along the stationary solutions of~\eqref{eq z} for $R>1$. Since the growth rate of a transverse perturbation depends on its direction, we normalize the solution of~\eqref{eq J} by the $L^2$-norm of its low modes. The normalized perturbation $v$ then satisfies
	\begin{equation}\label{eq normalized}
	\begin{cases}
	\partial_tv=\nu\Delta v+\mathcal{C}_zv-h_\nu(z,v)v,\quad x\in\T^2,\;t>0,\\
	v(0,\cdot)=v_0(\cdot),
	\end{cases}
	\end{equation}
	which is posed on the subset
	\begin{equation*}
	\Sigma=\{v\in E_R^\perp:F(v)\le0,\ \|\mathsf P_lv\|=1\}.
	\end{equation*}
	Here $\mathsf P_l\colon H\rightarrow\overline{\operatorname{span}\{e_k:0<|k|<R\}}^{\,H}$ denotes the orthogonal projection and
	\begin{equation*}
	\mathcal{C}_zv=-\mathsf P(\mathcal{K}z\cdot\nabla)\mathcal{L}v,\quad h_\nu(z,v)=-\nu\|\nabla\mathsf P_lv\|^2+\langle\mathsf P_lv,\mathsf P_l\mathcal{C}_zv\rangle.
	\end{equation*}

	\vspace{0.3em}

	If the noise acts in a single Fourier direction, the stationary solution of~\eqref{eq z} is a shear flow. In this case, the low modes parallel to the forced wave vector do not interact with the shear and thus decay exponentially. To exclude such modes, we first identify the directions in which the noise acts and set
	\begin{equation*}
	\mathcal Z_R=\{k\in\Z^2_+:|k|=R,\ b_k\neq0\;\;\text{or}\;\;b_{-k}\neq0\}.
	\end{equation*}
	For $\#\mathcal Z_R\ge2$, set $\mathcal H=H$. For $\mathcal Z_R=\{p\}$, we take $q\in\{(1,0),(0,1)\}$ with $q\times p\ne0$ and set
	\begin{equation}\label{eq ChosenSpace}
	\mathcal H=\overline{\operatorname{span}\{e_k:k\in(\Z p+\Z q)\setminus\{0\}\}}^{\,H}.
	\end{equation}

	\begin{theorem}\label{thm growth}
	For equations~\eqref{eq z}, \eqref{eq normalized}, assume that $R>1$ and at least one of the coefficients $\{b_k\}_{|k|=R}$ is nonzero. Then for any $\nu>0$, the process $(z,v)$ admits an invariant probability measure on $(E_R\cap\mathcal H)\times(\Sigma\cap\mathcal H)$. Moreover, there exist constants $c,\nu_0>0$ such that for any $\nu\in(0,\nu_0)$, every such invariant measure $\overline\mu$ satisfies
	\begin{equation}\label{eq growth}
	\int h_\nu(z,v)\mathrm{d}\overline\mu(z,v)\geq\frac c{\sqrt\nu}.
	\end{equation}
	\end{theorem}

	Theorem~\ref{thm growth} reveals a connection between the linear instability of steady Euler shears and the failure of unique ergodicity for the stochastic Navier--Stokes equation. As we shall see in Section~\ref{Sec 5}, this instability persists along the stationary dynamics on $E_R$ at small viscosity and leads to the coexistence of distinct ergodic invariant measures on $H$.

	\subsection{Reduction to finite-time amplification}\label{Sec 4.1}
	We reduce the proof of~\eqref{eq growth} to a finite-time estimate for the linearized equation~\eqref{eq J}. We begin with a priori estimates for~\eqref{eq J} and~\eqref{eq normalized}. In particular, the normalization by the low modes is well defined for all time. Recall the definitions of $F$ and $G$ in Section~\ref{Sec 2}. The following lemma is proved in Appendix~\ref{App estimates}.

	\begin{lemma}\label{lemma NormalEstimates}

	For equations \eqref{eq J}, \eqref{eq normalized}, assume that $R>1,\nu,T>0$, then the following hold.
	\begin{enumerate}[label=(\arabic*),font=\upshape]
	\item\label{it:linear} For any $z\in C([0,T];E_R)$, $m\in\N$ and $\xi_0\in H^m\cap E_R^\perp$, equation~\eqref{eq J} with initial value $\xi_0$ admits a unique solution $\xi\in C([0,T];H^m)\cap L^2(0,T;H^{m+1})$. Moreover, for almost every $t\in(0,T)$,
	\begin{align}
	\partial_t\|\xi\|_{H^m}^2+2\nu\|\xi\|_{H^{m+1}}^2&\leq C_{R,m}\|z\|\|\xi\|_{H^m}^2,\label{eq LinearSobolev}\\
	-\partial_tF(\xi)-2\nu R^2F(\xi)&=2\nu G(\xi).\label{eq balance}
	\end{align}

	\item\label{it:normal} For any $z\in C([0,T];E_R)$ and $v_0\in\Sigma$, let $\xi$ solve~\eqref{eq J} with initial value $v_0$. Then $\inf_{0\leq t\leq T}\|\mathsf P_l\xi(t)\|>0$ and $v=\xi/\|\mathsf P_l\xi\|$ is the unique solution of~\eqref{eq normalized} in $C([0,T];\Sigma)$ with initial value $v_0$. Moreover,
	\begin{align}
	|h_\nu(z(t),v(t))|&\leq C_R(\nu+\|z(t)\|),\quad t\in[0,T],\notag\\
	\log\|\mathsf P_l\xi(t)\|&=\int_0^th_\nu(z(s),v(s))\mathrm{d}s\geq-C_R\left(\nu t+\int_0^t\|z(s)\|\mathrm{d}s\right),\quad t\in[0,T],\label{eq rate}\\
	\partial_t\|v\|^2+2\nu\|\nabla v\|^2&\leq C_R(\nu+\|z\|),\quad\text{for a.e. }t\in(0,T).\label{eq NormalEnergy}
	\end{align}

	\item\label{it:Feller} For equation~\eqref{eq J}, the solution map
	\begin{equation}\label{eq LinearContinuity}
	C([0,T];E_R)\times E_R^\perp\ni(z,\xi_0)\longmapsto\xi\in C([0,T];E_R^\perp)
	\end{equation}
	is Lipschitz continuous on bounded sets. In particular, the Markov process $(z(t),v(t))$ associated with~\eqref{eq z}, \eqref{eq normalized} is Feller on $E_R\times\Sigma$.
	\end{enumerate}
	\end{lemma}

	\vspace{0.6em}
	We now give a criterion for~\eqref{eq growth} in Theorem~\ref{thm growth} that can be checked on $[0,1]$. When $(z,v)$ is stationary and $\xi_0=v_0$, the integral in~\eqref{eq growth} equals the expected logarithmic growth of $\|\xi\|$ over this interval. By Lemma~\ref{lemma NormalEstimates}, we can control the loss when $\|\xi\|$ decreases. It thus suffices to bound the probability of amplification from below.

	Following~\cite{BPS-24,HS-26}, we rescale the shell process so that its invariant measure is independent of $\nu$. More precisely, we set $Z(t)=\sqrt\nu z(\sqrt\nu t)$ and make the same time change in~\eqref{eq J}. Setting $\varepsilon=\nu^{3/2}$ and denoting the rescaled Brownian motion $\nu^{-1/4}W(\sqrt\nu t)$ again by $W$, we obtain
	\begin{equation}\label{eq GeneralNormal}
	\mathrm{d}Z=-\varepsilon R^2Z\mathrm{d}t+\sqrt\varepsilon Q\mathrm{d}W,\quad\partial_t\xi=\mathcal{D}_Z\xi,\quad\mathcal{D}_z=\varepsilon\Delta+\mathcal{C}_z,
	\end{equation}
	where $Q$ is given by~\eqref{eq zeta}. The first equation in~\eqref{eq GeneralNormal} has the unique invariant measure $\widehat\mu_0=\mathcal N(0,QQ^*/(2R^2))$. For $0\leq s\leq t$, we denote by $\mathcal J^\varepsilon_{t,s}(Z)$ the solution operator of the second equation from time $s$ to $t$ along the path $Z$. We write $\Pb_{z,v}$ and $\E_{z,v}$ for the probability and expectation corresponding to $(Z_0,\xi_0)=(z,v)$.

	\vspace{0.3em}

	When the noise acts in several directions, the choice of the shear may depend on the Fourier support of the initial perturbation. We therefore formulate the amplification estimate separately on each invariant Fourier subspace. If $\#\mathcal Z_R=1$, we take $V=E_R^\perp\cap\mathcal H$. If $\#\mathcal Z_R\geq2$, we set $\Lambda_*=\operatorname{span}_{\Z}\mathcal Z_R$ and, for each $k\in\Z^2$ with $0<|k|<R$, consider the subspace
	\begin{equation*}
	V=\overline{\operatorname{span}\{e_j:j\in(k+\Lambda_*)\cup(-k+\Lambda_*),\ |j|\notin\{0,R\}\}}^{\,H}.
	\end{equation*}
	We call each such $V$ an \emph{active} subspace and write $\Sigma_V=\Sigma\cap V$.

	\begin{proposition}\label{prop Growth}
	For equations~\eqref{eq z}, \eqref{eq J}, assume that $R>1$ and at least one of $\{b_k\}_{|k|=R}$ is nonzero. Suppose that there exist constants $\lambda,p_0,\nu_0>0$ such that for any $\nu\in(0,\nu_0)$ and every active subspace $V$,
	\begin{equation}\label{eq Amplification}
	\Pb\left\{\|\xi(1)\|\geq e^{\lambda/\sqrt\nu}\|\xi_0\|\right\}\geq p_0
	\end{equation}
	whenever $z_0\sim\mu_0$ and $\xi_0\in\Sigma_V$ almost surely. Here the pair $(z_0,\xi_0)$ is independent of the driving Brownian motions. Then there exists $\nu_1>0$ such that for any $\nu\in(0,\nu_1)$ and every invariant measure $\overline\mu$ on $(E_R\cap\mathcal H)\times(\Sigma\cap\mathcal H)$ satisfies
	\begin{equation*}
	\int h_\nu(z,v)\mathrm{d}\overline\mu(z,v)\geq\frac{\lambda p_0}{2\sqrt\nu}.
	\end{equation*}
	\end{proposition}

	\begin{proof}
	Fix $0<\nu<\min\{1,\nu_0\}$. Since the first marginal of $\overline\mu$ is $\mu_0$, one has $h_\nu\in L^1(\overline\mu)$ by Lemma~\ref{lemma NormalEstimates}~\textup{\ref{it:normal}}. Note that $(E_R\cap\mathcal H)\times(\Sigma\cap\mathcal H)$ is closed in $H\times H$ and hence Polish. By Lemma~\ref{lemma NormalEstimates}~\textup{\ref{it:Feller}} and the continuity of the sample paths, we may apply the ergodic decomposition theorem in~\cite{WH-11}. As the desired bound is independent of $\overline\mu$, we may assume that $\overline\mu$ is ergodic.

	Take $(z_0,v_0)$ with law $\overline\mu$, independently of the driving Brownian motions. Then $(z,v)$ is stationary. We first show that $F(\mathsf P_Vv_0)<0$ almost surely for some fixed active subspace $V$, where $\mathsf P_V$ denotes the orthogonal projection onto $V$.

	Let $\xi$ solve~\eqref{eq J} with $\xi_0\in E_R^\perp$. Integrating~\eqref{eq balance} and using the lower bound on $G$ in Lemma~\ref{lemma ConeBound}, we obtain
	\begin{align*}
	-F(\xi(t))&=-e^{-2\nu R^2t}F(\xi_0)+2\nu\int_0^te^{-2\nu R^2(t-s)}G(\xi(s))\mathrm{d}s\\
	&\geq-e^{-2\nu R^2t}F(\xi_0)+\frac{2\nu}{R^2+1}\int_0^te^{-2\nu R^2(t-s)}\|\xi(s)\|^2\mathrm{d}s.
	\end{align*}
	For $\xi_0=v_0\in\Sigma$, we have $F(v_0)\leq0$ and $\|v_0\|\geq1$. In particular,
	\begin{equation*}
	F(v(t))=\frac{F(\xi(t))}{\|\mathsf P_l\xi(t)\|^2}<0,\quad t>0.
	\end{equation*}
	By stationarity, $F(v_0)<0$ almost surely.

	Let $V_1,\ldots,V_m$ be the distinct active subspaces. Their Fourier supports are disjoint, since for $\#\mathcal Z_R\geq2$ the sets $(k+\Lambda_*)\cup(-k+\Lambda_*)$ either coincide or are disjoint. Write
	\begin{equation*}
	v_0=\sum_{i=1}^m\mathsf P_{V_i}v_0+v_*,\quad v_*\perp V_i,\;1\leq i\leq m.
	\end{equation*}
	As each low mode in $\mathcal H$ belongs to some $V_i$, one has $\mathsf P_lv_*=0$ and, by~\eqref{eq ConeBound}, $F(v_*)\geq\|v_*\|^2/(R^2+1)$. By the Fourier representation of $F$,
	\begin{equation*}
	0>F(v_0)=\sum_{i=1}^mF(\mathsf P_{V_i}v_0)+F(v_*)\geq\sum_{i=1}^mF(\mathsf P_{V_i}v_0)\quad\text{almost surely}.
	\end{equation*}
	Hence $\Pb\{F(\mathsf P_Vv_0)<0\}>0$ for some $V\in\{V_1,\ldots,V_m\}$.

	Noting that $z(t)\in\Ran Q$ almost surely, applying $\mathcal{C}_{z(t)}$ to a Fourier mode $j$ can only produce frequencies $j\pm p$ with $p\in\mathcal Z_R$. Such shifts preserve the lattice $\Z p+\Z q$ in~\eqref{eq ChosenSpace} when $\#\mathcal Z_R=1$ and each coset of $\Lambda_*$ when $\#\mathcal Z_R\geq2$. Thus both $V$ and its orthogonal complement are invariant under $\mathcal{C}_{z(t)}$. As $-\Delta$ is diagonal in the Fourier basis,
	\begin{equation*}
	\partial_t\mathsf P_V\xi=\mathsf P_V(\nu\Delta\xi+\mathcal{C}_{z(t)}\xi)=\nu\Delta\mathsf P_V\xi+\mathcal{C}_{z(t)}\mathsf P_V\xi.
	\end{equation*}
	By uniqueness for~\eqref{eq J} and the identity in~\eqref{eq rate}, we derive
	\begin{equation*}
	\mathcal J_t(z_0)\mathsf P_Vv_0=\mathsf P_V\mathcal J_t(z_0)v_0=\exp\left(\int_0^th_\nu(z(s),v(s))\mathrm{d}s\right)\mathsf P_Vv(t).
	\end{equation*}
	Integrating~\eqref{eq balance} with $\xi_0=\mathsf P_Vv_0$ and using $G\geq0$, we infer that
	\begin{equation*}
	\exp\left(2\int_0^th_\nu(z(s),v(s))\mathrm{d}s\right)F(\mathsf P_Vv(t))\leq e^{-2\nu R^2t}F(\mathsf P_Vv_0).
	\end{equation*}
	Thus $\{F(\mathsf P_Vv_0)<0\}\subseteq\{F(\mathsf P_Vv(t))<0\}$ for any $t>0$. By stationarity, the two events have the same probability and hence coincide up to a null set. Since this probability is positive, we conclude by ergodicity that $F(\mathsf P_Vv_0)<0$ almost surely.

	\vspace{0.6em}
	We next relate the growth on $V$ to the integral of $h_\nu$. By~\eqref{eq ConeBound},
	\begin{equation*}
	R^4\|\mathsf P_l\mathsf P_Vv_0\|^2\geq\|\mathsf P_Vv_0\|^2-(R^2+1)F(\mathsf P_Vv_0)>0.
	\end{equation*}
	Thus we may take
	\begin{equation*}
	\xi_0=\frac{\mathsf P_Vv_0}{\|\mathsf P_l\mathsf P_Vv_0\|}\in\Sigma_V,\quad\xi(t)=\mathcal J_t(z_0)\xi_0.
	\end{equation*}
	Cancelling the normalization factor and using the identity for $\mathcal J_1(z_0)\mathsf P_Vv_0$, one has
	\begin{equation*}
	\log\frac{\|\xi(1)\|}{\|\xi_0\|}=\int_0^1h_\nu(z(s),v(s))\mathrm{d}s+\log\|\mathsf P_Vv(1)\|-\log\|\mathsf P_Vv_0\|.
	\end{equation*}
	By Lemma~\ref{lemma NormalEstimates}~\textup{\ref{it:normal}}, $\xi(t)/\|\mathsf P_l\xi(t)\|\in\Sigma$. Applying Lemma~\ref{lemma ConeBound}, we have
	\begin{equation*}
	1\leq\frac{\|\xi(t)\|}{\|\mathsf P_l\xi(t)\|}\leq R^2,\quad0\leq-F(\xi(t))\leq(R^2-1)\|\mathsf P_l\xi(t)\|^2.
	\end{equation*}
	By $\|\mathsf P_l\xi_0\|=1$, it follows from~\eqref{eq rate} and the bound on $|h_\nu|$ that
	\begin{equation*}
	\left|\log\frac{\|\xi(1)\|}{\|\xi_0\|}\right|\leq2\log R+\left|\log\|\mathsf P_l\xi(1)\|\right|\leq2\log R+C_R\left(\nu+\int_0^1\|z(s)\|\mathrm{d}s\right).
	\end{equation*}
	Thus the difference of the two logarithms involving $\mathsf P_V$ is integrable. Truncating both logarithms from below at $-n$ can only decrease the absolute value of this difference. By stationarity, the truncated logarithms have the same expectation. Letting $n\to\infty$, we obtain
	\begin{equation}\label{eq MeanLogGrowth}
	\E\int_0^1h_\nu(z(s),v(s))\mathrm{d}s=\E\log\frac{\|\xi(1)\|}{\|\xi_0\|}.
	\end{equation}

	\vspace{0.6em}
	Consider first the positive part of the logarithm. Since $\xi_0$ depends only on $v_0$, the pair $(z_0,\xi_0)$ is independent of the driving Brownian motions. Recall that $z_0\sim\mu_0$ and $\xi_0\in\Sigma_V$ almost surely. Hence, by~\eqref{eq Amplification},
	\begin{equation}\label{eq PositivePart}
	\E\left[\left(\log\frac{\|\xi(1)\|}{\|\xi_0\|}\right)^+\right]\geq\frac{\lambda}{\sqrt\nu}\Pb\left\{\|\xi(1)\|\geq e^{\lambda/\sqrt\nu}\|\xi_0\|\right\}\geq\frac{\lambda p_0}{\sqrt\nu}.
	\end{equation}
	For the negative part, it suffices to retain the contribution of $[0,\sqrt\nu]$ to the dissipation integral in~\eqref{eq balance}. Indeed, by stationarity and the definition of $\widehat\mu_0$,
	\begin{equation*}
	\E\int_0^{\sqrt\nu}\|z(s)\|\mathrm{d}s=\sqrt\nu\int_{E_R}\|z\|\mathrm{d}\mu_0(z)=\int_{E_R}\|z\|\mathrm{d}\widehat\mu_0(z),
	\end{equation*}
	which is independent of $\nu$. For $0\leq s\leq\sqrt\nu$, it follows from~\eqref{eq rate} that
	\begin{equation*}
	\|\mathsf P_l\xi(s)\|^2\geq\exp\left(-2C_R\left(\nu^{3/2}+\int_0^{\sqrt\nu}\|z(r)\|\mathrm{d}r\right)\right).
	\end{equation*}
	Using $F(\xi_0)\leq0$ and $\nu<1$ in the integrated form of~\eqref{eq balance} at $t=1$, we obtain
	\begin{align*}
	(R^2-1)\|\xi(1)\|^2&\geq-F(\xi(1))\geq\frac{2\nu}{R^2+1}\int_0^1e^{-2\nu R^2(1-s)}\|\xi(s)\|^2\mathrm{d}s\\
	&\geq\frac{2\nu e^{-2R^2}}{R^2+1}\int_0^{\sqrt\nu}\|\mathsf P_l\xi(s)\|^2\mathrm{d}s\geq c_R\nu^{3/2}\exp\left(-C_R\int_0^{\sqrt\nu}\|z(s)\|\mathrm{d}s\right).
	\end{align*}
	Taking logarithms and using $\|\xi_0\|\leq R^2$, we find
	\begin{equation}\label{eq NegativePart}
	\E\left[\left(\log\frac{\|\xi_0\|}{\|\xi(1)\|}\right)^+\right]\leq\frac34\log\nu^{-1}+C_R\left(1+\E\int_0^{\sqrt\nu}\|z(s)\|\mathrm{d}s\right)\leq\frac34\log\nu^{-1}+C,
	\end{equation}
	where $C$ is independent of $\nu$ and $\overline\mu$.

	\vspace{0.6em}
	Combining~\eqref{eq MeanLogGrowth}, \eqref{eq PositivePart} and~\eqref{eq NegativePart} with the stationarity of $(z,v)$, we conclude that for any $\nu\in(0,\nu_1)$,
	\begin{align*}
	\int h_\nu(z,v)\mathrm{d}\overline\mu(z,v)&=\E\log\frac{\|\xi(1)\|}{\|\xi_0\|}=\E\left[\left(\log\frac{\|\xi(1)\|}{\|\xi_0\|}\right)^+\right]-\E\left[\left(\log\frac{\|\xi_0\|}{\|\xi(1)\|}\right)^+\right]\\
	&\geq\frac{\lambda p_0}{\sqrt\nu}-\E\left[\left(\log\frac{\|\xi_0\|}{\|\xi(1)\|}\right)^+\right]\geq\frac{\lambda p_0}{\sqrt\nu}-\frac34\log\nu^{-1}-C\geq\frac{\lambda p_0}{2\sqrt\nu}.
	\end{align*}
	Here $\nu_1\in(0,\min\{1,\nu_0\}]$ is chosen so that $\sqrt\nu(\frac34\log\nu^{-1}+C)\leq\lambda p_0/2$ for any $\nu\in(0,\nu_1)$. This completes the proof of Proposition~\ref{prop Growth}.
	\end{proof}

	It remains to verify~\eqref{eq Amplification} on each active subspace. The difficulty is that the initial perturbation may have no component in the unstable subspace of the chosen shear.

	\subsection{Perturbing the steady Euler shear}\label{Sec 4.2}
	For a steady shear $f_p$, exponential growth on $E_u$ is known by Theorem~\ref{thm Euler}. We now study how this estimate changes when the driving path stays close to $f_p$.

	Let $f_p,V$ and $\alpha$ be as in Theorem~\ref{thm Euler} with $d_p(V)>0$. We use the same notation $E_u,E_s,E_c$ for the intersections of these subspaces with $V$, and equip $E_u$ with the $L^2$ norm. Throughout the rest of this section, whenever $V$ is fixed, we write $H^s$ for the completion of $V\cap C^\infty(\T^2)$ in the usual $H^s$ norm.

	A path $z\in C([0,T];E_R)$ is \emph{admissible} on $V$ if $\mathcal C_{z(t)}(V\cap C^\infty)\subset V$ for all $t\in[0,T]$. For such a path $z$ and $0\leq r\leq t\leq T$, we write $\mathcal J^\varepsilon_{t,r}(z)v=\xi(t)$, where $\xi$ solves the second equation in~\eqref{eq GeneralNormal} along $z$ with $\xi(r)=v\in V$.

	\begin{proposition}\label{prop Deterministic}
	Let $f_p$ and $V$ be as in Theorem~\ref{thm Euler} with $d_p(V)>0$. Then for any $s\in\N$ and $\gamma\in(0,\alpha)$, there exist constants $\delta,c,C_s>0$ such that for any $T,\varepsilon>0$ and any admissible path $z$ on $V$ satisfying
	\begin{equation*}
	h:=\varepsilon+\sup_{0\leq t\leq T}\|z(t)-f_p\|<\delta,
	\end{equation*}
	there exists an observation operator $\mathcal O_T(z)\in\mathscr L(H^{-s},E_u)$ satisfying
	\begin{align}
	\|\mathcal O_T(z)-\Pi_u\|_{\mathscr L(H^{-s},E_u)}&\leq C_sh,\label{eq FutureFactor}\\
	\|\mathcal J^\varepsilon_{T,0}(z)v\|&\geq ce^{\gamma T}\|\mathcal O_T(z)v\|,\quad v\in V.\label{eq FutureExpansion}
	\end{align}
	Moreover, for fixed $\varepsilon,T>0$, the map $(z,v)\mapsto\mathcal O_T(z)v$ is jointly continuous with respect to the uniform topology on paths and the $L^2$ topology on $V$.
	\end{proposition}

	\begin{proof}
	We argue by duality on the real spectral subspaces. By~\eqref{eq EulerProjections} and the nondegeneracy of the pairing between $E_u$ and $E_s$, testing $\mathcal Lv$ against $E_s$ defines an equivalent norm on $E_u$. Thus
	\begin{equation}
	c\|\Pi_uv\|\leq\sup_{\substack{\varphi_0\in E_s,\;\|\varphi_0\|=1}}|\langle\mathcal Lv,\varphi_0\rangle|\leq C\|\Pi_uv\|,\quad v\in V.\label{eq UnstableNorm}
	\end{equation}
	We next extend this equivalence to $H^{-s}$. By the boundedness of $\mathcal L$ on $H^s$ and Corollary~\ref{cor EulerRows},
	\begin{equation*}
	\left|\langle\mathcal Lv,\varphi_0\rangle\right|=|\langle v,\mathcal L\varphi_0\rangle|\leq\|v\|_{H^{-s}}\|\mathcal L\varphi_0\|_{H^s}\leq C_s\|v\|_{H^{-s}}\|\varphi_0\|,\quad v\in V,\ \varphi_0\in E_s,
	\end{equation*}
	which implies that $\|\Pi_uv\|\leq C_s\|v\|_{H^{-s}}$. Consequently, $\Pi_u$ extends continuously from $H^{-s}$ to $E_u$, and the above norm equivalence remains valid for all $v\in H^{-s}$ by density. Furthermore, by Corollary~\ref{cor EulerRows} and the finite Fourier support of $V_\parallel$, for each $\Pi\in\{\Pi_u,\Pi_s,\Pi_u^*,\Pi_s^*,\mathsf P_\parallel\}$ we have
	\begin{equation}\label{eq ProjectionSobolev}
	\|\Pi v\|_{H^n}\leq C_n\|\Pi v\|\leq C_{m,n}\|v\|_{H^{-m}},\quad m,n\in\N.
	\end{equation}

	Let $\xi(t)=\mathcal J^\varepsilon_{t,0}(z)v$. Since
	\begin{equation*}
	\|\xi(T)\|\geq c_1\|\Pi_u\xi(T)\|\geq c_2\sup_{\substack{\varphi_0\in E_s,\;\|\varphi_0\|=1}}\left|\langle\mathcal L\xi(T),\varphi_0\rangle\right|,
	\end{equation*}
	we can prove~\eqref{eq FutureExpansion} by estimating $\langle\mathcal L\xi(T),\varphi_0\rangle$. To express $\langle\mathcal L\xi(T),\varphi_0\rangle$ in terms of $v$, consider the backward equation
	\begin{equation*}
	\partial_t\varphi=\mathcal D_{-z(T-t)}\varphi,\quad\varphi(0)=\varphi_0\in E_s.
	\end{equation*}
	By admissibility and the Galerkin argument in Appendix~\ref{App estimates}, both $\xi$ and $\varphi$ remain in $V$. For smooth $v$, apply Lemma~\ref{lemma NormalEstimates}~\textup{\ref{it:linear}} at order $m+2$ and use the equations to see that $\xi,\varphi\in C^1([0,T];H^m)$ for $m\in\N$. Combining $\Delta\mathcal L=\mathcal L\Delta$ with~\eqref{eq EulerAdjoint}, we obtain
	\begin{equation*}
	\mathcal D_{z(t)}^*\mathcal L=\mathcal L\mathcal D_{-z(t)}.
	\end{equation*}
	By direct computation, $\partial_t\langle\mathcal L\xi(t),\varphi(T-t)\rangle=0$. Hence, by density,
	\begin{equation*}
	\langle\mathcal L\mathcal J^\varepsilon_{T,0}(z)v,\varphi_0\rangle=\langle\mathcal Lv,\varphi(T)\rangle,\quad v\in V.
	\end{equation*}

	When $\varepsilon=0$ and $z\equiv f_p$, $\varphi(t)=e^{-t\mathcal C_p}\varphi_0$ grows exponentially since $E_s$ is the unstable subspace of $-\mathcal C_p$. To study the perturbed equation, write
	\begin{equation*}
	\mathcal D_{-z(T-t)}=-\mathcal C_p+\mathcal V(t),\quad\mathcal V(t)=\varepsilon\Delta-\mathcal C_{z(T-t)-f_p}.
	\end{equation*}
	By~\eqref{eq Euler} and the finite Fourier support of the shell, for $m\in\{-2,s\}$ and $0\leq t\leq T$ we have
	\begin{equation*}
	\|\mathcal V(t)\|_{\mathscr L(H^{m+2},H^m)}\leq\varepsilon+C\|z(T-t)-f_p\|\leq Ch,
	\end{equation*}
	where $C$ is independent of $h$. By~\eqref{eq ProjectionSobolev}, we obtain for $\Pi\in\left\{\Pi_s,\Pi_u,\mathsf P_\parallel\right\}$
	\begin{align}
	\|\Pi\mathcal V(t)\varphi\|_{H^s}&\leq C\|\mathcal V(t)\varphi\|_{H^{-2}}\leq Ch\|\varphi\|,\label{eq ProjectedPerturbation}\\
	\|\mathcal V(t)\Pi_s\varphi\|_{H^s}&\leq Ch\|\Pi_s\varphi\|_{H^{s+2}}\leq Ch\|\varphi\|.\label{eq StablePerturbation}
	\end{align}

	Let $x=\Pi_s\varphi$ and $y=\varphi-x$. We claim that
	\begin{equation*}
	e^{\gamma T}\|\varphi_0\|\leq C\|x(T)\|,\quad\|y(T)\|_{H^s}\leq Ch\|x(T)\|.
	\end{equation*}
	The first bound allows us to prescribe $x(T)$ in $E_s$, and the second controls the error in replacing $\varphi(T)$ by $x(T)$ in the pairing with $\mathcal Lv$. To estimate $x$ and $y$, we introduce the weighted norms
	\begin{equation*}
	N_m^\gamma(u)=\sup_{0\leq t\leq T}e^{-\gamma t}\|u(t)\|_{H^m},\quad m\in\N.
	\end{equation*}

	\smallskip
	\noindent\textit{Estimate for $x$.} Since $\Pi_s$ commutes with $\mathcal C_p$, we have
	\begin{equation*}
	\partial_tx=-\mathcal C_px+\Pi_s\mathcal V(t)\varphi.
	\end{equation*}
	Integrate backwards from $T$ to obtain
	\begin{equation*}
	x(t)=e^{(T-t)\mathcal C_p}x(T)-\int_t^Te^{(r-t)\mathcal C_p}\Pi_s\mathcal V(r)\varphi(r)\mathrm{d}r.
	\end{equation*}
	Applying~\eqref{eq SpectralGap} with exponent $(\alpha+\gamma)/2$ and using~\eqref{eq EulerAdjoint} and~\eqref{eq EulerProjections}, we obtain
	\begin{equation*}
	e^{t\mathcal C_p}\Pi_s=\mathcal L^{-1}(e^{-t\mathcal C_p}\Pi_u)^*\mathcal L,\quad\|e^{t\mathcal C_p}\Pi_s\|\leq Ce^{-(\alpha+\gamma)t/2},\quad t\geq0.
	\end{equation*}
	Combining $\|\Pi_s\mathcal V(r)\varphi(r)\|\leq Ch\|\varphi(r)\|\leq Che^{\gamma r}N_0^\gamma(\varphi)$ and $\gamma<\alpha$, it follows that
	\begin{align*}
	N_0^\gamma(x)&\leq Ce^{-\gamma T}\|x(T)\|+ChN_0^\gamma(\varphi)\int_0^Te^{-(\alpha-\gamma)t/2}\mathrm{d}t\leq Ce^{-\gamma T}\|x(T)\|+ChN_0^\gamma(\varphi).
	\end{align*}

	\smallskip
	\noindent\textit{Estimate for $y$.} Applying $I-\Pi_s$ to the equation for $\varphi$, we get
	\begin{equation*}
	\partial_ty=(-\mathcal C_p+\mathcal V(t))y+g,\quad g=\mathcal V(t)x-\Pi_s\mathcal V(t)\varphi.
	\end{equation*}
	By~\eqref{eq ProjectedPerturbation} and~\eqref{eq StablePerturbation}, we have $N_s^\gamma(g)\leq ChN_0^\gamma(\varphi)$. Note that the component $(I-\Pi_c)y=\!\left(\Pi_u+\mathsf P_\parallel\right)\varphi$ vanishes at $t=0$. Since $e^{-t\mathcal C_p}$ acts as the identity on $V_\parallel$ and decays exponentially on $E_u$ by~\eqref{eq SpectralGap}, it follows from Duhamel's formula that
	\begin{align*}
	\|(I-\Pi_c)y(t)\|&=\left\|\int_0^te^{-(t-r)\mathcal C_p}\!\left(\Pi_u+\mathsf P_\parallel\right)\mathcal V(r)\varphi(r)\mathrm{d}r\right\|\leq C\int_0^t\left\|\left(\Pi_u+\mathsf P_\parallel\right)\mathcal V(r)\varphi(r)\right\|\mathrm{d}r\\
	&\leq ChN_0^\gamma(\varphi)\int_0^te^{\gamma r}\mathrm{d}r,
	\end{align*}
	where the last inequality holds by~\eqref{eq ProjectedPerturbation}. Consequently, we have
	\begin{equation*}
	N_0^\gamma\!\left((I-\Pi_c)y\right)\leq ChN_0^\gamma(\varphi).
	\end{equation*}

	To control the remaining component $\Pi_cy$, we derive an energy estimate for the equation
	\begin{equation*}
	\partial_tu=(-\mathcal C_p+\mathcal V(t))u+g.
	\end{equation*}
	For arbitrary $g$, we shall prove that every spatially smooth solution $u$ satisfies
	\begin{equation}\label{eq AdaptedEnergy}
	N_s^\gamma(u)\leq C\Big(\|u(0)\|_{H^s}+N_0^\gamma((I-\Pi_c)u)+N_s^\gamma(g)+hN_s^\gamma(u)\Big),
	\end{equation}
	where $C$ is independent of $h$ and $T$.

	To prove~\eqref{eq AdaptedEnergy}, we start with the $L^2$ estimate of $u$. By~\eqref{eq balance}, it follows that
	\begin{equation*}
	\frac{1}{2}\partial_tF(u)+\varepsilon R^2F(u)=-\varepsilon G(u)+\langle\mathcal Lu,g\rangle\leq C\|u\|\|g\|.
	\end{equation*}
	Integrating with the factor $e^{2\varepsilon R^2t}$ and using $\|u(r)\|\|g(r)\|\leq e^{2\gamma r}N_0^\gamma(u)N_0^\gamma(g)$, we obtain
	\begin{equation*}
	e^{-2\gamma t}F(u(t))\leq C\!\left(\|u(0)\|^2+N_0^\gamma(u)N_0^\gamma(g)\right).
	\end{equation*}
	By~\eqref{eq CenterBound}, $F$ is coercive on $E_c$, so $F(u)\geq c\|u\|^2-C\|(I-\Pi_c)u\|^2$. Taking the supremum over $t\in[0,T]$ and using Young's inequality gives
	\begin{equation}
	N_0^\gamma(u)\leq C\big(\|u(0)\|+N_0^\gamma((I-\Pi_c)u)+N_0^\gamma(g)\big).\label{eq BasicEnergy}
	\end{equation}

	To estimate $u$ in $H^s$, we argue by induction on the number of derivatives in the direction of $p$. Let
	\begin{equation*}
	D_1=R^{-1}p\cdot\nabla,\quad D_2=R^{-1}p^\perp\cdot\nabla.
	\end{equation*}
	Given $a,b\in\N$ with $a+b\leq s$, write $D_{ab}=D_1^aD_2^b$ and $[A,B]=AB-BA$. Differentiating the equation for $u$, we find
	\begin{align*}
	\partial_t(D_{ab}u)=(-\mathcal C_p+\mathcal V(t))D_{ab}u+D_{ab}g+[D_{ab},-\mathcal C_p]u+[D_{ab},\mathcal V(t)]u.
	\end{align*}
	To apply~\eqref{eq BasicEnergy}, we need to control the initial value, the projection $(I-\Pi_c)D_{ab}u$ and the other forcing terms. Since
	\begin{equation*}
	\|D_{ab}u(0)\|\leq\|u(0)\|_{H^s},\quad N_0^\gamma(D_{ab}g)\leq N_s^\gamma(g),
	\end{equation*}
	it remains to estimate the projection and the two commutators.

	By~\eqref{eq ProjectionSobolev} with $m=a+b$ and $n=0$,
	\begin{align*}
	\|(I-\Pi_c)D_{ab}u\|^2&\leq C\|D_{ab}u\|^2_{H^{-(a+b)}}=C\sum_{k\neq0}|k|^{-2(a+b)}\!\left|\left(D_{ab}u\right)_k\right|^2\leq C\|u\|^2.
	\end{align*}
	Noting that $D_2f_p=0$, we deduce from~\eqref{eq Euler} that $-\mathcal C_pu=R^{-2}\mathsf P\left((D_1f_p)D_2\mathcal Lu\right)$ and hence
	\begin{equation*}
	\left[D_{ab},-\mathcal C_p\right]\!u=R^{-2}\mathsf P\sum_{j=1}^a\binom aj\left(D_1^{j+1}f_p\right)\!D_{a-j,b+1}\mathcal Lu.
	\end{equation*}
	Since $D_1$ and $D_2$ commute with $\Delta$, $\mathsf P$ and $\mathcal L$, it follows from~\eqref{eq Euler} that
	\begin{align*}
	\left[D_{ab},\mathcal V(t)\right]\!u&=\mathsf PD_{ab}\left(\mathcal K(z(T-t)-f_p)\cdot\nabla\mathcal Lu\right)-\mathsf P\!\left(\mathcal K(z(T-t)-f_p)\cdot\nabla D_{ab}\mathcal Lu\right)\\[0.1em]
	&=\mathsf P\sum_{\substack{0\leq i\leq a,\;0\leq j\leq b\\i+j\in\N^+}}\binom{a}{i}\binom{b}{j}\!\left(D_{ij}\mathcal K(z(T-t)-f_p)\right)\cdot\nabla D_{a-i,b-j}\mathcal Lu.
	\end{align*}
	On the right-hand side, only $a+b+1-i-j\leq s$ derivatives fall on $\mathcal Lu$. Since $z(T-t)$ and $f_p$ both belong to the finite-dimensional space $E_R$, we obtain
	\begin{align*}
	\|[D_{ab},\mathcal V(t)]u\|&\leq C\|\mathcal K(z(T-t)-f_p)\|_{W^{s,\infty}}\|u\|_{H^s}\leq C\|z(T-t)-f_p\|\|u\|_{H^s}\leq Ch\|u\|_{H^s}.
	\end{align*}
	Combining these bounds with~\eqref{eq BasicEnergy}, we derive
	\begin{align*}
	N_0^\gamma(D_{ab}u)&\leq C\big(\|u(0)\|_{H^s}+N_0^\gamma(u)+N_s^\gamma(g)+hN_s^\gamma(u)\big)+C\sum_{j=1}^aN_0^\gamma(D_{a-j,b+1}u).
	\end{align*}
	The sum is empty for $a=0$. By induction on $a$ and the bound on $N_0^\gamma(u)$, we derive~\eqref{eq AdaptedEnergy} after summing over $a+b\leq s$.

	Apply~\eqref{eq AdaptedEnergy} with $u=y$ and $g=\mathcal V(t)x-\Pi_s\mathcal V(t)\varphi$. Choose $\delta$ so small that $C\delta\leq1/2$ and absorb $ChN_s^\gamma(y)$ into the left-hand side. Since $y(0)=0$, it follows from the bounds on $g$ and $(I-\Pi_c)y$ that
	\begin{equation*}
	N_s^\gamma(y)\leq C\big(N_s^\gamma(g)+N_0^\gamma((I-\Pi_c)y)\big)\leq ChN_0^\gamma(\varphi).
	\end{equation*}

	\smallskip
	Combining the estimates for $x$ and $y$, we obtain
	\begin{equation*}
	N_0^\gamma(\varphi)\leq N_0^\gamma(x)+N_s^\gamma(y)\leq Ce^{-\gamma T}\|x(T)\|+ChN_0^\gamma(\varphi).
	\end{equation*}
	Absorbing the last term and recalling that $\varphi(0)=\varphi_0$, we conclude that
	\begin{equation*}
	e^{\gamma T}\|\varphi_0\|\leq e^{\gamma T}N_0^\gamma(\varphi)\leq C\|x(T)\|,\quad\|y(T)\|_{H^s}\leq e^{\gamma T}N_s^\gamma(y)\leq Ch\|x(T)\|.
	\end{equation*}

	We now construct $\mathcal O_T(z)$. The bound on $\varphi_0$ guarantees that the linear map $\varphi_0\mapsto x(T)$ is invertible on $E_s$. Therefore, for any $v\in H^{-s}$, there exists a unique $\mathcal O_T(z)v\in E_u$ such that
	\begin{equation*}
	\langle\mathcal L\mathcal O_T(z)v,x(T)\rangle=\langle\mathcal Lv,\varphi(T)\rangle,\quad\varphi_0\in E_s,
	\end{equation*}
	where the right-hand side is understood by Sobolev duality. Since $x(T)\in E_s$, subtracting the identity for $\Pi_u$ gives
	\begin{equation*}
	\big|\langle\mathcal L(\mathcal O_T(z)-\Pi_u)v,x(T)\rangle\big|=|\langle\mathcal Lv,y(T)\rangle|\leq Ch\|v\|_{H^{-s}}\|x(T)\|.
	\end{equation*}
	For $v\in V$, it follows from the duality identity at time $T$ that
	\begin{equation*}
	|\langle\mathcal L\mathcal O_T(z)v,x(T)\rangle|=|\langle\mathcal L\mathcal J^\varepsilon_{T,0}(z)v,\varphi_0\rangle|\leq Ce^{-\gamma T}\|\mathcal J^\varepsilon_{T,0}(z)v\|\|x(T)\|.
	\end{equation*}
	Taking the supremum over $x(T)\in B_{E_s}(0,1)$ and using the norm equivalence~\eqref{eq UnstableNorm} on $E_u$, we deduce~\eqref{eq FutureFactor} and~\eqref{eq FutureExpansion}.

	Finally, let $\varphi_0$ run through a fixed basis of $E_s$. We thus obtain an invertible linear system for $\mathcal O_T(z)v$. By~\eqref{eq LinearContinuity}, its coefficients depend continuously on $z$ and its right-hand side is jointly continuous in $(z,v)$ for $v\in V$. This proves the asserted continuity and completes the proof.
	\end{proof}

	To study the excitation of unstable directions in the next subsection, we also need a growth estimate on $\ker\Pi_u$. More precisely, for any $s\in\N$ and $\gamma\in(0,\alpha)$, the operator $e^{t\mathcal C_p}(I-\Pi_u)$ extends to $H^{-s}$ and satisfies
	\begin{equation}\label{eq ShearGap}
	\|e^{t\mathcal{C}_p}(I-\Pi_u)\|_{\mathscr{L}(H^{-s})}\leq C_{s,\gamma}e^{\gamma t},\quad t\geq0.
	\end{equation}
	Indeed, let $u(t)=e^{-t\mathcal C_p}(I-\Pi_s)v$ with $v\in V\cap C^\infty$. Since the unstable projection of $-\mathcal C_p$ is $\Pi_s$, applying Theorem~\ref{thm Euler} to $-f_p$ yields $\sup_{t\geq0}\|u(t)\|\leq C\|v\|$. In particular, $N_0^\gamma((I-\Pi_c)u)\leq C\|v\|$. Note that $\|u(0)\|_{H^s}\leq C_s\|v\|_{H^s}$ by~\eqref{eq ProjectionSobolev}. Hence, by~\eqref{eq AdaptedEnergy} with $h=0$ and $g=0$,
	\begin{equation*}
	e^{-\gamma T}\|u(T)\|_{H^s}\leq N_s^\gamma(u)\leq C_{s,\gamma}\|v\|_{H^s}.
	\end{equation*}
	By density, this holds for $v\in H^s$. Since $\mathcal L^{\pm1}$ are bounded on $H^s$ and $(e^{t\mathcal C_p}(I-\Pi_u))^*=\mathcal Le^{-t\mathcal C_p}(I-\Pi_s)\mathcal L^{-1}$, we infer~\eqref{eq ShearGap} by duality.

	\subsection{Excitation of the unstable component}\label{Sec 4.3}
	Fix an active subspace $V$ as in Section~\ref{Sec 4.1}, and let $g_i$ denote the $i$-th column of $Q$ in \eqref{eq zeta}. For each $p\in\mathcal Z_R$, choose $i$ with $k_i=\pm p$ and set $f_p=g_i$, so that $\mathcal C_p=\mathcal C_{g_i}$. For $(Z,\xi)$ solving \eqref{eq GeneralNormal} with initial condition $(z,v)\in\Ran Q\times\Sigma_V$, the difficulty in applying \eqref{eq FutureFactor}--\eqref{eq FutureExpansion} is that $\Pi_uv$ may vanish. To overcome this obstruction, we show that the noise over a short interval $[0,\tau]$ can generate an unstable component through the dynamics of \eqref{eq GeneralNormal}.

	Consider the subsequent path $\hat Z(s)=Z(\tau+s)$, $0\leq s\leq T$. By Proposition~\ref{prop Deterministic}, if $\varepsilon$ is sufficiently small and $\hat Z$ stays close to a shear $f_p$ with $d_p(V)>0$, even a small unstable component of $\xi(\tau)$ can be amplified exponentially. The relevant component is measured by $\mathcal O_T(\hat Z)$, which is close to $\Pi_u$ by~\eqref{eq FutureFactor} but depends on the future path $\hat Z$. We therefore condition on $\hat Z$ to fix both $\mathcal O_T(\hat Z)$ and the endpoint $Z(\tau)$.

	By the Markov property, the conditional law of $Z$ on $[0,\tau]$ is an Ornstein--Uhlenbeck bridge from $z$ to $Z(\tau)$. We show below that the fluctuations of the bridge can generate an unstable component even with the endpoint prescribed. The estimate is uniform in $v\in\Sigma_V$ and in all deterministic operators $\mathcal O$ sufficiently close to $\Pi_u$.

	\begin{lemma}\label{lemma Bridge}
	For equation~\eqref{eq GeneralNormal}, let $V$ be an active subspace. Then there exist $p\in\mathcal Z_R$ with $d_p(V)>0$, $s\in\N$ and constants $a,b,\rho>0$ with the following property. For any $K>0$, there exists a constant $c_K>0$ such that for any $z\in B_H(f_p,\rho)\cap\Ran Q$, $\mathcal O\in B_{\mathscr L(H^{-s},E_u)}(\Pi_u,\rho)$, $\varepsilon\in(0,c_K)$, $v\in\Sigma_V$ and $\kappa\in B_{\R^d}(0,K)$,
	\begin{equation}\label{eq BridgeSeed}
	\Pb_{z,v}\!\left\{\|\mathcal O\xi(\tau)\|\geq c_K\varepsilon^b\,\middle|\,Z(\tau)=z+\sqrt{\varepsilon\tau}\,Q\kappa\right\}\geq c_K,\quad\tau=\varepsilon^a.
	\end{equation}
	\end{lemma}

	To prove Lemma~\ref{lemma Bridge}, we expand $\xi(\tau)$ about the constant path $Z\equiv z$. As in the proof of~\cite[Lemma~5.2]{HS-26}, differentiate the resulting integral kernels with respect to the time variables to obtain ordered products of iterated commutators of $\mathcal D_z$ with $\mathcal C_{g_i}$ (see~\eqref{eq BridgeKernel}--\eqref{eq BridgeCoefficient}). This motivates the following notation.

	For linear operators $D$ and $\hat D$ on a common invariant domain, write $\operatorname{ad}_D(\hat D)=[D,\hat D]$ and define the iterated commutators by
	\begin{equation*}
	\operatorname{ad}_D^0(\hat D)=\hat D,\quad\operatorname{ad}_D^{m+1}(\hat D)=[D,\operatorname{ad}_D^m(\hat D)],\quad m\in\N.
	\end{equation*}
	Given $N\in\N$, let $\mathcal S_N(D)$ denote the family of ordered products
	\begin{equation}\label{eq ObservationProducts}
	\prod_{j=1}^J\operatorname{ad}_D^{m_j}(\mathcal{C}_{g_{i_j}}):=\operatorname{ad}_D^{m_1}(\mathcal{C}_{g_{i_1}})\cdots\operatorname{ad}_D^{m_J}(\mathcal{C}_{g_{i_J}}),\quad J+\sum_{j=1}^Jm_j=J+|\mathbf{m}|\leq N,
	\end{equation}
	where $J\in\N$ and the multi-indices $\mathbf{i}=(i_1,\ldots,i_J)\in\{1,\ldots,d\}^J$ and $\mathbf{m}=(m_1,\ldots,m_J)\in\N^J$ represent the noise directions and the corresponding orders of commutation, respectively. In particular, if $J=0$, we define the empty product as $I$.

	We seek a product $S\in\mathcal S_N(\mathcal D_z)$ such that $\Pi_uSv\ne0$, even when $\Pi_uv=0$. The following lemma allows us to choose $p$ and $N$ independently of $v\in\Sigma_V$, even though the product $S$ may depend on $v$.

	\begin{lemma}\label{lemma Observation}
	Let $V$ be an active subspace. Then there exist $p\in\mathcal Z_R$ with $d_p(V)>0$, $N\in\N^+$ and constants $c,\rho>0$ such that for any $z\in B_H(f_p,1)\cap\Ran Q$, $\mathcal O\in B_{\mathscr L(H^{-2N},E_u)}(\Pi_u,\rho)$, $\varepsilon\in(0,1]$ and $v\in\Sigma_V$,
	\begin{equation}\label{eq WordObservation}
	\max_{S\in\mathcal S_N(\mathcal D_z)}\|\mathcal OSv\|\geq c\varepsilon^N.
	\end{equation}
	\end{lemma}

	In~\cite[Lemma~6.4]{HS-26}, irreducibility implies that the projected products of iterated commutators have trivial common kernel. In our setting, the operators $\Pi_uS$, $S\in\bigcup_{n\in\N^+}\mathcal S_n(-\Delta)$, may have a nontrivial common kernel. Indeed, when $\mathcal Z_R=\{p\}$, it contains $e_{2p}$ since $\Pi_u$ and all the operators $\mathcal C_{g_i}$ vanish on modes parallel to $p$.

	\begin{proof}
	For our purposes, however, it suffices to choose a shear $f_p$ such that $\mathsf P_lv=0$ whenever
	\begin{equation*}
	\Pi_uSv=0\quad\text{for all }S\in\bigcup_{n\in\N^+}\mathcal S_n(-\Delta).
	\end{equation*}
	Since $\|\mathsf P_lv\|=1$ on $\Sigma_V$, by the weak compactness, this ensures a finite order $N$ such that $\max_{S\in\mathcal S_N(-\Delta)}\|\Pi_uSv\|$ is bounded away from zero uniformly in $v\in\Sigma_V$.

	\vspace{0.6em}
	We choose $p\in\mathcal Z_R$ so that for every $k$ with $e_k\in V$, $0<|k|<R$ and $k\parallel p$, there exist $r\in\mathcal Z_R$ and $\iota\in\{-1,1\}$ such that
	\begin{equation*}
	e_{k+\iota r}\in V,\quad0<|k+\iota r|<R,\quad(k+\iota r)\times p\ne0.
	\end{equation*}
	If $\mathcal Z_R=\{p\}$, no low frequency is parallel to $p$, since $(\Z p+\Z q)\cap\R p=\Z p$ by~\eqref{eq ChosenSpace}. For $\mathcal Z_R=\{p,r\}$, if $V$ contains a low frequency $ap$ with $0<|a|<1$, every frequency of $V$ has the form $(\pm a+n)p+mr$ with $n,m\in\Z$. Since $\pm a+n$ never vanishes, no frequency of $V$ is parallel to $r$. It therefore suffices to interchange $p$ and $r$.

	If $\#\mathcal Z_R\geq3$, order the directions in $\mathcal Z_R$ modulo $\pi$. Then there exist two directions $p,r$ at angular distance at most $\pi/3$, so that $|p\cdot r|\geq R^2/2$. For $k$ parallel to $p$ with $0<|k|<R$, choose $\iota$ so that $\iota k\cdot r=-|k\cdot r|$. Then
	\begin{equation}\label{eq TransverseShift}
	0<|k+\iota r|^2=R^2+|k|^2-2|k\cdot r|\leq R^2-|k|(R-|k|)<R^2.
	\end{equation}
	The shifted frequency $k+\iota r$ belongs to the same active subspace as $k$ and is transverse to $p$. Since $V$ is active, we have $d_p(V)>0$ in all cases.

	\vspace{0.3em}
	To allow for repeated applications of $-\Delta$, we work on $\mathcal D'_V=\bigcup_{s\in\N}H^{-s}$, with Fourier support restricted to that of $V$. Set
	\begin{equation*}
	\mathcal S=\operatorname{span}\bigcup_{N\in\N}\mathcal S_N(-\Delta),\quad\mathcal N=\{v\in\mathcal D'_V:\Pi_uSv=0\ \text{for every }S\in\mathcal S\}.
	\end{equation*}
	By~\eqref{eq Euler}, we may write
	\begin{equation*}
	(\mathcal C_{g_i}v)_k=\sum_{\ell=\pm k_i}b_{i,\ell}(k)v_{k-\ell},\quad|b_{i,\ell}(k)|\leq C(1+|k|).
	\end{equation*}
	Since $-\Delta$ is diagonal in the Fourier basis, it follows that
	\begin{equation*}
	\bigl(\operatorname{ad}_{-\Delta}^m(\mathcal C_{g_i})v\bigr)_k=\sum_{\ell=\pm k_i}\bigl(|k|^2-|k-\ell|^2\bigr)^mb_{i,\ell}(k)v_{k-\ell}.
	\end{equation*}
	Thus every $S\in\mathcal S$ acts on $\mathcal D'_V$ by finitely many Fourier shifts with polynomially bounded coefficients. Furthermore, $\Pi_u$ extends to $\mathcal D'_V$ by \eqref{eq ProjectionSobolev} and still commutes with $\mathcal C_p$. Since $\mathcal S$ is a unital algebra, for every $S\in\mathcal S$, we have
	\begin{equation*}
	\mathcal N\subset\ker\Pi_u,\quad S\mathcal N\subset\mathcal N.
	\end{equation*}

	To prove $(-\Delta)\mathcal N\subset\mathcal N$, we compare the growth on $E_u$ with that on $\ker\Pi_u$. Fix $v\in\mathcal N$ and $S\in\mathcal S$ and write $h=\Pi_uS(-\Delta)v\in E_u$. By the Leibniz rule, $[-\Delta,\mathcal S]\subset\mathcal S$. In particular, since $\mathcal C_p\in\mathcal S$, we have $\left[-\Delta,\mathcal C_p^jS\right]\!\in\mathcal S$, whence
	\begin{equation*}
	\Pi_u(-\Delta)\mathcal C_p^jSv=\Pi_u\mathcal C_p^jS(-\Delta)v=\mathcal C_p^jh.
	\end{equation*}

	To sum these identities, choose $s$ such that $Sv\in H^{-s}$ and let $\Pi$ be the Fourier projection onto $\bigoplus_{k\in\mathcal R_p}V_{k,p}$ in \eqref{eq FourierSplitting}. By \eqref{eq ShearAction}, $\mathcal C_p$ is bounded in $H^{-s}$ on each of these chains, and hence on their finite direct sum $\Pi H^{-s}$. Since $\Pi$ commutes with $-\Delta,\mathcal C_p$ and satisfies $\Pi_u\Pi=\Pi_u$ by \eqref{eq UnstableProjection}, we may sum the preceding identities over $j\in\N$ with weights $t^j/j!$ to obtain
	\begin{equation*}
	\Pi_u(-\Delta)e^{t\mathcal C_p}\Pi Sv=e^{t\mathcal C_p}h.
	\end{equation*}
	Fix $0<\gamma<\gamma'<\alpha$. Since $\Pi_u\Pi Sv=\Pi_uSv=0$, it follows from~\eqref{eq SpectralGap}, \eqref{eq ProjectionSobolev} and~\eqref{eq ShearGap} that, for $t\geq0$,
	\begin{align*}
	\|h\|=\|e^{-t\mathcal C_p}e^{t\mathcal C_p}h\|&\leq Ce^{-\gamma't}\|\Pi_u(-\Delta)e^{t\mathcal C_p}Sv\|\leq Ce^{-\gamma't}\|e^{t\mathcal C_p}(I-\Pi_u)Sv\|_{H^{-s}}\\
	&\leq Ce^{-(\gamma'-\gamma)t}\|Sv\|_{H^{-s}}.
	\end{align*}
	Letting $t\to\infty$ gives $h=0$, proving $-\Delta v\in\mathcal N$.

	We next show that $\mathsf P_l\mathcal N\subset\mathcal N$. To separate the individual Fourier shells $\{k:|k|=\lambda<R\}$, we use the exponential decay in Corollary \ref{cor EulerRows}. Fix $v\in\mathcal N$, $S\in\mathcal S$ and $u\in E_u$, and set $\psi=S^*\Pi_u^*u$. Since $S^*$ is also a finite sum of Fourier shifts with polynomially bounded coefficients, there exist a finite set $\Lambda_S\subset\Z^2$ and $m\in\N$ such that
	\begin{align*}
	|\psi_k|&\leq C_S(1+|k|)^m\sum_{\ell\in\Lambda_S}|(\Pi_u^*u)_{k+\ell}|\leq C_S(1+|k|)^m\|u\|\sum_{\ell\in\Lambda_S}e^{-\sigma|k+\ell|}\leq C_S(1+|k|)^me^{-\sigma|k|}\|u\|.
	\end{align*}
	Here we extend Fourier coefficients by zero outside the support of $V$ and apply \eqref{eq EulerRows} in the second line. Fixing $0<\beta<\sigma$, we obtain
	\begin{equation}\label{eq ObservationRows}
	\sum_{k\neq0}e^{2\beta|k|}|\psi_k|^2\leq C_{S,\beta}\|u\|^2.
	\end{equation}

	Consider the even function
	\begin{equation*}
	\phi(t)=\sum_{k\ne0}v_k\overline{\psi_k}\cos(|k|t).
	\end{equation*}
	By \eqref{eq ObservationRows} and the polynomial growth of the Fourier coefficients of $v$, the series converges absolutely and locally uniformly for $|\operatorname{Im}t|<\beta$, which implies that $\phi$ is analytic. Since $(-\Delta)^jv\in\mathcal N$, we have
	\begin{equation*}
	\phi^{(2j)}(0)=(-1)^j\langle\Pi_uS(-\Delta)^jv,u\rangle=0,\quad\forall j\in\N.
	\end{equation*}
	By evenness, all odd derivatives vanish at zero. Thus $\phi\equiv0$. For $0<\lambda<R$, note that
	\begin{equation*}
	\frac{1}{T}\int_{-T}^T\cos(|k|t)\cos(\lambda t)\mathrm{d}t=\frac{\sin((|k|-\lambda)T)}{(|k|-\lambda)T}+\frac{\sin((|k|+\lambda)T)}{(|k|+\lambda)T},
	\end{equation*}
	where the first quotient is taken to be $1$ when $|k|=\lambda$. The averages converge to $1$ if $|k|=\lambda$ and to $0$ otherwise. As they are bounded by $2$ and $\sum_{k\neq0}|v_k\overline{\psi_k}|<\infty$, we obtain
	\begin{equation*}
	0=\lim_{T\to\infty}\frac1T\int_{-T}^T\phi(t)\cos(\lambda t)\mathrm{d}t=\sum_{|k|=\lambda}v_k\overline{\psi_k}.
	\end{equation*}
	Summing over all $\lambda\in\{\lvert k\rvert:k\in\mathbb Z^2,\ 0<\lvert k\rvert<R\}$, we have $\langle\Pi_uS\mathsf P_lv,u\rangle=0$. As $S$ and $u$ were arbitrary, $\mathsf P_lv\in\mathcal N$.

	Let $w=\mathsf P_lv$ with $v\in\mathcal N$ and put $w_\perp=w-\mathsf P_\parallel w$. Since $w\in\mathcal N$, we have $\Pi_uw=0$ and $w_\perp=\Pi_sw+\Pi_cw$. By~\eqref{eq EulerProjections},
	\begin{equation*}
	\langle\mathcal L\Pi_sw,w_\perp\rangle=\langle\mathcal Lw,\Pi_uw_\perp\rangle=0,\quad\langle\mathcal L\Pi_cw,\Pi_sw\rangle=0.
	\end{equation*}
	It follows that $F(w_\perp)=F(\Pi_cw)$. Combining \eqref{eq CenterBound} with the fact that $w_\perp$ is supported on low frequencies, we obtain
	\begin{equation*}
	0\leq F(\Pi_cw)=\sum_{0<|k|<R}\left(1-\frac{R^2}{|k|^2}\right)|(w_\perp)_k|^2\leq-\frac{\|w_\perp\|^2}{R^2-1}\leq0.
	\end{equation*}
	Thus $w_\perp=0$ and every element of $\mathsf P_l\mathcal N$ is supported on frequencies parallel to $p$.

	It remains to rule out the parallel frequencies. Suppose that $w_k\neq0$. By our choice of $p$, there exist $r\in\mathcal Z_R$ and $\iota\in\{-1,1\}$ such that
	\begin{equation*}
	\ell:=k+\iota r,\quad0<|\ell|<R,\quad\ell\notin\R p.
	\end{equation*}
	Since $\mathcal C_r\in\mathcal S$ and $w\in\mathcal N$, the invariance of $\mathcal N$ under $\mathcal S$ implies that $\mathsf P_l\mathcal C_rw\in\mathsf P_l\mathcal N$. By the support property established above, $(\mathcal C_rw)_\ell=0$.

	On the other hand, by~\eqref{eq ShearAction}, the only Fourier frequencies of $w$ contributing to $(\mathcal C_rw)_\ell$ are those at $k$ and $k+2\iota r$. Since $k+2\iota r$ is not parallel to $p$, we obtain $w_{k+2\iota r}=0$ and
	\begin{equation*}
	|(\mathcal C_rw)_\ell|=\frac{|a_r|}{R^2}|k\times r|\left|1-\frac{R^2}{|k|^2}\right||w_k|>0,
	\end{equation*}
	This contradiction proves that $\mathsf P_l\mathcal N=\{0\}$.

	\vspace{0.3em}
	For $D=-\Delta$ or $\mathcal D_z$, write
	\begin{equation*}
	\mathcal B_N(\mathcal O,D;v)=\max_{S\in\mathcal S_N(D)}\|\mathcal OSv\|.
	\end{equation*}
	Since $\mathsf P_l\mathcal N=\{0\}$ and $\|\mathsf P_lv\|=1$ on $\Sigma_V$, each $v\in\Sigma_V$ satisfies $\mathcal B_n(\Pi_u,-\Delta;v)>0$ for some $n\in\N^+$. We use weak compactness to choose $n$ and a positive lower bound independently of $v$.

	Indeed, by~\eqref{eq ConeBound}, $\Sigma_V\subset B_V(0,R^2)$. Since $\mathsf P_l$ and $(-\Delta)^{-1}$ are compact, the maps
	\begin{equation*}
	v\mapsto\|\mathsf P_lv\|,\quad v\mapsto\langle(-\Delta)^{-1}v,v\rangle
	\end{equation*}
	are weakly continuous on $B_V(0,R^2)$. Hence $F(v)=\|v\|^2-R^2\langle(-\Delta)^{-1}v,v\rangle$ is weakly lower semicontinuous on this ball. It follows that $\Sigma_V$ is a weakly closed subset of the weakly compact ball $B_V(0,R^2)$ and is therefore weakly compact.

	It follows from~\eqref{eq ObservationRows} that each $\Pi_uS$ is a bounded linear operator from $V$ into the finite-dimensional space $E_u$. In particular, $\mathcal B_n(\Pi_u,-\Delta;\cdot)$ is weakly continuous as the maximum of finitely many weakly continuous functions. Since $\Sigma_V\cap\mathcal N=\varnothing$, the sets
	\begin{equation*}
	\{v\in\Sigma_V:\mathcal B_n(\Pi_u,-\Delta;v)>0\},\quad n\in\N^+,
	\end{equation*}
	form an increasing weakly open cover of $\Sigma_V$. By weak compactness, there exists $N\in\N^+$ such that $\{v\in\Sigma_V:\mathcal B_N(\Pi_u,-\Delta;v)>0\}=\Sigma_V$. By weak continuity,
	\begin{equation*}
	c_0:=\min_{v\in\Sigma_V}\mathcal B_N(\Pi_u,-\Delta;v)>0.
	\end{equation*}

	\vspace{0.3em}
	We first show that the lower bound obtained above is stable under small perturbations of $\Pi_u$. Since each $\mathcal C_{g_i}$ is of order at most one and $-\Delta$ is of order two, every $S\in\mathcal S_N(-\Delta)$ has order at most $J+2|\mathbf{m}|\leq2N$. It then follows that
	\begin{equation*}
	\max_{S\in\mathcal S_N(-\Delta)}\|Sv\|_{H^{-2N}}\leq C_N\|v\|.
	\end{equation*}
	For each $v\in\Sigma_V$, choose $S\in\mathcal S_N(-\Delta)$ such that $\|\Pi_uSv\|=\mathcal B_N(\Pi_u,-\Delta;v)$. Combining the preceding estimate with~\eqref{eq ConeBound}, we obtain, for $\rho$ sufficiently small,
	\begin{align*}
	\mathcal B_N(\mathcal O,-\Delta;v)&\geq\|\Pi_uSv\|-\|(\mathcal O-\Pi_u)Sv\|\geq c_0-C_N\rho\|v\|\geq c_0/2.
	\end{align*}

	\vspace{0.3em}

	Finally, it remains to transfer the preceding estimate to $\mathcal S_N(\mathcal D_z)$. To this end, write $x=Q^{-1}z$ and recall that $\mathcal D_z=\varepsilon\Delta+\sum_{i=1}^dx_i\mathcal C_{g_i}$. For any $T\in\mathcal S_n(\mathcal D_z)$, we have
	\begin{equation*}
	\varepsilon[-\Delta,T]=\sum_{i=1}^dx_i[\mathcal C_{g_i},T]-[\mathcal D_z,T].
	\end{equation*}
	Clearly, both $\mathcal C_{g_i}T$ and $T\mathcal C_{g_i}$ belong to $\mathcal S_{n+1}(\mathcal D_z)$. Moreover, writing $T=T_1\cdots T_J$ with $T_j=\operatorname{ad}_{\mathcal D_z}^{m_j}(\mathcal C_{g_{i_j}})$, we obtain
	\begin{equation*}
	[\mathcal D_z,T]=\sum_{j=1}^JT_1\cdots T_{j-1}[\mathcal D_z,T_j]T_{j+1}\cdots T_J,
	\end{equation*}
	where each summand belongs to $\mathcal S_{n+1}(\mathcal D_z)$. Thus $\varepsilon[-\Delta,T]\in\operatorname{span}\mathcal S_{n+1}(\mathcal D_z)$. By induction, we deduce that
	\begin{equation*}
	\varepsilon^m\operatorname{ad}_{-\Delta}^m(\mathcal C_{g_i})\in\operatorname{span}\mathcal S_{m+1}(\mathcal D_z),\quad m\in\N,
	\end{equation*}
	with coefficients that are polynomials in $x$ of degree at most $m$.

	Now fix $S\in\mathcal S_N(-\Delta)$ with multi-indices $\mathbf i$ and $\mathbf m$ as in~\eqref{eq ObservationProducts}. Multiplying the preceding expansions in the prescribed order, we obtain
	\begin{equation*}
	\varepsilon^{|\mathbf m|}S=\prod_{j=1}^J\left(\varepsilon^{m_j}\operatorname{ad}_{-\Delta}^{m_j}(\mathcal C_{g_{i_j}})\right)=\sum_{\ell=1}^La_\ell(x)T_\ell,\quad T_\ell\in\mathcal S_N(\mathcal D_z),
	\end{equation*}
	where $L\in\N^+$ depends only on $\mathbf i$ and $\mathbf m$. Since $x=Q^{-1}z$ remains bounded for $z\in B_H(f_p,1)\cap\Ran Q$ and only finitely many pairs $(\mathbf i,\mathbf m)$ are admissible, we have
	\begin{equation*}
	\sum_{\ell=1}^L|a_\ell(x)|\leq C_N
	\end{equation*}
	uniformly in $z$ and $S$. Apply the preceding expansion to $v$. For $0<\varepsilon\leq1$,
	\begin{align*}
	\varepsilon^N\|\mathcal OSv\|&\leq\varepsilon^{|\mathbf m|}\|\mathcal OSv\|\leq\sum_{\ell=1}^L|a_\ell(x)|\,\|\mathcal OT_\ell v\|\leq C_N\mathcal B_N(\mathcal O,\mathcal D_z;v).
	\end{align*}

	Taking the maximum over $S\in\mathcal S_N(-\Delta)$, we conclude that
	\begin{equation*}
	\mathcal B_N(\mathcal O,\mathcal D_z;v)\geq\frac{\varepsilon^N}{C_N}\mathcal B_N(\mathcal O,-\Delta;v)\geq\frac{c_0}{2C_N}\varepsilon^N,\quad v\in\Sigma_V.
	\end{equation*}
	This completes the proof of~\eqref{eq WordObservation}.
	\end{proof}

	\begin{proof}[Proof of Lemma~\ref{lemma Bridge}]
	Choose $p,N,c,\rho$ as in Lemma~\ref{lemma Observation}, decreasing $\rho$ if necessary so that $\rho\leq1$. We expand $\mathcal O\xi(\tau)$ and use~\eqref{eq WordObservation} to bound one coefficient from below. It then remains to obtain a uniform lower bound on the probability of excitation with the endpoint prescribed.

	Fix $K>0$ and set
	\begin{equation*}
	a=N+1,\quad b=(2a+1)N,\quad s=2(2N+1),\quad\tau=\varepsilon^a,\quad\delta=\sqrt{\varepsilon\tau}.
	\end{equation*}
	With these choices, we have, for $0<\varepsilon<1$,
	\begin{equation}\label{eq BridgeOrders}
	\tau\leq\delta\leq1,\quad\varepsilon^N\tau^{2N}=\varepsilon^b,\quad\frac{\tau}{\varepsilon^N}=\frac{\tau^{2N+1}}{\varepsilon^b}=\varepsilon.
	\end{equation}

	\vspace{0.6em}
	Introducing the rescaled increments
	\begin{equation*}
	Y(t)=\delta^{-1}Q^{-1}\bigl(Z(\tau t)-z\bigr),\quad0\leq t\leq1,
	\end{equation*}
	we see that conditioning as in~\eqref{eq BridgeSeed} amounts to prescribing $Y(1)=\kappa$. Let $\theta=\varepsilon R^2\tau=R^2\delta^2$. By \eqref{eq GeneralNormal} and Brownian scaling, the unconditioned process $Y$ has the same law as $\bar Y+U$, where
	\begin{equation*}
	\bar Y(t):=\frac{e^{-\theta t}-1}{\delta}\,Q^{-1}z,\quad U(t):=\int_0^te^{-\theta(t-r)}\mathrm{d}W(r).
	\end{equation*}
	Here $W$ is a standard $d$-dimensional Brownian motion.

	To condition on $Y(1)=\kappa$, we decompose $U$ into a component determined by $U(1)$ and an independent Gaussian process. Set $\beta(t)=\sinh(\theta t)/\sinh\theta$. By direct computation,
	\begin{equation*}
	\E\!\left[U(t)U(1)^T\right]=e^{-\theta}\frac{\sinh(\theta t)}{\theta}I_d=\beta(t)\E\!\left[U(1)U(1)^T\right].
	\end{equation*}
	The process $U-\beta U(1)$ is independent of $U(1)$. We may therefore realize all the conditional paths using the same $W$ by setting
	\begin{equation}\label{eq BridgeLaw}
	Y(t)=\bar Y(t)+U(t)+\beta(t)\!\left(\kappa-\bar Y(1)-U(1)\right).
	\end{equation}

	We next compare $Y$ with the Brownian bridge $B^\kappa(t)=W(t)-tW(1)+t\kappa$ driven by the same $W$. By integration by parts,
	\begin{equation*}
	U(t)-W(t)=-\theta\int_0^te^{-\theta(t-r)}W(r)\mathrm{d}r,
	\end{equation*}
	and hence $\|U-W\|_\infty\leq\theta\|W\|_\infty$. Furthermore, noting that
	\begin{equation*}
	\|\bar Y\|_\infty\leq C\frac{\theta}{\delta}\leq C\delta,\quad\sup_{0\leq t\leq1}|\beta(t)-t|\leq C\theta^2,\quad0\leq\beta(t)\leq1,
	\end{equation*}
	we obtain, for $|\kappa|\leq K$,
	\begin{align}
	\|Y-B^\kappa\|_\infty&\leq2\|\bar Y\|_\infty+2\|U-W\|_\infty+C\theta^2(K+\|W\|_\infty)\leq C_K\delta(1+\|W\|_\infty).\label{eq BridgeError}
	\end{align}

	\vspace{0.3em}
	For $y\in C\!\left([0,1];\R^d\right)$, set $D_y(t):=\mathcal D_{z+\delta Qy(t)}=\mathcal D_z+\delta\sum_{i=1}^dy^i(t)\mathcal C_{g_i}$. Recalling that $Z(\tau t)=z+\delta QY(t)$ and rescaling time in the second equation of~\eqref{eq GeneralNormal}, we obtain the following identity in $H^{-2}$
	\begin{equation}\label{eq BridgeIntegral}
	\xi(\tau t)=v+\tau\int_0^tD_Y(r)\xi(\tau r)\mathrm{d}r.
	\end{equation}
	Moreover, for each $m\in\Z$, \eqref{eq Euler} gives
	\begin{equation}\label{eq BridgeOperator}
	\sup_{0\leq t\leq1}\|D_y(t)w\|_{H^{m-2}}\leq C_m\!\left(1+\delta\|y\|_\infty\right)\|w\|_{H^m}.
	\end{equation}
	Therefore, each application of $D_y(t)$ entails a loss of at most two derivatives, so that a product of $2N+1$ such operators maps $H^0$ into $H^{-s}$ by our choice of $s$.

	Set $\Delta_j=\{\mathbf t:1>t_1>\cdots>t_j>0\}$. Iterating~\eqref{eq BridgeIntegral}, we obtain
	\begin{equation}\label{eq BridgeExpansion}
	\mathcal O\xi(\tau)=\mathcal P(Y)+\mathcal R,
	\end{equation}
	where
	\begin{align*}
	\mathcal P(y)&=\mathcal Ov+\sum_{j=1}^{2N}\tau^j\!\int_{\Delta_j}\mathcal OD_y(t_1)\cdots D_y(t_j)v\mathrm{d}\mathbf t,\\
	\mathcal R&=\tau^{2N+1}\int_{\Delta_{2N+1}}\mathcal OD_Y(t_1)\cdots D_Y(t_{2N+1})\xi(\tau t_{2N+1})\mathrm{d}\mathbf t.
	\end{align*}
	Since $D_y(t)$ is affine in $y(t)$, the map $\mathcal P:C([0,1];\R^d)\to E_u$ is a polynomial functional of degree at most $2N$. To estimate the remainder, apply~\eqref{eq LinearSobolev} with $m=0$ and use Lemma~\ref{lemma ConeBound}. Then
	\begin{align*}
	\sup_{0\leq t\leq1}\|\xi(\tau t)\|&\leq\|v\|\exp\left(C\tau\int_0^1\|Z(\tau r)\|\mathrm{d}r\right)\leq R^2\exp\left(C\tau(1+\delta\|Y\|_\infty)\right).
	\end{align*}
	Since $\|\mathcal O\|_{\mathscr L(H^{-s},E_u)}\leq C$ by \eqref{eq ProjectionSobolev} and the choice of $\rho$, we deduce from \eqref{eq BridgeOperator} and \eqref{eq BridgeOrders} that, whenever $\|Y\|_\infty\leq M$,
	\begin{equation}\label{eq BridgeRemainder}
	\|\mathcal R\|\leq C_M\tau^{2N+1}=C_M\varepsilon^{b+1}.
	\end{equation}

	\vspace{0.3em}
	We next show how the ordered products in \eqref{eq ObservationProducts} arise from the expansion of $\mathcal P$. Expand each factor $D_y(t)=\mathcal D_z+\delta\sum_{i=1}^dy^i(t)\mathcal C_{g_i}$ and collect terms of the same degree in $y$ to obtain
	\begin{equation}\label{eq BridgePolynomial}
	\mathcal P(y)=A_0+\sum_{J=1}^{2N}\sum_{\mathbf i\in\{1,\dots,d\}^J}\int_{\Delta_J}A_{\mathbf i}(\mathbf t)\prod_{j=1}^Jy^{i_j}(t_j)\mathrm{d}\mathbf t,
	\end{equation}
	where $\mathbf i=(i_1,\ldots,i_J)$ ranges over $\{1,\ldots,d\}^J$ and the constant term $A_0$ is given by
	\begin{equation*}
	A_0=\sum_{\ell=0}^{2N}\frac{\tau^\ell}{\ell!}\mathcal O\mathcal D_z^\ell v.
	\end{equation*}
	To determine the kernels $A_{\mathbf i}$, fix $1\leq J\leq2N$ and denote by $t_1>\cdots>t_J$ the times at which the noise factors $\mathcal C_{g_{i_1}},\ldots,\mathcal C_{g_{i_J}}$ occur. The remaining factors are all copies of $\mathcal D_z$. Set $t_0=1$ and $t_{J+1}=0$. Let $r_j\in\N$ be the number of such copies in $(t_{j+1},t_j)$, so that $r_0+\cdots+r_J\leq2N-J$. Integrating over these ordered times, we find
	\begin{equation*}
	\tau^{r_j}\!\int_{t_{j+1}<u_{r_j}<\cdots<u_1<t_j}\mathrm{d}\mathbf u=h_{r_j}(t_j-t_{j+1}),\quad h_r(x)=\frac{(\tau x)^r}{r!},
	\end{equation*}
	with the convention $h_0\equiv1$. Each of the $J$ noise factors contributes $\tau\delta$. Summing over all distributions of the remaining copies of $\mathcal D_z$ among the $J+1$ intervals, we obtain
	\begin{equation}\label{eq BridgeKernel}
	A_{\mathbf i}(\mathbf t)=(\tau\delta)^J\sum_{r_0+\cdots+r_J\leq2N-J}\left(\prod_{j=0}^Jh_{r_j}(t_j-t_{j+1})\right)\mathcal O\mathcal D_z^{r_0}\mathcal C_{g_{i_1}}\mathcal D_z^{r_1}\cdots\mathcal C_{g_{i_J}}\mathcal D_z^{r_J}v.
	\end{equation}
	Since $h_r$ has degree $r$, the kernel $A_{\mathbf i}$ is an $E_u$-valued polynomial in $\mathbf t$ of degree at most $2N-J$.

	Observe that $t_j$ enters \eqref{eq BridgeKernel} only through $h_{r_{j-1}}(t_{j-1}-t_j)$ and $h_{r_j}(t_j-t_{j+1})$. Since $h_r'=\tau h_{r-1}$ with $h_{-1}=0$, we have
	\begin{align*}
	\partial_{t_j}h_{r_{j-1}}(t_{j-1}-t_j)=-\tau h_{r_{j-1}-1}(t_{j-1}-t_j),\quad\partial_{t_j}h_{r_j}(t_j-t_{j+1})=\tau h_{r_j-1}(t_j-t_{j+1}).
	\end{align*}
	Differentiate with respect to $t_j$. Decreasing $r_{j-1}$ by one in the first sum and $r_j$ by one in the second, we recover the same scalar factors as in~\eqref{eq BridgeKernel}, now with $r_0+\cdots+r_J\leq2N-J-1$. The two operator products differ only in the position of the additional factor $\mathcal D_z$. Combining the two terms amounts to replacing $\mathcal C_{g_{i_j}}$ by
	\begin{equation*}
	\tau\bigl(\mathcal C_{g_{i_j}}\mathcal D_z-\mathcal D_z\mathcal C_{g_{i_j}}\bigr)=-\tau\operatorname{ad}_{\mathcal D_z}(\mathcal C_{g_{i_j}}).
	\end{equation*}
	Applying the preceding differentiation rule $m_j$ times in each variable $t_j$ and evaluating at the origin, we obtain, for $J+|\mathbf m|\leq2N$,
	\begin{equation}\label{eq BridgeCoefficient}
	\partial^{\mathbf m}A_{\mathbf i}(\mathbf{0})=(-\tau)^{|\mathbf m|}(\tau\delta)^J\sum_{\ell=0}^{2N-J-|\mathbf m|}\frac{\tau^\ell}{\ell!}\mathcal O\mathcal D_z^\ell\left(\prod_{j=1}^J\operatorname{ad}_{\mathcal D_z}^{m_j}(\mathcal C_{g_{i_j}})\right)v.
	\end{equation}
	This identity also holds for $J=0$, with the left-hand side interpreted as $A_0$ and the empty product as $I$. These computations hold first for $v\in V\cap C^\infty$ and extend to all $v\in V$ by~\eqref{eq BridgeOperator} and density.

	\vspace{0.3em}
	We now choose appropriate $J,\mathbf{i}$ and $\mathbf{m}$ so that the term with $\ell=0$ dominates the remaining terms in \eqref{eq BridgeCoefficient}. Since $s\geq2N$, the embedding $H^{-2N}\hookrightarrow H^{-s}$ is contractive, and hence
	\begin{equation*}
	\|\mathcal O-\Pi_u\|_{\mathscr L(H^{-2N},E_u)}\leq\|\mathcal O-\Pi_u\|_{\mathscr L(H^{-s},E_u)}\leq\rho.
	\end{equation*}
	Together with $\|z-f_p\|\leq\rho\leq1$, this allows us to apply Lemma \ref{lemma Observation}. For each $v\in\Sigma_V$, there exist $J,\mathbf i,\mathbf m$ with $J+|\mathbf m|\leq N$ such that
	\begin{equation*}
	\|\mathcal OSv\|\geq c\varepsilon^N,\quad S=\prod_{j=1}^J\operatorname{ad}_{\mathcal D_z}^{m_j}(\mathcal C_{g_{i_j}}).
	\end{equation*}

	To estimate the remaining terms, expand the commutators in $\mathcal D_z^\ell S$. Each resulting product contains $J$ noise operators and $\ell+|\mathbf m|$ copies of $\mathcal D_z$. By \eqref{eq Euler} and \eqref{eq BridgeOperator}, these operators lose at most one and two derivatives, respectively. Thus the order of $\mathcal D_z^\ell S$ is bounded by
	\begin{equation*}
	2\ell+J+2|\mathbf m|\leq4N-J\leq s,\quad0\leq\ell\leq2N-J-|\mathbf m|.
	\end{equation*}
	Combining \eqref{eq ConeBound} with $\|\mathcal O\|_{\mathscr L(H^{-s},E_u)}\leq C$, we obtain
	\begin{equation*}
	\|\mathcal O\mathcal D_z^\ell Sv\|\leq C\|\mathcal D_z^\ell Sv\|_{H^{-s}}\leq C\|v\|\leq CR^2,
	\end{equation*}
	uniformly over all admissible indices. It then follows that
	\begin{equation*}
	\left\|\sum_{\ell=1}^{2N-J-|\mathbf m|}\frac{\tau^\ell}{\ell!}\,\mathcal O\mathcal D_z^\ell Sv\right\|\leq C\sum_{\ell\in\N^+}\frac{\tau^\ell}{\ell!}\leq C'\tau.
	\end{equation*}

	Since $\tau/\varepsilon^N=\varepsilon$, the contribution of the remaining terms is at most $\frac{c}{2}\varepsilon^N$ for sufficiently small $\varepsilon$. Substituting these estimates into \eqref{eq BridgeCoefficient} and using $2J+|\mathbf m|\leq2N$, we obtain
	\begin{align}
	\|\partial^{\mathbf m}A_{\mathbf i}(\mathbf{0})\|&\geq\tau^{J+|\mathbf m|}\delta^J\bigl(c\varepsilon^N-C'\tau\bigr)\geq\frac{c}{2}\tau^{2J+|\mathbf m|}\varepsilon^N\geq\frac{c}{2}\tau^{2N}\varepsilon^N=\frac{c}{2}\varepsilon^b,\label{eq CoefficientBound}
	\end{align}
	where the last equality follows from \eqref{eq BridgeOrders}.

	\vspace{0.6em}
	Let $\mathcal P$ range over all functionals of the form \eqref{eq BridgePolynomial}, with $A_0\in E_u$ and $E_u$-valued polynomial kernels $A_{\mathbf i}$ of degree at most $2N-J$. We claim that for every $\kappa\in\R^d$, if $\mathcal P(B^\kappa)=0$ almost surely, then
	\begin{equation}\label{eq BridgeDetection}
	A_0=0,\;A_{\mathbf i}\equiv0,\quad1\leq J\leq2N,\;\mathbf i\in\{1,\ldots,d\}^J.
	\end{equation}

	Suppose that $\mathcal P(B^\kappa)=0$ almost surely. Let $y$ be any continuous path from $0$ to $\kappa$. Combining $y(1)=\kappa$ and the definition of $B^\kappa$, we have
	\begin{equation*}
	\|B^\kappa-y\|_\infty\leq\|W-y\|_\infty+|W(1)-y(1)|\leq2\|W-y\|_\infty.
	\end{equation*}
	By the full support of Wiener measure, it follows that for every $r>0$,
	\begin{equation*}
	\Pb\{\|B^\kappa-y\|_\infty<r\}\geq\Pb\{\|W-y\|_\infty<r/2\}>0.
	\end{equation*}
	Since $\mathcal P$ is continuous and $\mathcal P(B^\kappa)=0$ almost surely, we conclude that $\mathcal P(y)=0$.

	Suppose that some kernel is nonzero. Among the multi-indices $\mathbf i$ for which $A_{\mathbf i}\not\equiv0$, choose one of maximal length, say $\mathbf i=(i_1,\ldots,i_J)$, and $\mathbf t^*\in\Delta_J$ such that $A_{\mathbf i}(\mathbf t^*)\neq0$. To recover $A_{\mathbf i}(\mathbf t^*)$, we introduce localized perturbations of the linear path $t\mapsto t\kappa$ near the times $t_1^*,\ldots,t_J^*$. For $h>0$ small enough, the intervals $I_{j,h}=(t_j^*-h,t_j^*+h)$ satisfy
	\begin{equation*}
	I_{1,h}\times\cdots\times I_{J,h}\subset\Delta_J.
	\end{equation*}
	For each $j$, choose a nonnegative function $\phi_{j,h}\in C([0,1])$ such that
	\begin{equation*}
	\operatorname{supp}\phi_{j,h}\subset I_{j,h},\quad\int_0^1\phi_{j,h}(t)\mathrm{d}t=1.
	\end{equation*}
	We then consider the family of paths
	\begin{equation*}
	y_x(t)=t\kappa+\sum_{j=1}^Jx_j\phi_{j,h}(t)\mathbf e_{i_j},\quad x\in\R^J,
	\end{equation*}
	where $(\mathbf e_i)_{i=1}^d$ denotes the canonical basis of $\R^d$. Since each $y_x$ joins $0$ to $\kappa$, the polynomial $x\mapsto\mathcal P(y_x)$ vanishes identically.

	By maximality of $J$ and the affine dependence of $y_x$ on $x$, only terms involving exactly $J$ factors can contribute to the mixed derivative. Using the identity
	\begin{equation*}
	\partial_{x_r}y_x^i(t)=\delta_{i,i_r}\phi_{r,h}(t),\quad1\leq i\leq d,\;1\leq r\leq J,
	\end{equation*}
	we deduce from \eqref{eq BridgePolynomial} and the Leibniz rule that
	\begin{align*}
	0=\left.\partial_{x_1}\cdots\partial_{x_J}\mathcal P(y_x)\right|_{x=0}=\sum_{\sigma\in\operatorname{Sym}(J)}\int_{\Delta_J}A_{i_{\sigma(1)},\ldots,i_{\sigma(J)}}(\mathbf t)\prod_{j=1}^J\phi_{\sigma(j),h}(t_j)\mathrm{d}\mathbf t,
	\end{align*}
	where $\operatorname{Sym}(J)$ denotes the permutation group on $\{1,\ldots,J\}$. By the choice of $\phi_{j,h}$, a nonzero contribution from a permutation $\sigma$ requires
	\begin{equation*}
	t_j\in I_{\sigma(j),h},\quad j=1,\ldots,J.
	\end{equation*}
	Since $t_1>\cdots>t_J$ on $\Delta_J$ and the intervals $I_{1,h},\ldots,I_{J,h}$ are ordered from right to left, only the identity permutation contributes. Consequently, by continuity of $A_{\mathbf i}$ and the normalization of $\phi_{j,h}$, we obtain
	\begin{equation*}
	0=\int_{\Delta_J}A_{\mathbf i}(\mathbf t)\prod_{j=1}^J\phi_{j,h}(t_j)\mathrm{d}\mathbf t\rightarrow A_{\mathbf i}(\mathbf t^*),\quad\text{as }h\rightarrow0.
	\end{equation*}
	This contradicts  the choice of $\mathbf t^*$. Hence all the kernels vanish, and so does $A_0$.

	\vspace{0.3em}
	Let the space of functionals $\mathcal P$  of the form~\eqref{eq BridgePolynomial} be equipped with the coefficient norm 
	\begin{equation*}
	\|\mathcal P\|_*=\max_{\substack{J+|\mathbf m|\leq2N,\;\mathbf i\in\{1,\ldots,d\}^J}}\|\partial^{\mathbf m}A_{\mathbf i}(\mathbf0)\|,
	\end{equation*}
	where the term corresponding to $J=0$ is $\|A_0\|$. Since each $\mathcal P$ is determined by finitely many coefficients taking values in the finite-dimensional space $E_u$, the space of all $\mathcal P$ is finite-dimensional. In particular, the set
	\begin{equation*}
	\mathcal A_K=\{\mathcal P:\|\mathcal P\|_*=1\}\times B_{\R^d}(0,K)
	\end{equation*}
	is compact. For each fixed realization of $W$, $(\mathcal P,\kappa)\mapsto\mathcal P(B^\kappa)$ is continuous. By dominated convergence and~\eqref{eq BridgeDetection}, the map  
	\begin{equation*}
	(\mathcal P,\kappa)\mapsto\E\!\left[1\wedge\|\mathcal P(B^\kappa)\|\right]
	\end{equation*}
	is continuous and strictly positive on $\mathcal A_K$. By compactness of $\mathcal A_K$,
	\begin{equation*}
	\eta_K:=\frac{1}{4}\min_{(\mathcal P,\kappa)\in\mathcal A_K}\E\!\left[1\wedge\|\mathcal P(B^\kappa)\|\right]>0.
	\end{equation*}

	To turn this lower bound into a probability estimate, observe that for every $(\mathcal P,\kappa)\in\mathcal A_K$,
	\begin{align*}
	4\eta_K&\leq\E\bigl[1\wedge\|\mathcal P(B^\kappa)\|\bigr]\leq2\eta_K+\Pb\bigl\{\|\mathcal P(B^\kappa)\|>2\eta_K\bigr\}.
	\end{align*}
	Choosing $M_K$ sufficiently large that $\Pb\{\|W\|_\infty>M_K\}\leq\eta_K$, we conclude that
	\begin{equation}\label{eq BridgeUniformProbability}
	\inf_{(\mathcal P,\kappa)\in\mathcal A_K}\Pb\bigl\{\|\mathcal P(B^\kappa)\|>2\eta_K,\|W\|_\infty\leq M_K\bigr\}\geq\eta_K.
	\end{equation}

	\vspace{0.3em}
	Returning to the polynomial $\mathcal P$ in~\eqref{eq BridgeExpansion}, we deduce from~\eqref{eq CoefficientBound} that
	\begin{equation*}
	\|\mathcal P\|_*\geq c\varepsilon^b/2.
	\end{equation*}
	Setting $\widehat{\mathcal P}=\mathcal P/\|\mathcal P\|_*$, we have $(\widehat{\mathcal P},\kappa)\in\mathcal A_K$ whenever $|\kappa|\leq K$. By~\eqref{eq BridgeUniformProbability},
	\begin{equation}
	\Omega_0:=\left\{\|\widehat{\mathcal P}(B^\kappa)\|>2\eta_K,\;\|W\|_\infty\leq M_K\right\},\quad\Pb(\Omega_0)\geq\eta_K.\label{eq BridgeUniformProbabilityNormalization}
	\end{equation}
	We shall show that on $\Omega_0$, both the error induced by replacing $B^\kappa$ with $Y$ and the remainder in~\eqref{eq BridgeExpansion} are negligible.

	To transfer~\eqref{eq BridgeUniformProbabilityNormalization} from $B^\kappa$ to $Y$, observe that the normalized polynomials $\widehat{\mathcal P}$ are uniformly Lipschitz on bounded sets of paths. Indeed, for $\|y\|_\infty,\|\widetilde y\|_\infty\leq M$, we have
	\begin{equation*}
	\left|\prod_{j=1}^Jy^{i_j}(t_j)-\prod_{j=1}^J\widetilde y^{i_j}(t_j)\right|\leq JM^{J-1}\|y-\widetilde y\|_\infty.
	\end{equation*}
	Substituting this bound into~\eqref{eq BridgePolynomial}, we obtain
	\begin{equation*}
	\left\|\widehat{\mathcal P}(y)-\widehat{\mathcal P}(\widetilde y)\right\|\leq C_M\|y-\widetilde y\|_\infty.
	\end{equation*}

	On $\Omega_0$, $\|B^\kappa\|_\infty\leq2M_K+K$. Hence, by~\eqref{eq BridgeError},
	\begin{equation*}
	\|Y-B^\kappa\|_\infty\leq C_K\delta,\quad\|Y\|_\infty+\|B^\kappa\|_\infty\leq C_K.
	\end{equation*}
	Combining the preceding Lipschitz estimate with \eqref{eq BridgeExpansion} and \eqref{eq BridgeRemainder}, we obtain
	\begin{align*}
	\left\|\frac{\mathcal O\xi(\tau)}{\|\mathcal P\|_*}-\widehat{\mathcal P}(B^\kappa)\right\|&\leq\left\|\widehat{\mathcal P}(Y)-\widehat{\mathcal P}(B^\kappa)\right\|+\frac{\|\mathcal R\|}{\|\mathcal P\|_*}\leq C_K\delta+\frac{C_K\varepsilon^{b+1}}{\|\mathcal P\|_*}\leq C_K(\delta+\varepsilon).
	\end{align*}
	Choose $0<c_K\leq\min\{\eta_K,c\eta_K/2\}$ sufficiently small so that $C_K(\delta+\varepsilon)\leq\eta_K$ for any $\varepsilon\in(0,c_K)$. Then on $\Omega_0$,
	\begin{align*}
	\|\mathcal O\xi(\tau)\|&\geq\|\mathcal P\|_*\!\left(\left\|\widehat{\mathcal P}(B^\kappa)\right\|-\eta_K\right)\geq\eta_K\|\mathcal P\|_*\geq c\eta_K\varepsilon^b/2\geq c_K\varepsilon^b.
	\end{align*}
	Combining the conditional representation~\eqref{eq BridgeLaw} with~\eqref{eq BridgeUniformProbabilityNormalization}, we conclude that
	\begin{equation*}
	\Pb_{z,v}\!\left\{\|\mathcal O\xi(\tau)\|\geq c_K\varepsilon^b\,\middle|\,Z(\tau)=z+\delta Q\kappa\right\}\geq\Pb(\Omega_0)\geq\eta_K\geq c_K.
	\end{equation*}
	This proves~\eqref{eq BridgeSeed} and completes the proof.
	\end{proof}

	\subsection{Proof of Theorem~\ref{thm growth}}\label{Sec 4.4}
	We first construct an invariant measure for the normalized system. We then combine the short-time estimate of Lemma~\ref{lemma Bridge} with the exponential growth in Proposition~\ref{prop Deterministic} to verify the criterion of Proposition~\ref{prop Growth}.

	\begin{proof}[Proof of Theorem~\ref{thm growth}]
	Fix $\nu>0$. If $\mathcal Z_R=\{p\}$, the lattice in~\eqref{eq ChosenSpace} contains the forced frequencies and is closed under addition. Thus, for $z\in E_R\cap\mathcal H$, the Fourier shifts in $\mathcal C_z$ preserve $E_R^\perp\cap\mathcal H$. The same holds for $\mathcal H=H$.

	Take $z_0\sim\mu_0$ independently of the driving Brownian motions and fix $v_0\in\Sigma\cap\mathcal H$. Such a $v_0$ can be chosen by normalizing a low Fourier mode in $\mathcal H$. Since $\Ran Q\subset\mathcal H$, the process $z$ is stationary in $E_R\cap\mathcal H$. By Lemma~\ref{lemma NormalEstimates}~\textup{\ref{it:normal}}, $v(t)\in\Sigma\cap\mathcal H$ for all $t\geq0$. Set
	\begin{equation*}
	\overline\mu_T=\frac1T\int_0^T\law(z(t),v(t))\mathrm{d}t,\quad T\geq1.
	\end{equation*}
	Integrating~\eqref{eq NormalEnergy} and using Lemma~\ref{lemma ConeBound}, we deduce that
	\begin{align*}
	2\nu\int\|\nabla v\|^2\mathrm{d}\overline\mu_T(z,v)&\leq\frac{\|v_0\|^2}T+\frac{C_R}T\E\int_0^T(\nu+\|z(t)\|)\mathrm{d}t\leq\frac{R^4}T+C_R\left(\nu+\int_{E_R}\|z\|\mathrm{d}\mu_0(z)\right).
	\end{align*}
	By the compact embedding of $H^1$ into $H$, the second marginals are tight. Since the first marginal is $\mu_0$, it follows that $\{\overline\mu_T\}_{T\geq1}$ is tight. By the Feller property in Lemma~\ref{lemma NormalEstimates}~\textup{\ref{it:Feller}} and the Krylov--Bogoliubov theorem, any weak limit along a sequence $T_n\to\infty$ is an invariant probability measure on $(E_R\cap\mathcal H)\times(\Sigma\cap\mathcal H)$.

	\vspace{0.6em}
	We next prove~\eqref{eq growth}. By Proposition~\ref{prop Growth}, it suffices to verify~\eqref{eq Amplification} on each active subspace $V$. Recall that $\varepsilon=\nu^{3/2}$ and $Z(t)=\sqrt\nu z(\sqrt\nu t)$. Thus the time interval $[0,1]$ in~\eqref{eq Amplification} corresponds to $[0,t_\varepsilon]$ in~\eqref{eq GeneralNormal}, where
	\begin{equation*}
	t_\varepsilon=\nu^{-1/2}=\varepsilon^{-1/3},\quad\varepsilon t_\varepsilon=\nu.
	\end{equation*}
	In particular, as $\nu\to0$, the time available for growth tends to infinity, while the displacement of $Z$ over this interval tends to zero in probability.

	Fix $V$ and use the notation of Lemma~\ref{lemma Bridge} with $K=2\sqrt d$. Since $d_p(V)>0$, we may choose $\lambda_V>0$ such that $2\lambda_V<\alpha$. Let $\delta,c,C_s>0$ be the constants in Proposition~\ref{prop Deterministic} for this choice of $s$ and $\gamma=2\lambda_V$. Take
	\begin{equation*}
	0<r<\min\left\{\delta/3,\rho/(1+3C_s)\right\}.
	\end{equation*}
	Since $f_p$ is a column of $Q$, $f_p\in\Ran Q=\supp\widehat\mu_0$. In particular, $\widehat\mu_0(B_H(f_p,r)\cap\Ran Q)>0$.

	\vspace{0.6em}
	Consider~\eqref{eq GeneralNormal} with $(Z(0),\xi(0))=(z,v)\in(B_H(f_p,r)\cap\Ran Q)\times\Sigma_V$. The estimates below are uniform in $(z,v)$. For $0<\varepsilon<\min\{1,r,c_K\}$, set
	\begin{equation*}
	\tau=\varepsilon^a,\quad T=t_\varepsilon-\tau,\quad\hat Z(t)=Z(\tau+t),\quad0\leq t\leq T.
	\end{equation*}
	To apply Lemma~\ref{lemma Bridge} on $[0,\tau]$ and Proposition~\ref{prop Deterministic} on $[\tau,t_\varepsilon]$, we consider the event
	\begin{equation*}
	\Omega_\varepsilon=\{|\kappa|\leq K,\;\|\hat Z-f_p\|_\infty\leq2r\},\quad\kappa=\frac{Q^{-1}(Z(\tau)-z)}{\sqrt{\varepsilon\tau}}.
	\end{equation*}
	Let us first estimate $\Pb_{z,v}(\Omega_\varepsilon)$. By~\eqref{eq GeneralNormal},
	\begin{equation*}
	Z(t)-z=(e^{-\varepsilon R^2t}-1)z+\sqrt\varepsilon e^{-\varepsilon R^2t}\int_0^te^{\varepsilon R^2s}Q\mathrm{d}W(s).
	\end{equation*}
	Using the uniform bound on $Q^{-1}z$ for $z\in B_H(f_p,r)\cap\Ran Q$, we calculate that
	\begin{equation*}
	\E_{z,v}|\kappa|^2=\frac{(1-e^{-\varepsilon R^2\tau})^2}{\varepsilon\tau}|Q^{-1}z|^2+\frac d\tau\int_0^\tau e^{-2\varepsilon R^2(\tau-s)}\mathrm{d}s\leq d+C\varepsilon\tau.
	\end{equation*}
	For the longer interval, set $M_t=\int_0^te^{\varepsilon R^2s}Q\mathrm{d}W(s)$. Applying Doob's inequality and the It\^o isometry, one has
	\begin{align*}
	\E_{z,v}\sup_{0\leq t\leq t_\varepsilon}\|Z(t)-z\|^2&\leq2(\varepsilon R^2t_\varepsilon)^2\|z\|^2+2\varepsilon\E_{z,v}\sup_{0\leq t\leq t_\varepsilon}\|M_t\|^2\leq C\nu^2+8\varepsilon\Tr(QQ^*)\int_0^{t_\varepsilon}e^{2\varepsilon R^2s}\mathrm{d}s\\
	&\leq C\big(\nu^2+\nu e^{2R^2\nu}\big)\leq C\nu,
	\end{align*}
	where we used $\varepsilon t_\varepsilon=\nu$ and $\nu<1$. Using $z\in B_H(f_p,r)$ and Chebyshev's inequality, we compute
	\begin{align}
	\Pb_{z,v}(\Omega_\varepsilon)&\geq1-\Pb_{z,v}\{|\kappa|>K\}-\Pb_{z,v}\left\{\sup_{0\leq t\leq t_\varepsilon}\|Z(t)-z\|>r\right\}\notag\\
	&\geq1-\frac{d+C\varepsilon\tau}{4d}-\frac{C\nu}{r^2}\geq\frac12,\quad0<\nu<\nu_V,\label{eq Confinement}
	\end{align}
	where $\nu_V>0$ is chosen independently of $(z,v)$.

	\vspace{0.6em}
	We now estimate $\|\xi(t_\varepsilon)\|$ on $\Omega_\varepsilon$. As in Section~\ref{Sec 4.1}, $\xi(\tau)\in V$ and $\hat Z$ is admissible. On $\Omega_\varepsilon$, $\varepsilon+\|\hat Z-f_p\|_\infty<3r<\delta$. Thus by~\eqref{eq FutureFactor} and~\eqref{eq FutureExpansion},
	\begin{align}
	\|z-f_p\|+\|\mathcal O_T(\hat Z)-\Pi_u\|_{\mathscr L(H^{-s},E_u)}&\leq(1+3C_s)r\leq\rho,\label{eq FutureClose}\\
	\|\xi(t_\varepsilon)\|=\|\mathcal J^\varepsilon_{T,0}(\hat Z)\xi(\tau)\|&\geq ce^{2\lambda_VT}\|\mathcal O_T(\hat Z)\xi(\tau)\|.\label{eq FutureGrowth}
	\end{align}

	To estimate the last factor, we condition on $\hat Z$. Since $Z(\tau)=\hat Z(0)$, both $\kappa$ and $\Omega_\varepsilon$ are determined by $\hat Z$. Moreover, by the Markov property of $Z$,
	\begin{equation*}
	\law_{z,v}\big(Z|_{[0,\tau]}\mid\hat Z\big)=\law_{z,v}\big(Z|_{[0,\tau]}\mid Z(\tau)\big).
	\end{equation*}
	Thus, given $\hat Z$, the path on $[0,\tau]$ is an Ornstein--Uhlenbeck bridge from $z$ to $z+\sqrt{\varepsilon\tau}\,Q\kappa$ and the operator $\mathcal O_T(\hat Z)$ is fixed on $\Omega_\varepsilon$. Set $\mathcal O_T(\hat Z)=\Pi_u$ on $\Omega_\varepsilon^c$. The measurability of $\mathcal O_T(\hat Z)\xi(\tau)$ follows from~\eqref{eq LinearContinuity} and Proposition~\ref{prop Deterministic}.

	On $\Omega_\varepsilon$, $|\kappa|\leq K$ and~\eqref{eq FutureClose} holds. Thanks to the uniformity of~\eqref{eq BridgeSeed} in $\kappa$ and $\mathcal O$, we deduce from Lemma~\ref{lemma Bridge} that
	\begin{equation}\label{eq ConditionalExcitation}
	\Pb_{z,v}\left\{\|\mathcal O_T(\hat Z)\xi(\tau)\|\geq c_K\varepsilon^b\,\middle|\,\hat Z\right\}\geq c_K,\quad\text{on }\Omega_\varepsilon.
	\end{equation}

	\vspace{0.6em}
	By Lemma~\ref{lemma ConeBound}, $\|v\|\leq R^2$. Recalling that $T=t_\varepsilon-\varepsilon^a$ and $t_\varepsilon=\varepsilon^{-1/3}$, we see that
	\begin{equation*}
	\frac{c\,c_K\varepsilon^be^{2\lambda_VT}}{e^{\lambda_Vt_\varepsilon}\|v\|}\geq\frac{c\,c_K}{R^2}\varepsilon^b\exp\big(\lambda_V\varepsilon^{-1/3}-2\lambda_V\varepsilon^a\big)\rightarrow\infty\quad\text{as }\varepsilon\to0.
	\end{equation*}
	Decreasing $\nu_V$ if necessary and combining~\eqref{eq FutureGrowth}, \eqref{eq ConditionalExcitation} and~\eqref{eq Confinement}, we conclude that for any $\nu\in(0,\nu_V)$
	\begin{align}
	\Pb_{z,v}\left\{\|\xi(t_\varepsilon)\|\geq e^{\lambda_Vt_\varepsilon}\|v\|\right\}&\geq\Pb_{z,v}\left(\Omega_\varepsilon\cap\{\|\mathcal O_T(\hat Z)\xi(\tau)\|\geq c_K\varepsilon^b\}\right)\notag\\*
	&=\int_{\Omega_\varepsilon}\Pb_{z,v}\left\{\|\mathcal O_T(\hat Z)\xi(\tau)\|\geq c_K\varepsilon^b\,\middle|\,\hat Z\right\}\mathrm{d}\Pb_{z,v}\notag\\*
	&\geq c_K\Pb_{z,v}(\Omega_\varepsilon)\geq c_K/2.\label{eq FinalAmplification}
	\end{align}

	\vspace{0.6em}
	Finally, take $(z_0,\xi_0)$ as in Proposition~\ref{prop Growth}, independently of the driving Brownian motions. Conditioning on $(z_0,\xi_0)$ and using $\sqrt\nu t_\varepsilon=1$ and~\eqref{eq FinalAmplification}, we obtain
	\begin{align*}
	\Pb\left\{\|\mathcal J_1(z_0)\xi_0\|\geq e^{\lambda_V/\sqrt\nu}\|\xi_0\|\right\}&=\E\left[\Pb_{\sqrt\nu z_0,\xi_0}\left\{\|\xi(t_\varepsilon)\|\geq e^{\lambda_Vt_\varepsilon}\|\xi(0)\|\right\}\right]\\
	&\geq\frac{c_K}2\Pb\{\sqrt\nu z_0\in B_H(f_p,r)\cap\Ran Q\}\\
	&=\frac{c_K}2\widehat\mu_0(B_H(f_p,r)\cap\Ran Q)>0.
	\end{align*}
	Here we used that $\sqrt\nu z_0\sim\widehat\mu_0$ and that~\eqref{eq FinalAmplification} holds uniformly in $v\in\Sigma_V$. In particular, $z_0$ and $\xi_0$ need not be independent.

	Taking the minima of $\lambda_V$ and $c_K\widehat\mu_0(B_H(f_p,r)\cap\Ran Q)/2$ over the finitely many distinct active subspaces, we obtain constants $\lambda,p_0>0$ for which~\eqref{eq Amplification} holds whenever $0<\nu<\min_V\nu_V$. It now follows from Proposition~\ref{prop Growth} that the lower bound $\lambda p_0/(2\sqrt\nu)$ in~\eqref{eq growth} holds for all $\nu\in(0,\nu_1)$. This completes the proof.
	\end{proof}

	\section{Proof of the main results}\label{Sec 5}

	With Theorems~\ref{thm structure} and~\ref{thm growth} at hand, we are now in a position to prove Theorems~\ref{thm 1} and~\ref{thm 2}.

	\subsection{Non-uniqueness of invariant measures}\label{Sec 5.1}

	For $R=1$, the unique ergodicity is directly implied by Theorem~\ref{thm structure}. For $R>1$, we start the solution outside $E_R$ and show that the time averages of its laws cannot concentrate on $E_R$. We therefore keep track of the direction of $\mathsf Pw$ as well. When $w\in E_R$, this direction evolves according to~\eqref{eq normalized}, allowing us to apply Theorem~\ref{thm growth}.

	\begin{proof}[Proof of Theorem~\ref{thm 1}]
	Let $R=1$ and $\nu>0$. By the Fourier representation of $F$, we have
	\begin{equation*}
	F(w)=\frac1{2\pi^2}\sum_{|k|>1}\left(1-\frac1{|k|^2}\right)|\langle w,e_k\rangle|^2\geq0,\quad\{F=0\}=E_1.
	\end{equation*}
	It follows from~\eqref{eq stru1} that every invariant measure is supported on $E_1$ and hence coincides with the unique invariant measure $\mu_0$ of~\eqref{eq z}. This proves~\textup{\ref{it:unique}}.

	\vspace{0.6em}
	We now prove~\textup{\ref{it:multi}}. Let $R>1$ and fix $\nu\in(0,\nu_0)$ with $\nu_0$ as in Theorem~\ref{thm growth}. Recall the space $\mathcal H$ introduced in Section~\ref{Sec 4}. For $\mathcal Z_R=\{p\}$, the lattice in~\eqref{eq ChosenSpace} contains the forced frequencies and is closed under addition. Thus in either case $\mathcal H$ is invariant under~\eqref{eq NS}.

	For $w\in\mathcal H$, set $z=(I-\mathsf P)w$ and $r=\|\mathsf P_lw\|$. If $w\notin E_R$ and $F(w)\leq0$, then $F(\mathsf Pw)=F(w)$. By~\eqref{eq ConeBound}, one has
	\begin{equation*}
	R^4r^2\geq\|\mathsf Pw\|^2-(R^2+1)F(w)>0,\quad v=\frac{\mathsf Pw}{r}\in\Sigma\cap\mathcal H.
	\end{equation*}
	To keep track of $v$ even when $r=0$, we introduce the closed subset of $H\times H$ defined by
	\begin{equation*}
	\mathcal M=\{(w,v)\in\mathcal H\times(\Sigma\cap\mathcal H):\mathsf Pw=\|\mathsf P_lw\|v\}.
	\end{equation*}
	For any $(w,v)\in\mathcal M$, write $w=z+rv$ and set
	\begin{equation*}
	h(w,v)=h_\nu(z,v)+r\langle\mathsf P_lv,\mathsf P_lB(v,v)\rangle.
	\end{equation*}
	By Lemmas~\ref{lemma ConeBound} and~\ref{lemma FiniteProjection}, $h$ is continuous on $\mathcal M$ and satisfies
	\begin{equation}\label{eq radial}
	|h(w,v)|\leq C_R(\nu+\|z\|+r)\leq C_R(\nu+\|w\|).
	\end{equation}

	Given $(w_0,v_0)\in\mathcal M$, let $w$ solve~\eqref{eq NS} with initial value $w_0$. For $r_0=\|\mathsf P_lw_0\|>0$, we have $F(w_0)=r_0^2F(v_0)\leq0$ and hence $F(w(t))\leq0$ by~\eqref{eq shell}. As long as $r(t)>0$, set $v(t)=\mathsf Pw(t)/r(t)$. Since $w=z+rv$ and $B(z,z)=0$, one has $B(w,w)=r(B(w,v)+B(v,z))$. Projecting~\eqref{eq NS} onto $E_R^\perp$ and using $\mathsf PQ=0$, we obtain
	\begin{align*}
	\partial_t\mathsf Pw&=\nu\Delta\mathsf Pw+r\mathsf P\big(B(w,v)+B(v,z)\big),\\
	\partial_t\log r&=\langle\mathsf P_lv,\mathsf P_l(\nu\Delta v+B(w,v)+B(v,z))\rangle=h(w,v).
	\end{align*}
	Note that $\mathsf P_lw$ is continuously differentiable by Lemma~\ref{lemma FiniteProjection}. Differentiating $v=\mathsf Pw/r$, we find
	\begin{equation}\label{eq lift}
	\partial_tv=\nu\Delta v+\mathsf P\big(B(w,v)+B(v,z)\big)-h(w,v)v.
	\end{equation}
	Integrating the identity for $\partial_t\log r$ and using~\eqref{eq radial}, one has
	\begin{equation}\label{eq log radius}
	\log\frac{r(t)}{r_0}=\int_0^th(w(s),v(s))\mathrm{d}s\geq-C_R\left(\nu t+\int_0^t\|w(s)\|\mathrm{d}s\right).
	\end{equation}
	Since $w$ is continuous in $H$, this excludes a first zero of $r$ in finite time.

	If $r_0=0$, then $w_0\in E_R$ and $w=z$ solves~\eqref{eq z}. In this case $h(w,v)=h_\nu(z,v)$, so that~\eqref{eq lift} reduces to~\eqref{eq normalized}. By Lemma~\ref{lemma NormalEstimates}~\textup{\ref{it:normal}}, there is a unique solution starting from $v_0$. Since $\mathcal{C}_z$ preserves $E_R^\perp\cap\mathcal H$, it follows that $v(t)\in\Sigma\cap\mathcal H$. In either case, one can restart the solution from $(w(t),v(t))$ using the subsequent Brownian increments. Thus we obtain a Markov process $(w,v)$ on $\mathcal M$ with continuous paths.

	\vspace{0.6em}
	Let us verify the Feller property. Fix $T>0$. For $r_0>0$, it follows from~\eqref{eq log radius} that $\inf_{0\leq t\leq T}r(t)>0$, so that $v=\mathsf Pw/r\in L^2(0,T;H^1)$. For $r_0=0$, the same regularity follows from Lemma~\ref{lemma NormalEstimates}~\textup{\ref{it:normal}}. Thus we may use~\eqref{eq lift} in both cases.

	Let $(w_0^n,v_0^n)\to(w_0,v_0)$ in $\mathcal M$ and drive the solutions by the same Brownian motions. Set $u=w^n-w$ and $\psi=v^n-v$. Integrating by parts and using $\|\mathcal Ku\|_{L^4}\leq C\|u\|$, we derive
	\begin{equation*}
	\frac12\partial_t\|u\|^2+\nu\|\nabla u\|^2=\langle B(u,w),u\rangle\leq C\|u\|\|w\|_{L^4}\|\nabla u\|\leq\frac\nu2\|\nabla u\|^2+C_\nu\|w\|_{L^4}^2\|u\|^2.
	\end{equation*}
	By $w\in L^2(0,T;H^1)$ and Gronwall's inequality,  $w^n\to w$ in $C([0,T];H)$ almost surely.

	Fix such a realization and let $M=\sup_{n\in\N^+}\sup_{0\leq t\leq T}\|w^n(t)\|$. Since $|r^n-r|+\|z^n-z\|\leq2\|u\|$ and $E_R$ is finite dimensional, we infer from Lemmas~\ref{lemma ConeBound} and~\ref{lemma FiniteProjection} that
	\begin{equation*}
	\|B(v^n,z^n)-B(v,z)\|+\|h(w^n,v^n)v^n-h(w,v)v\|\leq C_{\nu,R,M}(\|u\|+\|\psi\|).
	\end{equation*}
	Subtracting the two equations~\eqref{eq lift}, testing against $\psi$ and using $\langle B(w^n,\psi),\psi\rangle=0$, we obtain
	\begin{align*}
	\frac12\partial_t\|\psi\|^2+\nu\|\nabla\psi\|^2&\leq|\langle B(u,v),\psi\rangle|+C_{\nu,R,M}(\|u\|+\|\psi\|)\|\psi\|\\
	&\leq\frac\nu2\|\nabla\psi\|^2+C_{\nu,R,M}\big(\|\psi\|^2+(1+\|v\|_{L^4}^2)\|u\|^2\big).
	\end{align*}
	Applying Gronwall's inequality again, one has
	\begin{equation*}
	\sup_{0\leq t\leq T}\|\psi(t)\|^2\leq C_{\nu,R,M,T}\left(\|v_0^n-v_0\|^2+\sup_{0\leq t\leq T}\|u(t)\|^2\int_0^T(1+\|v(s)\|_{L^4}^2)\mathrm{d}s\right)\rightarrow0,
	\end{equation*}
	which implies the Feller property by using the dominated convergence theorem.

	\vspace{0.6em}
	We then construct an invariant measure for $(w,v)$. Since $\mathcal H$ contains a Fourier mode with $0<|k|<R$, we can choose $v_0\in\Sigma\cap\mathcal H$ and take $w_0=v_0$, so that $r_0=1$. For $T\geq1$, set
	\begin{equation*}
	\widetilde\mu_T=\frac1T\int_0^T\law(w(t),v(t))\mathrm{d}t.
	\end{equation*}
	By It\^o's formula, we compute
	\begin{equation*}
	\mathrm{d}\|w\|^2+2\nu\|\nabla w\|^2\mathrm{d}t=\Tr(QQ^*)\mathrm{d}t+2\langle w,Q\mathrm{d}W\rangle.
	\end{equation*}
	Taking the inner product of~\eqref{eq lift} with $v$ and using~\eqref{eq CzEnergy}, \eqref{eq radial} and Lemma~\ref{lemma ConeBound}, one has
	\begin{equation*}
	\partial_t\|v\|^2+2\nu\|\nabla v\|^2=2\langle B(v,z),v\rangle-2h(w,v)\|v\|^2\leq C_R(\nu+\|w\|).
	\end{equation*}
	Combining these estimates with Poincar\'e's and Young's inequalities, we deduce that
	\begin{equation}\label{eq lift energy}
	\E\|w(T)\|^2+\nu\E\int_0^T\big(\|\nabla w(t)\|^2+\|\nabla v(t)\|^2\big)\mathrm{d}t\leq C(1+T),
	\end{equation}
	where $C$ is independent of $T$. In particular,
	\begin{equation*}
	\sup_{T\geq1}\int_{\mathcal M}\big(\|\nabla w\|^2+\|\nabla v\|^2\big)\mathrm{d}\widetilde\mu_T(w,v)<\infty.
	\end{equation*}
	Since $\mathcal M$ is closed in $H\times H$ and $H^1$ is compactly embedded in $H$, the family $\{\widetilde\mu_T\}_{T\geq1}$ is tight. By the Feller property and the Krylov--Bogoliubov theorem, there exists a sequence $T_n\to\infty$ along which $\widetilde\mu_{T_n}$ converges weakly to an invariant measure $\widetilde\mu$ on $\mathcal M$.

	\vspace{0.6em}
	It remains to show that $\widetilde\mu$ assigns positive mass to $\{w\notin E_R\}$. To this end, we estimate the mean logarithmic growth of $r$. By~\eqref{eq radial} and~\eqref{eq lift energy},
	\begin{equation*}
	\sup_{T\geq1}\int_{\mathcal M}|h(w,v)|^2\mathrm{d}\widetilde\mu_T(w,v)\leq C_R\sup_{T\geq1}\int_{\mathcal M}(\nu^2+\|w\|^2)\mathrm{d}\widetilde\mu_T(w,v)<\infty.
	\end{equation*}
	This implies that $h$ is uniformly integrable with respect to $\{\widetilde\mu_T\}_{T\geq1}$. Since $r_0=1$ and $r(T)\leq\|w(T)\|$, it follows from~\eqref{eq log radius}, Jensen's inequality and~\eqref{eq lift energy} that
	\begin{align*}
	\int_{\mathcal M}h(w,v)\mathrm{d}\widetilde\mu_T(w,v)&=\frac1T\E\int_0^Th(w(t),v(t))\mathrm{d}t=\frac1T\E\log r(T)\\*
	&\leq\frac1{2T}\log\E\|w(T)\|^2\leq\frac{\log(C(1+T))}{2T}.
	\end{align*}
	By the continuity of $h$ and the above uniform integrability, we can pass to the limit to obtain
	\begin{equation}\label{eq mean radial}
	\int_{\mathcal M}h(w,v)\mathrm{d}\widetilde\mu(w,v)=\lim_{n\to\infty}\int_{\mathcal M}h(w,v)\mathrm{d}\widetilde\mu_{T_n}(w,v)\leq0.
	\end{equation}

	Suppose that $\widetilde\mu(w\in E_R)=1$. Then $\widetilde\mu$ is invariant for~\eqref{eq z}, \eqref{eq normalized} on $(E_R\cap\mathcal H)\times(\Sigma\cap\mathcal H)$. By Theorem~\ref{thm growth}, we would have
	\begin{equation*}
	\int_{\mathcal M}h(w,v)\mathrm{d}\widetilde\mu(w,v)=\int h_\nu(z,v)\mathrm{d}\widetilde\mu(z,v)\geq\frac c{\sqrt\nu}>0,
	\end{equation*}
	which contradicts~\eqref{eq mean radial}. Hence the first marginal $\mu$ of $\widetilde\mu$ is an invariant measure for~\eqref{eq NS} satisfying $\mu(H\setminus E_R)>0$. By the ergodic decomposition theorem~\cite{WH-11}, there exists an ergodic measure $\mu_-$ with $\mu_-(H\setminus E_R)>0$. Applying Theorem~\ref{thm structure}, we conclude that $\mu_0$ is ergodic and $\mu_-(H\setminus E_R)=\mu_-(F<0)=1$. This completes the proof of Theorem~\ref{thm 1}.
	\end{proof}

	\vspace{0.6em}
	When a single real Fourier mode is forced, we can vary the center of symmetry of the initial value $v_0$ in the above proof to obtain distinct ergodic invariant measures.

	\begin{proof}[Proof of Corollary~\ref{cor single}]
	Let $\mathcal Z_R=\{p\}$ and take $q$ and $\mathcal H$ as in~\eqref{eq ChosenSpace}. Fix $\nu\in(0,\nu_0)$ with $\nu_0$ as in Theorem~\ref{thm growth}. We choose $a\in\R^2$ such that $p\cdot a=\pi/2$ if $b_p\ne0$ and $p\cdot a=0$ if $b_{-p}\ne0$. For $s\in[0,\pi/R^2)$, set
	\begin{equation*}
	a_s=a+sp^\perp,\quad S_sw(x)=w(2a_s-x),\quad D_s=\{w\in\mathcal H:S_sw=w\},
	\end{equation*}
	where $p^\perp=(-p_2,p_1)$. By the choice of $a$, the forced mode is fixed by $S_s$. Moreover,
	\begin{equation*}
	\mathcal KS_sw=-S_s\mathcal Kw,\quad\nabla S_sw=-S_s\nabla w,\quad\Delta S_sw=S_s\Delta w.
	\end{equation*}
	It follows that $S_sw$ solves~\eqref{eq NS} with the same noise and initial value $S_sw_0$. By uniqueness and the invariance of $\mathcal H$, the closed subspace $D_s$ is invariant.

	For each $s$, we take
	\begin{equation*}
	w_0=v_0=\frac{\cos(q\cdot(x-a_s))}{\|\cos(q\cdot x)\|}\in\Sigma\cap D_s,
	\end{equation*}
	where we used $|q|=1<R$. As in the proof of Theorem~\ref{thm 1}\ref{it:multi}, the first marginal $\mu$ of any weak limit of $\widetilde\mu_T$ satisfies $\mu(H\setminus E_R)>0$. Since $w(t)\in D_s$ for all $t\geq0$, we also have $\mu(D_s)=1$. Hence almost every ergodic component of $\mu$ is supported on $D_s$. Invoking Theorem~\ref{thm structure}, we may therefore choose an ergodic invariant measure $\mu_{-,s}$ such that
	\begin{equation*}
	\mu_{-,s}(D_s\cap\{F<0\})=1.
	\end{equation*}

	Let $s,t\in[0,\pi/R^2)$ with $s\ne t$. If $w\in D_s\cap D_t$, we find by composing the two symmetries that $w(x+2(s-t)p^\perp)=w(x)$. Thus for each frequency $k$ of $w$, one has $(s-t)k\cdot p^\perp\in\pi\Z$. On the other hand, for $k=mp+nq$ with $m,n\in\Z$ and $0<|k|<R$, we have $n\ne0$. Since $q$ is not parallel to $p$,
	\begin{equation*}
	0<|(s-t)k\cdot p^\perp|\leq|s-t||k|R<\pi.
	\end{equation*}
	It follows from~\eqref{eq ChosenSpace} that $\mathsf P_lw=0$ and hence $F(w)\geq0$. Thus the sets $D_s\cap\{F<0\}$ are pairwise disjoint, and hence the measures $\mu_{-,s}$ are distinct. This completes the proof.
	\end{proof}

	\subsection{The maximal transverse Lyapunov exponent}\label{Sec 5.2}

	We finally apply Theorem~\ref{thm growth} to the linearized equation~\eqref{eq J}. The growth of the operator norm dominates that of any initial direction. Choosing $(z_0,v_0)$ according to an invariant measure of~\eqref{eq z}, \eqref{eq normalized} allows us to compute the mean logarithmic growth along $v_0$ by~\eqref{eq rate}.

	\begin{proof}[Proof of Theorem~\ref{thm 2}]
	Let $R>1$ and $\nu>0$. Denote by $\Pb_{\mu_0}$ the law of the stationary solution $z$ of~\eqref{eq z} on $C(\R;E_R)$ and by $\vartheta_t$ the time shift. Since $z$ is a centered Gaussian process with covariance $e^{-\nu R^2|t|}QQ^*/(2\nu R^2)$ at lag $t$, the shift $\vartheta_1$ is mixing and hence ergodic.

	For $0\leq s\leq t$, we first show that the solution operator $\mathcal J_{t,s}$ of~\eqref{eq J} satisfies
	\begin{equation}\label{eq J bounds}
	-\nu R^2(t-s)\leq\log\|\mathcal J_{t,s}\|_{\mathscr L(E_R^\perp)}\leq C_R\int_s^t\|z(u)\|\mathrm{d}u.
	\end{equation}
	The upper bound follows from~\eqref{eq LinearSobolev} with $m=0$. For the lower bound, take $f=e_{(1,0)}\in E_R^\perp$. Recall that $-F(g)\leq(R^2-1)\|g\|^2$ for all $g\in H$, with equality for $g=f$. Integrating~\eqref{eq balance}, we obtain
	\begin{equation*}
	(R^2-1)\|\mathcal J_{t,s}f\|^2\geq-F(\mathcal J_{t,s}f)\geq-e^{-2\nu R^2(t-s)}F(f)=e^{-2\nu R^2(t-s)}(R^2-1)\|f\|^2,
	\end{equation*}
	which proves~\eqref{eq J bounds}.

	For $n\in\N^+$, set $a_n=\log\|\mathcal J_{n,0}\|_{\mathscr L(E_R^\perp)}$. By Lemma~\ref{lemma NormalEstimates}~\textup{\ref{it:Feller}}, the map $z\mapsto\mathcal J_{n,0}f$ is continuous for each $f\in E_R^\perp$. Taking the supremum over a countable dense subset of the unit sphere of $E_R^\perp$, we see that $a_n$ is measurable. By uniqueness in Lemma~\ref{lemma NormalEstimates}~\textup{\ref{it:linear}},
	\begin{equation*}
	\mathcal J_{n+m,0}(z)=\mathcal J_{m,0}(\vartheta_nz)\mathcal J_{n,0}(z),\quad a_{n+m}\leq a_n+a_m\circ\vartheta_n,\quad n,m\in\N^+.
	\end{equation*}
	In view of~\eqref{eq J bounds}, $a_n+\nu R^2n$ is nonnegative and integrable. Hence, by Kingman's subadditive ergodic theorem~\cite{K-73}, there exists a deterministic constant $\lambda_\nu\in\R$ such that
	\begin{equation}\label{eq kingman}
	\lim_{n\to\infty}\frac{a_n}n=\lambda_\nu\quad\Pb_{\mu_0}\text{-almost surely},\quad\lambda_\nu=\lim_{n\to\infty}\frac{\E_{\mu_0}a_n}n=\inf_{n\in\N^+}\frac{\E_{\mu_0}a_n}n.
	\end{equation}

	\vspace{0.6em}
	To pass to continuous time, set $M_n=C_R\int_n^{n+1}\|z(s)\|\mathrm{d}s$ for $n\in\N$. For $\delta>0$, by stationarity,
	\begin{equation*}
	\sum_{n\in\N^+}\Pb_{\mu_0}(M_n>\delta n)=\sum_{n\in\N^+}\Pb_{\mu_0}(M_0>\delta n)\leq\frac1\delta\E_{\mu_0}M_0<\infty.
	\end{equation*}
	Hence $M_n/n\to0$ almost surely by the Borel--Cantelli lemma. For $n\leq t\leq n+1$, by the cocycle property and~\eqref{eq J bounds}, one has
	\begin{equation*}
	a_{n+1}-M_n\leq a_{n+1}-\log\|\mathcal J_{n+1,t}\|\leq\log\|\mathcal J_{t,0}\|\leq a_n+\log\|\mathcal J_{t,n}\|\leq a_n+M_n.
	\end{equation*}
	Dividing by $t$ and using~\eqref{eq kingman}, we conclude that $t^{-1}\log\|\mathcal J_{t,0}\|\to\lambda_\nu$ almost surely under $\Pb_{\mu_0}$. Since $z(0)$ is independent of the future Brownian increments, we may condition on $z(0)$ to obtain the asserted limit for $\mu_0$-almost every $z_0$, $\Pb$-almost surely.

	\vspace{0.6em}
	By~\eqref{eq J bounds}, \eqref{eq kingman} and stationarity, one has
	\begin{equation*}
	\lambda_\nu\leq\E_{\mu_0}a_1\leq C_R\int_{E_R}\|z\|\mathrm{d}\mu_0(z)\leq C_R\left(\frac{\Tr(QQ^*)}{2\nu R^2}\right)^{1/2}=\frac C{\sqrt\nu},
	\end{equation*}
	where we used the covariance of $\mu_0$ in the last inequality.

	It remains to estimate $\lambda_\nu$ from below. For $\nu\in(0,\nu_0)$, take $(z_0,v_0)$ with an invariant law $\overline\mu$ given by Theorem~\ref{thm growth}, independently of the driving Brownian motions. Then $(z,v)$ is stationary. Since~\eqref{eq z} is autonomous with unique invariant measure $\mu_0$ and $a_n$ depends only on $z$, we have $\E_{\overline\mu}a_n=\E_{\mu_0}a_n$.

	Setting $\xi(t)=\mathcal J_{t,0}v_0$, we deduce from Lemma~\ref{lemma NormalEstimates}~\textup{\ref{it:normal}} and~\eqref{eq rate} that
	\begin{equation*}
	\log\frac{\|\mathcal J_{n,0}v_0\|}{\|v_0\|}=\log\|\mathsf P_l\xi(n)\|+\log\frac{\|v(n)\|}{\|v_0\|}=\int_0^nh_\nu(z(s),v(s))\mathrm{d}s+\log\frac{\|v(n)\|}{\|v_0\|}.
	\end{equation*}
	By Lemma~\ref{lemma ConeBound}, $1\leq\|v(t)\|\leq R^2$. By stationarity, the last logarithm therefore has zero expectation. Combining this with~\eqref{eq growth} and the bound on $|h_\nu|$ in Lemma~\ref{lemma NormalEstimates}~\textup{\ref{it:normal}}, we derive
	\begin{align*}
	\frac{\E_{\mu_0}a_n}n&=\frac{\E_{\overline\mu}a_n}n\geq\frac1n\E_{\overline\mu}\log\frac{\|\mathcal J_{n,0}v_0\|}{\|v_0\|}=\frac1n\E_{\overline\mu}\int_0^nh_\nu(z(s),v(s))\mathrm{d}s=\int h_\nu(z,v)\mathrm{d}\overline\mu(z,v)\geq\frac c{\sqrt\nu}.
	\end{align*}
	Taking the infimum over $n\in\N^+$ and using~\eqref{eq kingman}, we conclude that $\lambda_\nu\geq c/\sqrt\nu$. This completes the proof of Theorem~\ref{thm 2}.
	\end{proof}

	\addtocontents{toc}{\protect\setcounter{tocdepth}{1}}
	\section*{Appendix}
	\stepcounter{section}

	\numberwithin{equation}{subsection}
	\numberwithin{theorem}{subsection}
	\setcounter{equation}{0}
	\setcounter{theorem}{0}
	\renewcommand\thesubsection{\Alph{subsection}}

	\subsection{The linearized Euler equation on invariant Fourier subspaces}\label{App Euler}
	In this appendix, we establish the properties of the solution group of~\eqref{eq Euler} used in Section~\ref{Sec 3}. We also prove a Sobolev estimate needed in the proof of Lemma~\ref{lemma NormalEstimates}. Recall that $\mathcal{L}=I-R^2(-\Delta)^{-1}$ and $F(v)=\langle\mathcal{L}v,v\rangle$.

	\begin{lemma}\label{lemma Euler}
	Let $z\in E_R$ and let $\Lambda$ be a symmetric subset of $\{k\in\Z^2:|k|\notin\{0,R\}\}$. Set $V=\overline{\operatorname{span}\{e_k:k\in\Lambda\}}^{\,H}$ and assume that $\mathcal C_z(V\cap C^\infty)\subset V$, where $\mathcal C_z$ is given by~\eqref{eq Euler}. Then the following hold.
	\begin{enumerate}[label=(\arabic*),font=\upshape]
	\item\label{it:group} The closure of $\mathcal{C}_z$ on $V\cap C^\infty$, still denoted by $\mathcal{C}_z$, generates a strongly continuous group on $V$ satisfying
	\begin{equation*}
	e^{t\mathcal{C}_z}(V\cap C^\infty)=V\cap C^\infty,\quad t\in\R.
	\end{equation*}

	\item\label{it:adjoint} The quadratic form $F$ is conserved along solutions of~\eqref{eq Euler}, i.e.,
	\begin{equation}\label{eq EulerConservation}
	F(e^{t\mathcal{C}_z}v)=F(v),\quad v\in V,\;t\in\R.
	\end{equation}
	Moreover, the adjoint of $\mathcal{C}_z$ in $V$ satisfies
	\begin{equation}\label{eq EulerAdjoint}
	\mathcal{C}_z^*=-\mathcal{L}\mathcal{C}_z\mathcal{L}^{-1},\quad D(\mathcal{C}_z^*)=\mathcal{L}D(\mathcal{C}_z).
	\end{equation}

	\item\label{it:Sobolev} For any $m\in\N$, there exists a constant $C_{R,m}>0$ such that for any $v\in V\cap C^\infty$ and $\mathcal{C}\in\{\mathcal{C}_z,\mathcal{C}_z^*\}$,
	\begin{equation}\label{eq ShellEnergy}
	2\big|\operatorname{Re}\langle(-\Delta)^{m/2}v,(-\Delta)^{m/2}\mathcal{C}v\rangle\big|\leq C_{R,m}\|z\|\|v\|_{H^m}^2.
	\end{equation}
	\end{enumerate}
	\end{lemma}

	\begin{proof}
	To construct the solution group, we first prove~\eqref{eq ShellEnergy} for $\mathcal{C}=\mathcal{C}_z$. Fix $m\in\N$ and write $\|v\|_{H^m}=\|(-\Delta)^{m/2}v\|=\|\nabla^mv\|$, where $\nabla^mv$ denotes the tensor of all ordered derivatives of order $m$ and $\nabla^0v=v$. Let $b=\mathcal Kz$. Since $E_R$ is finite dimensional, $\|b\|_{W^{m,\infty}}\leq C_{R,m}\|z\|$. By~\eqref{eq Euler},
	\begin{equation*}
	\mathcal{C}_zv=-\mathsf P(b\cdot\nabla v)+R^2\mathsf P(b\cdot\nabla(-\Delta)^{-1}v).
	\end{equation*}
	For $v\in V\cap C^\infty$, note that $\mathsf Pv=v$. Since $\mathsf P$ commutes with derivatives and $\dvg b=0$, we obtain by integration by parts
	\begin{align}
	\big|\operatorname{Re}\langle\nabla^mv,\nabla^m\mathsf P(b\cdot\nabla v)\rangle\big|&\leq\|\nabla^mv\|\|\nabla^m(b\cdot\nabla v)-b\cdot\nabla(\nabla^mv)\|\notag\\
	&\leq C_m\|v\|_{H^m}\sum_{j=1}^m\|\nabla^jb\|_{L^\infty}\|\nabla^{m+1-j}v\|\leq C_{R,m}\|z\|\|v\|_{H^m}^2.\label{eq EulerTransport}
	\end{align}
	Here the sum vanishes for $m=0$. For the second term, one has
	\begin{equation*}
	\|\mathsf P(b\cdot\nabla(-\Delta)^{-1}v)\|_{H^m}\leq C_m\|b\|_{W^{m,\infty}}\|\nabla(-\Delta)^{-1}v\|_{H^m}\leq C_{R,m}\|z\|\|v\|_{H^m}.
	\end{equation*}
	Together with~\eqref{eq EulerTransport}, this proves~\eqref{eq ShellEnergy} for $\mathcal{C}=\mathcal{C}_z$.

	\vspace{0.6em}
	We now prove~\textup{\ref{it:group}}. Denote by $\mathsf P_{\leq N}$ the orthogonal projection onto the modes $0<|k|\leq N$ with $|k|\ne R$. For $v\in V\cap C^\infty$, consider the Galerkin approximations
	\begin{equation*}
	\partial_tu_N=\mathsf P_{\leq N}\mathcal{C}_zu_N,\quad u_N(0)=\mathsf P_{\leq N}v.
	\end{equation*}
	By the invariance assumption, $u_N(t)\in\mathsf P_{\leq N}V$ for all $t\in\R$. Since $\mathsf P_{\leq N}$ commutes with $-\Delta$, it follows from~\eqref{eq ShellEnergy} that
	\begin{equation*}
	\big|\partial_t\|u_N\|_{H^m}^2\big|=2\big|\operatorname{Re}\langle\nabla^mu_N,\nabla^m\mathcal{C}_zu_N\rangle\big|\leq C_{R,m}\|z\|\|u_N\|_{H^m}^2.
	\end{equation*}
	Applying Gronwall's inequality in both time directions, we obtain
	\begin{equation}\label{eq EulerGalerkin}
	\sup_{|t|\leq a}\|u_N(t)\|_{H^m}\leq e^{C_{R,m}a\|z\|}\|v\|_{H^m},\quad a>0,\;m\in\N.
	\end{equation}

	To prove convergence in $H^m$, we use~\eqref{eq EulerGalerkin} at order $m+2$. Indeed, since $\mathcal{C}_zu_N\in E_R^\perp$,
	\begin{equation}\label{eq EulerResidual}
	\|(\partial_t-\mathcal{C}_z)u_N\|_{H^m}=\|(I-\mathsf P_{\leq N})\mathcal{C}_zu_N\|_{H^m}\leq N^{-1}\|\mathcal{C}_zu_N\|_{H^{m+1}}\leq C_{R,m}N^{-1}\|z\|\|u_N\|_{H^{m+2}}.
	\end{equation}
	Set $\psi=u_N-u_M$. Combining~\eqref{eq ShellEnergy}, \eqref{eq EulerGalerkin} and~\eqref{eq EulerResidual}, we deduce that for $|t|\leq a$,
	\begin{align*}
	\frac12\big|\partial_t\|\psi\|_{H^m}^2\big|&\leq C_{R,m}\|z\|\|\psi\|_{H^m}^2+\|\psi\|_{H^m}\big(\|(\partial_t-\mathcal{C}_z)u_N\|_{H^m}+\|(\partial_t-\mathcal{C}_z)u_M\|_{H^m}\big)\\
	&\leq C_{R,m,z,a}\big(\|\psi\|_{H^m}^2+(N^{-1}+M^{-1})^2\|v\|_{H^{m+2}}^2\big).
	\end{align*}
	Since $\|\psi(0)\|_{H^m}=\|(\mathsf P_{\leq N}-\mathsf P_{\leq M})v\|_{H^m}\leq(N^{-1}+M^{-1})\|v\|_{H^{m+1}}$, it follows from Gronwall's inequality that
	\begin{equation*}
	\sup_{|t|\leq a}\|u_N(t)-u_M(t)\|_{H^m}\leq C_{R,m,z,a}(N^{-1}+M^{-1})\|v\|_{H^{m+2}}.
	\end{equation*}
	Thus $u_N$ converges to some $U_tv$ in $C([-a,a];H^m)$ for every $m\in\N$. By~\eqref{eq EulerGalerkin} and~\eqref{eq EulerResidual}, the remainder tends to zero in $H^m$. Using the convergence in $H^{m+1}$, we conclude that
	\begin{equation*}
	\partial_tU_tv=\mathcal{C}_zU_tv,\quad U_0v=v.
	\end{equation*}
	By~\eqref{eq ShellEnergy} with $m=0$, smooth solutions are unique. This implies that $U_{t+s}=U_tU_s$ on $V\cap C^\infty$. Letting $N\to\infty$ in~\eqref{eq EulerGalerkin} with $m=0$, one has $\|U_tv\|\leq e^{C_R|t|\|z\|}\|v\|$. By density, $U_t$ extends to a strongly continuous group on $V$. Since both $U_t$ and $U_{-t}$ preserve smoothness, $U_t(V\cap C^\infty)=V\cap C^\infty$.

	\vspace{0.6em}
	Let $\mathcal G$ be the generator of this group. Since $\mathcal Gv=\mathcal{C}_zv$ for $v\in V\cap C^\infty$, it remains to show that $V\cap C^\infty$ is a core for $\mathcal G$. For $v\in D(\mathcal G)$ and $h>0$, we apply~\eqref{eq Euler} to derive
	\begin{equation*}
	v_{N,h}:=\frac1h\int_0^hU_t\mathsf P_{\leq N}v\mathrm{d}t\in V\cap C^\infty,\quad\mathcal{C}_zv_{N,h}=\frac{U_h\mathsf P_{\leq N}v-\mathsf P_{\leq N}v}{h}.
	\end{equation*}
	Letting first $N\to\infty$ and then $h\to0$, we obtain
	\begin{equation*}
	\lim_{h\to0}\lim_{N\to\infty}(v_{N,h},\mathcal{C}_zv_{N,h})=\lim_{h\to0}\left(\frac1h\int_0^hU_tv\mathrm{d}t,\frac{U_hv-v}{h}\right)=(v,\mathcal Gv)\quad\text{in }V\times V.
	\end{equation*}
	This proves that $\mathcal G$ is the closure of $\mathcal{C}_z$ on $V\cap C^\infty$.

	\vspace{0.6em}
	We next prove~\textup{\ref{it:adjoint}}. For $v\in V\cap C^\infty$, set $u=U_tv$. Using $\mathsf P\mathcal{L}u=\mathcal{L}u$ and $\dvg b=0$, we compute
	\begin{equation*}
	\partial_tF(u)=2\operatorname{Re}\langle\mathcal{L}u,\mathcal{C}_zu\rangle=-\int_{\T^2}b\cdot\nabla|\mathcal{L}u|^2\mathrm{d}x=0.
	\end{equation*}
	By density,~\eqref{eq EulerConservation} holds for all $v\in V$. Since $R^2$ is an integer, the symbol of $\mathcal{L}$ satisfies
	\begin{equation*}
	\left|1-\frac{R^2}{|k|^2}\right|\geq\frac1{R^2+1},\quad k\in\Z^2,\;|k|\notin\{0,R\}.
	\end{equation*}
	It follows that $\mathcal{L}$ is boundedly invertible on $V$. Polarizing~\eqref{eq EulerConservation} and using $U_t^{-1}=U_{-t}$, we derive
	\begin{equation*}
	U_t^*\mathcal{L}U_t=\mathcal{L},\quad U_t^*=\mathcal{L}U_{-t}\mathcal{L}^{-1}.
	\end{equation*}
	Comparing the generators in the second identity, we deduce~\eqref{eq EulerAdjoint}.

	It remains to prove~\eqref{eq ShellEnergy} for $\mathcal{C}=\mathcal{C}_z^*$. Since $\mathcal{L}^{-1}$ preserves $V\cap C^\infty$, it follows from~\eqref{eq Euler} and~\eqref{eq EulerAdjoint} that for any $v\in V\cap C^\infty$,
	\begin{equation*}
	\mathcal{C}_z^*v=\mathsf P(b\cdot\nabla v)-R^2(-\Delta)^{-1}\mathsf P(b\cdot\nabla v).
	\end{equation*}
	As $b\cdot\nabla v=\dvg(bv)$, we have for every $m\in\N$,
	\begin{equation*}
	\|(-\Delta)^{-1}\mathsf P(b\cdot\nabla v)\|_{H^m}=\|(-\Delta)^{-1}\mathsf P\dvg(bv)\|_{H^m}\leq\|\nabla^m(bv)\|\leq C_{R,m}\|z\|\|v\|_{H^m}.
	\end{equation*}
	Combining this with~\eqref{eq EulerTransport}, we deduce~\eqref{eq ShellEnergy} for $\mathcal{C}=\mathcal{C}_z^*$, completing the proof.
	\end{proof}

	\subsection{A priori estimates for the linearized system}\label{App estimates}
	In this appendix, we prove Lemma~\ref{lemma NormalEstimates}. We first provide two elementary estimates. Recall that $F$ and $G$ are given in Section~\ref{Sec 2} and $\mathsf P_l$ denotes the orthogonal projection onto the modes $0<|k|<R$.

	\begin{lemma}\label{lemma ConeBound}
	Let $R>1$. Then for any $v\in E_R^\perp$,
	\begin{equation}\label{eq ConeBound}
	F(v)\geq\frac{\|v\|^2-R^4\|\mathsf P_lv\|^2}{R^2+1},\quad G(v)\geq\frac{\|v\|^2}{R^2+1}.
	\end{equation}
	In particular, if $v\in\Sigma$, then $1\leq\|v\|\leq R^2$ and $0\leq-F(v)\leq R^2-1$.
	\end{lemma}

	\begin{proof}
	For $|k|^2\notin\{0,R^2\}$, note that $||k|^2-R^2|\geq1$ since $R^2$ is an integer. Hence $|k|^2\leq R^2+||k|^2-R^2|\leq(R^2+1)(|k|^2-R^2)^2$. Using $v\in E_R^\perp$ and splitting the sum for $F$ into low and high modes, we calculate
	\begin{align*}
	F(v)&=\frac1{2\pi^2}\sum_{k\ne0}\left(1-\frac{R^2}{|k|^2}\right)|\langle v,e_k\rangle|^2\geq(1-R^2)\|\mathsf P_lv\|^2+\frac{\|v\|^2-\|\mathsf P_lv\|^2}{R^2+1}=\frac{\|v\|^2-R^4\|\mathsf P_lv\|^2}{R^2+1},\\
	G(v)&=\frac1{2\pi^2}\sum_{k\ne0}\frac{(|k|^2-R^2)^2}{|k|^2}|\langle v,e_k\rangle|^2\geq\frac{\|v\|^2}{R^2+1}.
	\end{align*}
	For $v\in\Sigma$, one has $\|\mathsf P_lv\|=1$ and $F(v)\leq0$. The assertion now follows from~\eqref{eq ConeBound}, since
	\begin{equation*}
	1=\|\mathsf P_lv\|^2\leq\|v\|^2\leq R^4,\quad0\leq-F(v)\leq\frac{R^4-\|v\|^2}{R^2+1}\leq R^2-1.\qedhere
	\end{equation*}
	\end{proof}

	\begin{lemma}\label{lemma FiniteProjection}
	Let $\Lambda\subset\Z^2\setminus\{0\}$ be finite and let $\mathsf P_\Lambda$ be the orthogonal projection onto $\operatorname{span}\{e_k:k\in\Lambda\}$. Then there exists a constant $C_\Lambda>0$ such that for any $f,g\in H$,
	\begin{equation}\label{eq FiniteProjection}
	\|\mathsf P_\Lambda B(f,g)\|\leq C_\Lambda\|f\|\|g\|.
	\end{equation}
	\end{lemma}
	\begin{proof}
	Since $\dvg\mathcal Kf=0$ and $\mathsf P_\Lambda$ has finite rank, we obtain by integration by parts
	\begin{equation*}
	\|\mathsf P_\Lambda B(f,g)\|=\sup_{\|u\|=1}|\langle g,\mathcal Kf\cdot\nabla\mathsf P_\Lambda u\rangle|\leq\|g\|\|\mathcal Kf\|\sup_{\|u\|=1}\|\nabla\mathsf P_\Lambda u\|_{L^\infty}\leq C_\Lambda\|f\|\|g\|.\qedhere
	\end{equation*}
	\end{proof}

	\vspace{0.6em}

	Applying the above estimates, we now establish Lemma~\ref{lemma NormalEstimates}.

	\begin{proof}[Proof of Lemma~\ref{lemma NormalEstimates}]
	Fix $R>1$, $\nu,T>0$ and $z\in C([0,T];E_R)$. To prove~\textup{\ref{it:linear}}, note that $\langle B(z,u),u\rangle=0$ for any $u\in H^1\cap E_R^\perp$. Thus
	\begin{equation}\label{eq CzEnergy}
	|\langle\mathcal{C}_zu,u\rangle|=|\langle B(u,z),u\rangle|\leq\|\nabla z\|_{L^\infty}\|\mathcal Ku\|\|u\|\leq C_R\|z\|\|u\|^2.
	\end{equation}
	Let $\mathsf P_{\leq N}$ be the orthogonal projection onto the modes $0<|k|\leq N$ with $|k|\ne R$. For $m\in\N$ and $\xi_0\in H^m\cap E_R^\perp$, consider the Galerkin approximations
	\begin{equation*}
	\partial_t\xi^N=\nu\Delta\xi^N+\mathsf P_{\leq N}\mathcal{C}_z\xi^N,\quad\xi^N(0)=\mathsf P_{\leq N}\xi_0.
	\end{equation*}
	Using~\eqref{eq CzEnergy} for $m=0$ and~\eqref{eq ShellEnergy} for $m\in\N^+$, we obtain
	\begin{equation*}
	\partial_t\|\xi^N\|_{H^m}^2+2\nu\|\xi^N\|_{H^{m+1}}^2=2\operatorname{Re}\langle(-\Delta)^{m/2}\xi^N,(-\Delta)^{m/2}\mathcal{C}_z\xi^N\rangle\leq C_{R,m}\|z\|\|\xi^N\|_{H^m}^2.
	\end{equation*}
	Here $\|u\|_{H^m}=\|(-\Delta)^{m/2}u\|$. By Gronwall's inequality and~\eqref{eq Bz}, one has
	\begin{align*}
	\|\xi^N(t)\|_{H^m}^2+2\nu\int_0^t\|\xi^N(s)\|_{H^{m+1}}^2\mathrm{d}s&\leq\exp\left(C_{R,m}\int_0^t\|z(s)\|\mathrm{d}s\right)\|\xi_0\|_{H^m}^2,\\
	\|\partial_t\xi^N\|_{H^{m-1}}&\leq\nu\|\xi^N\|_{H^{m+1}}+C_{R,m}\|z\|\|\xi^N\|_{H^m}.
	\end{align*}
	Thus, up to a subsequence,
	\begin{equation*}
	\xi^N\rightharpoonup\xi\quad\text{in }L^2(0,T;H^{m+1})\cap H^1(0,T;H^{m-1})\hookrightarrow C([0,T];H^m).
	\end{equation*}
	Testing against trigonometric polynomials and passing to the limit, we see that $\xi$ solves~\eqref{eq J} with initial value $\xi_0$. Applying the energy identity in $H^m$ and using~\eqref{eq CzEnergy} and~\eqref{eq ShellEnergy} by density, we deduce~\eqref{eq LinearSobolev}.

	For any solution $\xi\in C([0,T];E_R^\perp)$, one has $\mathcal{C}_z\xi\in L^2(0,T;H^{-1})$ by~\eqref{eq Bz}. Thus $\xi\in L^2(0,T;H^1)$ by the energy estimate for the heat equation. For uniqueness, apply~\eqref{eq LinearSobolev} with $m=0$ to the difference of two solutions. The same argument applies on any Fourier subspace invariant under $\mathcal{C}_{z(t)}$ for all $t\in[0,T]$.

	To prove~\eqref{eq balance}, recall that $F(\xi)=\langle\mathcal{L}\xi,\xi\rangle$ and $\mathsf P\mathcal{L}\xi=\mathcal{L}\xi$. By~\eqref{eq Bz} and integration by parts, $\langle\mathcal{C}_z\xi,\mathcal{L}\xi\rangle=-\frac12\int_{\T^2}\mathcal Kz\cdot\nabla|\mathcal{L}\xi|^2\mathrm{d}x=0$. Testing~\eqref{eq J} against $\mathcal{L}\xi$, we calculate that
	\begin{equation*}
	-\partial_tF(\xi)=2\nu\langle-\Delta\xi,\mathcal{L}\xi\rangle_{H^{-1},H^1}=2\nu(\|\nabla\xi\|^2-R^2\|\xi\|^2)=2\nu G(\xi)+2\nu R^2F(\xi).
	\end{equation*}

	\vspace{0.6em}
	We next prove~\textup{\ref{it:normal}}. Let $\xi_0=v_0\in\Sigma$. Integrating~\eqref{eq balance} and using~\eqref{eq ConeBound} and $F(v_0)\leq0$, we obtain for any $t\in(0,T]$,
	\begin{align*}
	-F(\xi(t))&=-e^{-2\nu R^2t}F(v_0)+2\nu\int_0^te^{-2\nu R^2(t-s)}G(\xi(s))\mathrm{d}s\\*
	&\geq\frac{2\nu}{R^2+1}\int_0^te^{-2\nu R^2(t-s)}\|\xi(s)\|^2\mathrm{d}s>0,
	\end{align*}
	where the strict inequality is due to the continuity of $\xi$ and $\|v_0\|\geq1$. Applying~\eqref{eq ConeBound}, one has
	\begin{equation*}
	R^4\|\mathsf P_l\xi(t)\|^2\geq\|\xi(t)\|^2-(R^2+1)F(\xi(t))>0.
	\end{equation*}
	Since $\|\mathsf P_lv_0\|=1$, it follows by continuity that $\inf_{0\leq t\leq T}\|\mathsf P_l\xi(t)\|>0$. Thus $v=\xi/\|\mathsf P_l\xi\|$ is well defined and belongs to $C([0,T];\Sigma)$.

	By~\eqref{eq FiniteProjection} and $\mathsf P_l\mathsf P=\mathsf P_l$, the map $(z,u)\mapsto\mathsf P_l\mathcal{C}_zu$ is continuous from $E_R\times H$ to $H$. Hence $\mathsf P_l\xi$ is continuously differentiable and
	\begin{equation*}
	\partial_t\log\|\mathsf P_l\xi\|=\frac{\langle\mathsf P_l\xi,\mathsf P_l(\nu\Delta+\mathcal{C}_z)\xi\rangle}{\|\mathsf P_l\xi\|^2}=-\nu\|\nabla\mathsf P_lv\|^2+\langle\mathsf P_lv,\mathsf P_l\mathcal{C}_zv\rangle=h_\nu(z,v).
	\end{equation*}
	Differentiating $v=\xi/\|\mathsf P_l\xi\|$, we recover~\eqref{eq normalized}. Conversely, let $\widetilde v\in C([0,T];\Sigma)$ solve~\eqref{eq normalized} with initial value $v_0$. Using an integrating factor to remove $-h_\nu(z,\widetilde v)\widetilde v$ and uniqueness in~\textup{\ref{it:linear}}, one has
	\begin{equation*}
	\exp\left(\int_0^th_\nu(z(s),\widetilde v(s))\mathrm{d}s\right)\widetilde v(t)=\xi(t)=\|\mathsf P_l\xi(t)\|v(t).
	\end{equation*}
	Applying $\mathsf P_l$ and taking norms, we see that the exponential factor equals $\|\mathsf P_l\xi(t)\|$ since $\|\mathsf P_l\widetilde v(t)\|=1$. This implies that $\widetilde v=v$.

	To estimate $h_\nu$, we invoke~\eqref{eq FiniteProjection} and Lemma~\ref{lemma ConeBound} to obtain
	\begin{equation}\label{eq hBound}
	|h_\nu(z,v)|\leq\nu R^2+\|\mathsf P_lB(z,v)\|+\|\mathsf P_lB(v,z)\|\leq\nu R^2+C_R\|z\|\|v\|\leq C_R(\nu+\|z\|).
	\end{equation}
	Integrating the identity for $\partial_t\log\|\mathsf P_l\xi\|$ and using~\eqref{eq hBound}, we deduce~\eqref{eq rate}. Taking the inner product of~\eqref{eq normalized} with $v$ and invoking~\eqref{eq CzEnergy} and~\eqref{eq hBound}, one has
	\begin{equation*}
	\partial_t\|v\|^2+2\nu\|\nabla v\|^2=2\langle\mathcal{C}_zv,v\rangle-2h_\nu(z,v)\|v\|^2\leq C_R(\nu+\|z\|)\|v\|^2\leq C_R(\nu+\|z\|),
	\end{equation*}
	which proves~\eqref{eq NormalEnergy}.

	\vspace{0.6em}
	It remains to prove~\textup{\ref{it:Feller}}. Let $\xi$ and $\widetilde\xi$ solve~\eqref{eq J} with initial values $\xi_0,\widetilde\xi_0\in E_R^\perp$ along paths $z,\widetilde z\in B_{C([0,T];E_R)}(0,M)$. Setting $\psi=\xi-\widetilde\xi$ and integrating by parts in~\eqref{eq Bz}, we get
	\begin{equation*}
	|\langle\mathcal{C}_{z-\widetilde z}\widetilde\xi,\psi\rangle|=|\langle\mathcal{L}\widetilde\xi,\mathcal K(z-\widetilde z)\cdot\nabla\psi\rangle|\leq C_R\|z-\widetilde z\|\|\widetilde\xi\|\|\nabla\psi\|.
	\end{equation*}
	Testing the difference equation against $\psi$ and using~\eqref{eq CzEnergy} and Young's inequality, we obtain
	\begin{align*}
	\partial_t\|\psi\|^2+2\nu\|\nabla\psi\|^2&=2\langle\mathcal{C}_z\psi,\psi\rangle+2\langle\mathcal{C}_{z-\widetilde z}\widetilde\xi,\psi\rangle\leq C_RM\|\psi\|^2+C_R\|z-\widetilde z\|\|\widetilde\xi\|\|\nabla\psi\|\\
	&\leq C_RM\|\psi\|^2+\nu\|\nabla\psi\|^2+C_R\nu^{-1}\|z-\widetilde z\|^2\|\widetilde\xi\|^2.
	\end{align*}
	By~\eqref{eq LinearSobolev} with $m=0$, $\sup_{0\leq t\leq T}\|\widetilde\xi(t)\|^2\leq e^{C_RMT}\|\widetilde\xi_0\|^2$. By Gronwall's inequality, one has
	\begin{equation*}
	\sup_{0\leq t\leq T}\|\xi(t)-\widetilde\xi(t)\|^2\leq C_{\nu,R,M,T}\left(\|\xi_0-\widetilde\xi_0\|^2+\|\widetilde\xi_0\|^2\sup_{0\leq t\leq T}\|z(t)-\widetilde z(t)\|^2\right),
	\end{equation*}
	which implies that the map in~\eqref{eq LinearContinuity} is Lipschitz continuous on bounded sets.

	Now consider $z$ as the solution of equation~\eqref{eq z}. By uniqueness, the solution after time $s$ is determined by $(z(s),v(s))$ and the Brownian increments after $s$, which thus ensures the Markov property by noting the independence of $\mathcal F_s$.

	For the Feller property, consider two solutions $(z,v)$ and $(\widetilde z,\widetilde v)$ driven by the same Brownian motions with initial values $(z_0,v_0),(\widetilde z_0,\widetilde v_0)\in E_R\times\Sigma$. Taking $\xi_0=v_0$ and $\widetilde\xi_0=\widetilde v_0$, we have
	\begin{align*}
	z(t)-\widetilde z(t)&=e^{-\nu R^2t}(z_0-\widetilde z_0),\\
	\|\mathsf P_l\xi\|\|v-\widetilde v\|&\leq\|\xi-\widetilde\xi\|+\big|\|\mathsf P_l\xi\|-\|\mathsf P_l\widetilde\xi\|\big|\|\widetilde v\|\leq(1+R^2)\|\xi-\widetilde\xi\|.
	\end{align*}
	Since $\inf_{0\leq t\leq T}\|\mathsf P_l\xi(t)\|>0$, it follows from~\eqref{eq LinearContinuity} that $(\widetilde z,\widetilde v)$ converges to $(z,v)$ almost surely in $C([0,T];E_R\times\Sigma)$ as $(\widetilde z_0,\widetilde v_0)\to(z_0,v_0)$. The Feller property follows by dominated convergence. This completes the proof.
	\end{proof}

	\addtocontents{toc}{\protect\setcounter{tocdepth}{2}}
	\bibliographystyle{abbrv}
	\bibliography{References}
	\end{document}